\documentclass[12pt,twoside,reqno]{amsart}
\pdfoutput=1

\usepackage[main=english]{babel}
\usepackage[autostyle,english=american]{csquotes}
\MakeOuterQuote{"}

\usepackage{amssymb,mathtools}
\usepackage{bm}
\usepackage{xcolor}
\usepackage{dirtytalk}

\usepackage[
  top=1.4in,
  bottom=1.4in,
  left=2.5cm,
  right=2.5cm,
  headheight=0pt,
  headsep=0pt
]{geometry}
\usepackage{amsthm,thmtools,amsmath}

\usepackage[style=numeric-comp,url=false,isbn=false,maxnames=6, backend=biber]{biblatex}
\usepackage[final]{graphicx}
\graphicspath{{/img}}
\usepackage{subcaption}
\usepackage{tikz}
\usetikzlibrary{math, fadings, intersections}
\usetikzlibrary{babel,  cd, shapes, 3d, arrows, decorations.markings}
\tikzcdset{arrow style=math font}
\usetikzlibrary{decorations.pathmorphing,shapes}
\usetikzlibrary{decorations.pathreplacing}

\definecolor{domainblue}{RGB}{25,93,173}
\definecolor{sumred}{RGB}{202,44,51}

\tikzset{
    cross/.style=
    {cross out, draw, solid, thin, 
    minimum size=1.4*(#1-\pgflinewidth), 
    inner sep=0pt, outer sep=0pt, rotate=20},
    cross/.default={3}
} 

\tikzset{
    circlecross/.style= 
    {circle, minimum width=8pt, draw, inner sep=0pt, path picture={\draw (path picture bounding box.south east) -- (path picture bounding box.north west) (path picture bounding box.south west) -- (path picture bounding box.north east);}},
    circlecross/.default={3}
} 

\tikzset{
    crosshor/.style=
    {cross out, draw, solid, thin, 
    minimum size=1.4*(#1-\pgflinewidth), 
    inner sep=0pt, outer sep=0pt, rotate=0},
    crosshor/.default={3}
}

\tikzset{
    arrow at/.style={
        decoration={markings, mark=at position #1 with {\arrow{>}}},
        postaction={decorate}
    }
}

\tikzset{
    rarrow at/.style={
        decoration={markings, mark=at position #1 with {\arrow{<}}},
        postaction={decorate}
    }
}

\usepackage[shortlabels]{enumitem}

\usepackage[final]{hyperref}
\usepackage[noabbrev,capitalize]{cleveref}
\creflabelformat{equation}{#2\textup{#1}#3}
\hypersetup{
  pdfcreator = {},
  pdfproducer = {}
}

\declaretheorem[numberwithin=section]{theorem}
\declaretheorem[sibling=theorem]{lemma, proposition, corollary}

\declaretheorem[sibling=theorem,style=remark]{remark, example}

\newtheorem*{thmINTRO}{Theorem}
\newtheorem*{corINTRO}{Corollary}
\newtheorem*{conINTRO}{Conjecture}

\def\C{\mathbb{C}}
\def\D{\mathbb{D}}

\def\Q{\mathbb{Q}}
\def\R{\mathbb{R}}

\def\Z{\mathbb{Z}}

\def\cc{{\mathcal C}}

\def\cm{{\mathcal M}}

\def\cs{{\mathcal S}}

\newcommand{\symp}{\operatorname{Symp}}

\newcommand{\Ham}{\operatorname{Ham}}

\newcommand{\Id}{\operatorname{Id}}
\newcommand{\Diff}{\operatorname{Diff}}
\newcommand{\coker}{\operatorname{coker}}
\newcommand{\Ext}{\operatorname{Ext}}
\newcommand{\Hom}{\operatorname{Hom}}
\newcommand{\im}{\operatorname{im}}
\newcommand{\area}{\operatorname{area}}
\newcommand{\dist}{\operatorname{dist}}
\newcommand{\diam}{\operatorname{diam}}
\newcommand{\Newt}{\operatorname{Newt}}
\newcommand{\ev}{\operatorname{ev}}
\newcommand{\sgn}{\operatorname{sgn}}
\newcommand{\rot}{\operatorname{rot}}
\newcommand{\supp}{\operatorname{supp}}

\newcommand{\can}{\mathrm{can}}
\newcommand{\std}{\mathrm{st}}
\newcommand{\Cl}{\mathrm{Cl}}
\newcommand{\Ch}{\mathrm{Ch}}

\newcommand{\FS}{\mathrm{FS}}
\newcommand{\CT}{\mathrm{CT}}

\newcommand{\dR}{\mathrm{dR}}
\newcommand{\res}{\mathrm{res}}
\newcommand{\Conv}{\mathrm{Conv}}

\begin{document}

\author[]{Nikolas Adaloglou}
\address{Nikolas Adaloglou, 
    imj-prg, 
    Sorbonne Université et Université Paris Cité, CNRS}
\email{adaloglou@imj-prg.fr} 

\author[]{Johannes Hauber}
\address{Johannes Hauber,
    imj-prg, 
    Sorbonne Université et Université Paris Cité, CNRS}
\email{hauber@imj-prg.fr} 

\date{\today}

\title{Lagrangian tori in the complex projective plane}

\begin{abstract}
    We classify monotone Lagrangian tori in $(\C P^2,\omega_{\FS})$ up to Hamiltonian isotopy.
\end{abstract}

\maketitle
\pagestyle{plain}

\section{Introduction}
\label{sec:intro}

Consider the complex projective plane $X=\C P^2$, equipped with the Fubini--Study form $\omega=\omega_\FS$ scaled so that $\langle [\omega],H \rangle=3$, where $H\in H_2(X;\Z)$ is the class of a complex line.
A Lagrangian torus $L \subseteq (X,\omega)$ is monotone if
\begin{equation}\label{eq:intro_monotone}
    2\omega=\mu_L,
\end{equation}
where $\omega:H_2(X,L;\Z) \to \R$ is the area homomorphism and $\mu_L:H_2(X,L;\Z) \to \Z$ is the Maslov index.
Two monotone Lagrangian tori $L_1$ and $L_2$ are Hamiltonian isotopic if there exists a Hamiltonian diffeomorphism $\phi_H \in \Ham(X,\omega)$ such that $\phi_H(L_1)=L_2$.

We say that two monotone Lagrangian tori $L_1$ and $L_2$ form an \emph{exotic pair} if
they are not Hamiltonian isotopic.
A family of monotone Lagrangian tori is \emph{exotic} if any two distinct members of the family form an exotic pair.
\vspace{4pt}

There are two well-known constructions of infinite exotic families of monotone Lagrangian tori in $(X,\omega)$. 
The first is due to Vianna \cite{Via14,Via16} and uses almost toric methods. 
For every Markov triple, i.e.\ a triple of positive integers $(a,b,c)$ satisfying 
$$
a^2+b^2+c^2=3abc,
$$
Vianna constructs a monotone Lagrangian torus $T_{(a,b,c)} \subseteq (X,\omega)$, commonly referred to as a Vianna torus.
One starts with the weighted projective space $\C P(a^2,b^2,c^2)$ and replaces small neighbourhoods of its singular points by rational homology balls.
The monotone fibre over the weighted barycentre of the moment triangle survives this operation and gives the torus $T_{(a,b,c)}$.
Vianna proves in \cite{Via16}, building on ideas of Auroux \cite{Aur07}, that any two tori corresponding to distinct unordered Markov triples form an exotic pair.

The second family, also indexed by unordered Markov triples, was constructed independently by Galkin and Mikhalkin in \cite{GalMik22} using toric degenerations.
This approach builds on ideas outlined in \cite{GalUsn10}.

We prove the full classification of monotone Lagrangian tori in $(X,\omega)$ up to Hamiltonian isotopy and thereby answer \cite[Open Problem 6]{PolSch24}.

\begin{thmINTRO}
\label{thm:classification_intro}
    Every monotone Lagrangian torus in $(X,\omega)$ is Hamiltonian isotopic to $T_{(a,b,c)}$ for a unique unordered Markov triple $(a,b,c)$.
\end{thmINTRO}

\begin{corINTRO}
\label{cor:Via_Gal_Mik}
    For every Markov triple $(a,b,c)$, the corresponding Galkin--Mikhalkin torus is Hamiltonian isotopic to the Vianna torus $T_{(a,b,c)}$.
\end{corINTRO}

\begin{remark}
    This corollary answers \cite[Open Problem 5]{PolSch24} and follows immediately from the theorem, because the two tori corresponding to the same Markov triple have the same Newton polygon up to a lattice isomorphism, and this polygon determines the triple.
    We explain this in \cref{sec:proof}.
    However, using the results of \cref{subsec:extending_symplecto}, the corollary follows much more directly, without the full classification result.

    To the experts this was always expected, because the constructions are essentially the same, but formulated in different languages.
\end{remark}

\begin{remark}
    The classification of Lagrangian tori in $(X,\omega)$ up to Lagrangian isotopy was proven by Dimitroglou Rizell--Goodman--Ivrii in \cite[Theorem A]{RizGoodIvr16}.
    In fact, \cite{RizGoodIvr16} was a major inspiration for this paper.
\end{remark}

The first exotic Lagrangian torus in $(X,\omega)$ was described by Chekanov--Schlenk \cite{CheSch10}, using an explicit twisting construction.
To show that their torus and the Clifford torus form an exotic pair, they use the displacement energy germ.

The basic idea of the twisting construction goes back to Eliashberg--Polterovich \cite[§ 4.2]{EliashPol97}.
See also \cite{Aur07, Aur08, CieMoh18, BirCor09} for discussions of the Chekanov torus in terms of other invariants and constructions.

\begin{remark}
    Subsequently, the Chekanov torus was constructed in many different ways in $(X,\omega)$ and other simple symplectic four-manifolds.
    Proving that tori obtained by these different constructions are symplectomorphic is already a considerable task.
    See for example \cite{OaUs16, Gad13}, where it is shown that the Chekanov torus, the Biran--Cornea torus and $T_{(2,1,1)}$, originally constructed by Wu \cite{Weiwei15}, are Hamiltonian isotopic.
\end{remark}

Classifying Lagrangian submanifolds in a symplectic manifold up to symplectomorphism or Hamiltonian diffeomorphism is a fundamental task.
Yet, it has proved very difficult, with the results depending heavily on both the Lagrangians and the ambient symplectic manifold.\footnote{When the symplectic manifold has dimension two, such classifications are elementary, and when the symplectic manifold has dimension greater than six, these questions seem completely inaccessible.
It is only in dimension four that we can effectively use holomorphic curves to obtain complete classifications of Lagrangians.}

The nearby Lagrangian conjecture, which is the most classical expression of such a classification question, going back to Arnold \cite{Arn86}, asks whether every closed exact Lagrangian in the cotangent bundle of a closed manifold is Hamiltonian isotopic to the zero section. 
It has been resolved only in a handful of cases \cite{RizGoodIvr16, AdaBarHau26, LiWu12, Ada25, Hin04, GaWuYu26}.

There have also been closely related results in rational symplectic four-manifolds \cite{ABEHS25, Hin12, LiWu12, BoLiWu, Eva10}.
However, these results concern classifications up to symplectomorphism of Lagrangians that are either spheres or Lagrangian pinwheels.
The fact that these Lagrangians have vanishing $H^1_{\dR}(\,\cdot\,;\R)$ makes their behaviour starkly different from that of tori.
\vspace{4pt}

The classification of monotone Lagrangian tori presented here constitutes the first instance of a complete classification of monotone Lagrangian tori up to symplectomorphism and Hamiltonian diffeomorphism in a symplectic manifold.\footnote{The classification theorem is stated up to Hamiltonian diffeomorphism.
However, Gromov's classical result \cite[0.3.C]{Gro85} on the connectedness of the symplectomorphism group of $(X,\omega)$ implies that these classifications coincide. 
In fact, we first classify tori up to symplectomorphism and then upgrade this classification using \cite[0.3.C]{Gro85}.}

\subsection{Idea of proof}
\label{subsec:idea_proof}
By Weinstein's neighbourhood theorem, two Lagrangian tori in $(X,\omega)$ are always locally symplectomorphic.
We start from this naive observation and try to extend such a local symplectomorphism to a global one.
Of course, we first have to know which Vianna torus to compare $L$ with and how to identify the two tori.

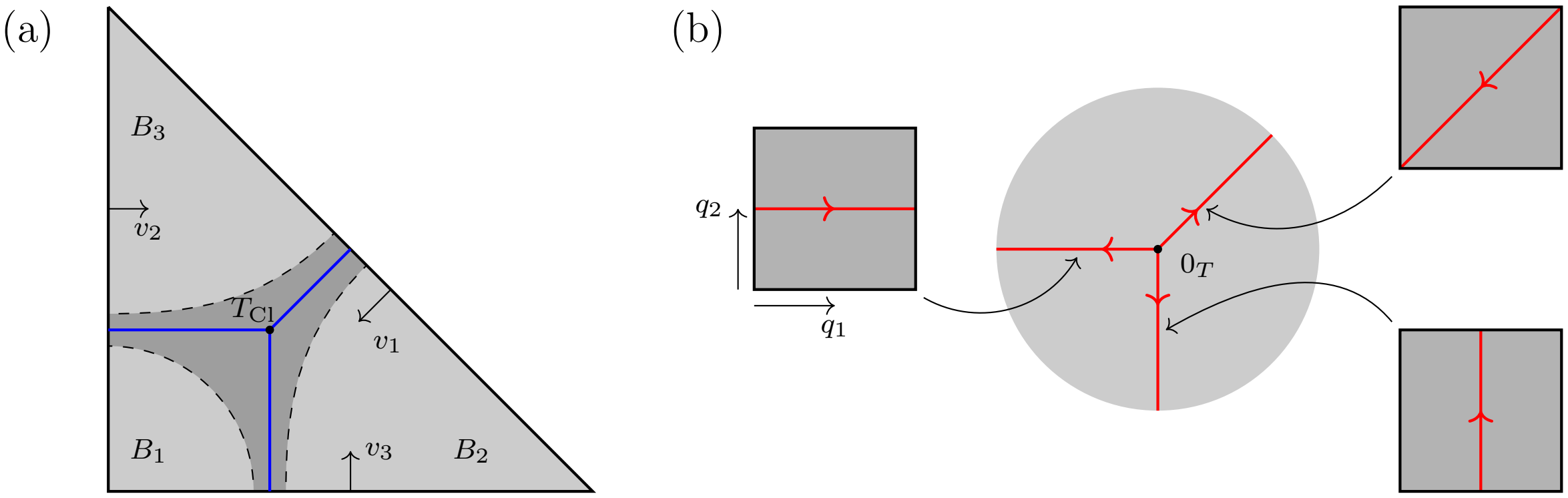
\begin{figure}[htb]
  \begin{center}   
    \begin{tikzpicture}[scale=0.8]
    
    \begin{scope}[shift={(-9,0)}]
        \node at (-1,5.7) {(a)};
        \fill[opacity=0.2] 
            (0,6) -- (0,0) -- (6,0);
        \filldraw[dashed, draw=black, fill=gray, fill opacity=0.6] (0,1.8) -- (0,2.2) to[out=0, in=225] (2.8,3.2) -- (3.2,2.8) to[out=225,in=90] (2.2,0) -- (1.8,0) to[out=90,in=0] (0,1.8) -- cycle;
        \draw[thick] 
            (0,6) -- (0,0) -- (6,0) -- (0,6);
        \draw[thick, blue]
            (0,2) -- (2,2)
            (2,0) -- (2,2)
            (2,2) -- (3,3);
        \node at (0.5,0.5) {\tiny $B_1$};
        \node at (4.5,0.5) {\tiny $B_2$};
        \node at (0.5,4.5) {\tiny $B_3$};
        \draw[->]
            (3,0) -- (3,0.5) node[right]{\tiny $v_3$};
        \draw[->]
            (3.5,2.5) -- (3.1,2.1) node[below right]{\tiny $v_1$};
        \draw[->]
            (0,3.5) -- (0.5,3.5) node[below]{\tiny $v_2$};
        \fill[black] (2,2) circle (1.5pt);
        \node at (1.8,2.25) {\tiny $T_{\Cl}$};
    \end{scope}

    \begin{scope}[shift={(4,3)}]
        \node at (-5.7,2.7) {(b)};
        \fill[opacity=0.2] (0,0) circle[radius=2];
        \draw[thick, red, arrow at=0.35]
            (0,0) -- (0,-2);
        \draw[thick, red, arrow at=0.35]
            (0,0) -- (-2,0);
        \draw[thick, red, arrow at=0.35]
            (0,0) -- ({sqrt(2)},{sqrt(2)});
        \fill (0,0) circle[radius=1.5pt];
        \node at (0.5,-0.2) {\tiny $0_{T}$};

        \fill[opacity=0.3]
            (3,1) rectangle (5,3);
        \draw[thick, red, arrow at=0.5]
            (5,3) -- (3,1);
        \draw[thick]
            (3,1) rectangle (5,3);
        \draw[->] (2.9,0.9) to[out=225,in=-30] (0.6,0.5);

        \fill[opacity=0.3]
            (3,-3) rectangle (5,-1);
        \draw[thick, red, arrow at=0.5]
            (4,-3) -- (4,-1);
        \draw[thick]
            (3,-3) rectangle (5,-1);
        \draw[->] (2.9,-0.9) to[out=130,in=30] (0.1,-1);

        \fill[opacity=0.3]
            (-5,-0.5) rectangle (-3,1.5);
        \draw[thick, red, arrow at=0.5]
            (-5,0.5) -- (-3,0.5);
        \draw[thick]
            (-5,-0.5) rectangle (-3,1.5);
        \draw[->] 
            (-2.9,-0.6) to[out=-30,in=-120] (-1,-0.1);
        \draw[->]
            (-5,-0.7) -- (-4,-0.7) node[below]{\tiny $q_1$};
        \draw[->]
            (-5.2,-0.5) -- (-5.2,0.5) node[left]{\tiny $q_2$};
    \end{scope}
    \end{tikzpicture}
    \caption{(a) The standard moment image of $X$.
    In blue the projections of three walls for the Clifford torus $T_\Cl=T_{(1,1,1)}$ and a normal neighbourhood of the three walls in darker grey.
    (b) The standard moment image of a neighbourhood $U \subseteq T^*T$ of the zero-section $0_{T}$, with symplectic cylindrical collars as needed later in the paper. The arrows in the three copies of the fibre tori indicate the oriented boundaries of the pages.}
    \label{fig:configurations_intro}
  \end{center}
\end{figure}

This needs some auxiliary geometric object to work with.
In our case this is a collection of three solid tori that we call \emph{walls}, which are foliated by symplectic Maslov-two disks, called \emph{pages}.
These walls have a common boundary, the torus $L$, and their interiors are pairwise disjoint.
For a Vianna torus, these are the three extremal disk families, corresponding to the vertices of the Newton polygon of its disk potential.
See \cref{fig:configurations_intro} for an illustration in the Clifford case.

The first major difficulty is to construct for an arbitrary monotone Lagrangian torus $L \subseteq (X,\omega)$ this configuration of three walls.

Denote by $W_L$ the disk potential of $L$ and by $P=\Newt(W_L)$ its Newton polygon.
Stretching the neck around $L$, we obtain for each vertex $v$ of $P$ a circle of holomorphic planes in $X\setminus L$.
To show that these planes are embedded and disjoint, we use the non-negativity of the disk counts and the periods of $W_L$, which agree with those of the Clifford potential.
We obtain $\area(P^\circ) \leq 9/2$ for the polar polygon from a close investigation of the Laurent polynomial $W_L$.
The usual adjunction formula applied to a suitable capping of a finite collection of these planes yields the opposite inequality.
Then we show that equality forces the distinct planes to be embedded and disjoint.
Straightening the ends of the planes and adding the corresponding circles on $L$, we obtain a wall for each vertex $v$.
Its meridian, i.e.\ the boundary class of a symplectically oriented page, is precisely $v$.
This is the content of \cref{sec:disk_count_neck_stretching} and \cref{sec:constructing_walls}.

A priori, we do not know that $P$ is a triangle, i.e.\ that there are exactly three walls. 
However, if there are $m$ walls, a small normal neighbourhood of their union has second Betti number $m-2$.
By Mayer--Vietoris, $m-2 \leq b_2(X) = 1$.
Since $P$ has at least three vertices, there are precisely three walls.
The complement of the interior of this neighbourhood consists of three rational homology balls, which we call chambers.
Denote by $a,b,c$ the orders of the first integral homology groups of the three chambers. 
The meridians $v_1,v_2,v_3$ of the opposite walls satisfy $a^2v_1 + b^2v_2 + c^2v_3=0$.

We show that the corresponding sum of pages, capped off in $L$, represents $abcH$, where $H$ is the class of a complex line in $(X,\omega)$.
Comparing areas (or the Maslov indices) gives the Markov equation.
Thus, we know which Vianna torus we want to compare $L$ with.
In fact, the same computation also tells us how to identify $H_1(L;\Z)$ with $H_1(T_{(a,b,c)};\Z)$.
Namely, we identify the meridians of the corresponding walls.
These considerations are carried out in \cref{sec:walls_to_Markov_numbers}.
\vspace{4pt}

Using this identification, we now choose a local symplectomorphism taking $T_{(a,b,c)}$ to $L$.
After straightening the pages near $L$, this map also identifies collars of the corresponding walls.
Now the task is to extend this local symplectomorphism to a global one.
Since all the pages have area one, it is elementary to identify corresponding pages symplectically.
However, such an identification need not preserve the characteristic foliations of the walls.
The way around this is to allow the walls to move.
More precisely, we correct for this discrepancy by a suspension in the direction transverse to the wall.
A priori, there need not be enough room for this.
This is where the inflation argument comes in.
In \cref{sec:construction_symp} we remove the interiors of three rational homology balls on either side and extend our local symplectomorphism to open neighbourhoods of the resulting domains.
These balls need not be the chambers that we started with.
\vspace{4pt}

It remains to extend this symplectomorphism over the three rational homology balls.
The point is that these balls have strongly convex lens space boundaries and that our map is already defined on a collar inside each ball.
In \cref{subsec:extending_symplecto} we show that, after possibly shrinking the collars, such a map extends over the balls.
This yields the desired global symplectomorphism.
By Gromov's theorem, $\symp(X,\omega)$ is connected.
Since $H^1_\dR(X;\R)\cong 0$, the inverse of our symplectomorphism is Hamiltonian and takes $L$ to $T_{(a,b,c)}$.
\vspace{4pt}

In \cref{sec:proof} we put these steps together.
We will also briefly explain there why this immediately implies that the Vianna tori and the corresponding Galkin--Mikhalkin tori are Hamiltonian isotopic.

\subsection*{Genesis of the idea}
\label{subsec:genesis_idea}
The second author started thinking about applications of the techniques introduced in \cite{ABEHS25,AdaBarHau26} to problems concerning monotone Lagrangian tori in $(\C P^2,\omega_\FS)$ at the end of last year.
A recurring idea was to use the methods of Dimitroglou Rizell--Goodman--Ivrii \cite{RizGoodIvr16} to construct $J$-holomorphic foliations of rational blow-ups of $(\C P^2,\omega_\FS)$ adapted to monotone Lagrangian tori.
However, all attempts to pass from this construction to a Hamiltonian classification result fell short, essentially for the reasons that were already outlined in the work of Cieliebak--Schwingenheuer \cite{CieSch19}.
Hence, this line of thinking turned out to be futile. 

Another problem the authors have been working on for some time is \cite[Conjecture 9.3]{LeeOhVia21} of Lee--Oh--Vianna.
It asks whether a Hamiltonian image of the standard Lagrangian $\R P^2$ can be disjoint from $T_{(a,b,c)}$ if and only if one of $a,b,c$ is equal to two.
A generalisation of this conjecture is the following.
\begin{conINTRO}
    Assume that $L_{p,q}$ is a Lagrangian pinwheel in $\C P^2 \setminus T_{(a,b,c)}$.
    Then $p \in \{a,b,c\}$ and $q$ is a companion number of $p$ for this triple in the sense of \cite{ABEHS25}.
\end{conINTRO}
In ongoing work we have found a way to prove this conjecture.
The idea is the following.
Assume that $L_{p,q} \subset \C P^2 \setminus T_{(a,b,c)}$ is a Lagrangian pinwheel.
Then stretch the neck along the contact boundary of a small normal neighbourhood of $L_{p,q}$.
It can be shown that the three extremal disk families of $T_{(a,b,c)}$ become disjoint from the normal neighbourhood in the process.
In particular, $L_{p,q}$ lies in one of the three rational homology balls that are bounded by the extremal disk families.
Now, \cite[Application III]{AdaBarHau26} shows that a Lagrangian pinwheel in a standard symplectic rational homology ball is of standard type, which proves the conjecture.

If one thinks of Lagrangian tori as Lagrangian knots, as initiated by Arnold \cite{Arn86} and by Eliashberg--Polterovich \cite{EliashPol96,EliashPol97}, and assumes that the conjecture above is true, an immediate corollary that was on the first author's mind for a long time is the following.\footnote{The classification result proven in this paper, of course, goes into the proof.}
\begin{corINTRO}[Symplectic 
Gordon–Luecke theorem]
    The complement of a monotone Lagrangian torus in $(\C P^2,\omega_\FS)$ determines the torus.
\end{corINTRO}
We will make this precise in upcoming work.

The insight that we gained from this line of thinking is that one should try to use the extremal disk families of an arbitrary monotone Lagrangian torus in order to obtain a classification of monotone Lagrangian tori in $(\C P^2,\omega_\FS)$.
This is exactly the program carried out in this article.

\subsection*{Disclaimer}
In \cref{sec:disk_count_neck_stretching} and \cref{sec:constructing_walls} we state several results without proof.
These statements concern certain aspects of neck-stretching constructions involving holomorphic disks that are not in the literature, but admit `standard' proofs.
The authors are currently working on these proofs, and will include them in a forthcoming version of this article.

The whole corpus of the argument for the classification theorem is finished and the main new ideas are worked out in detail here.

The authors upload this preliminary version of the article because certain research projects of theirs have `died' in ugly ways during the last few months.

\subsection*{Acknowledgments}
The authors would like to thank Russell Avdek, Vincent Humilière and Andrea Piccirilli for helpful discussions, and Joé Brendel, who introduced the authors to \cite[Conjecture 9.3]{LeeOhVia21} and stated the generalised conjecture for the first time. 
\vspace{4pt}

JH wants to use this opportunity to thank the organizers, in particular Adriano Tomassini, and the lecturers, Richard Hind and Dan Cristofaro-Gardiner, of the Cortona summer school \textit{`Symplectic geometry, capacities and embeddings'}.
It was there that Richard handed JH a copy of Ivrii's thesis \cite{Ivr03}, initiating much of the thinking that led to this work. 

We want to thank Georgios Dimitroglou Rizell for many conversations over the years.
In particular, a conversation of JH with Georgios on the train to Les Marécottes clarified what the `bottleneck' of any proof of the classification theorem proven here is.

JH also wants to thank his first teachers in symplectic topology: Klaus Mohnke and Chris Wendl.
He continues to be baffled by how much he learned from the two of them without comprehending anything back then.

Lastly, the authors want to warmly thank Jonny Evans and Felix Schlenk. 
JH had countless phone calls in the last few months with Jonny and Felix that clarified ideas and finally sparked an insight that culminated in this work. 
\vspace{4pt}

JH also wants to thank his friend Ryan Mickler for granting him access to Claude in order to check a final version of this article for mathematical correctness.
\vspace{4pt}

JH acknowledges support from the Swiss National Science Foundation Postdoc.Mobility fellowship 242282.

\subsection*{AI declaration}

The authors asked ChatGPT Astra 6.2 for a proof of a version of \cref{thm:periods_Laurent_series_Galkin}, which constitutes the aforementioned `bottleneck' of the classification proof.
We did not supply any guidance here.

ChatGPT Astra 6.2 also supplied a proof of \cref{lma:adj_capped_planes}, following our suggestions.
The proof was a complicated application of a result of Dehornoy \cite{Deho15}, of which the authors were not aware.
The proof given now continues to use Dehornoy's result \cite{Deho15}, but the argument is ours and follows a different route.

\section{The signed disk count and neck stretching}
\label{sec:disk_count_neck_stretching}

Throughout this section we denote by $L\subseteq (X,\omega)$ an embedded monotone Lagrangian torus.
Recall that $X=\C P^2$ and $\omega=\omega_\FS$ is normalised such that $\omega(H)=3$ on a complex line.
We fix an oriented integral basis of $N=H_1(L;\Z)$, write $M=\Hom(N,\Z)$ and identify $L$ with $T=N_\R/N=\R^2/\Z^2$, where $N_\R=N \otimes \R$ and similarly $M_\R=M\otimes \R$.
In a Weinstein neighbourhood of $L$ we use the cotangent coordinates $(q,p) \in T \times M_\R$ and $\omega_\can=d\lambda_\can$, where $\lambda_\can=pdq$.

First we will recall the signed count of Maslov-two disks and then stretch the neck along a Weinstein neighbourhood of $L$.

\subsection{The signed disk count}

\begin{lemma}
\label{lma:basic_Maslov_calc}
    The Maslov index on $H_2(X,L;\Z)$ is even and for $\beta \in H_2(X,L;\Z)$ we have $\omega(\beta)=\mu_L(\beta)/2$.
    Each $v\in N$ has at most one Maslov-two lift to $H_2(X,L;\Z)$.
    Such a lift has area one and nonzero boundary.
\end{lemma}

\begin{proof}
    Since $\omega|_L=0$ and $\omega(H)=3$, the fundamental class of $L$ vanishes in $H_2(X;\Z)$.
    The exact sequence of the pair $(X,L)$ therefore becomes
    $$
    0 \xrightarrow{\quad}
    \Z H \xrightarrow{\quad}
    H_2(X,L;\Z) \xrightarrow{\partial}
    N \xrightarrow{\quad}
    0.
    $$
    Every loop on $L$ bounds a disk, because $X$ is simply connected. 
    Thus, disk classes and $H$ generate $H_2(X,L;\Z)$.
    The Maslov index is even on disks by orientability, and 
    $$
    \mu_L(H)=2c_1(H)=2c_1(TX)[H]=6.
    $$
    Monotonicity gives the asserted area formula, and adding $H$ changes the index of a lift by six.
\end{proof}

Fix $v\in N$ and denote its Maslov-two lift, when it exists, by $\beta_v$.
For a tame almost complex structure $J$ denote by $\cm_j\big(\beta_v,J\big)$ the moduli space of unparametrised $J$-holomorphic disks $u:\big(\overline{\D},\partial \D\big) \xrightarrow{\quad} (X,L)$, where $\D \subseteq \C$ denotes the unit disk, in the class $\beta_v$ with $j$ distinct boundary marks.

Every nonconstant disk has area at least one, and every nonconstant sphere has area at least three. 
Thus a Maslov-two disk is simple by the decomposition theorem for holomorphic disks, because there is room for only one simple piece, with multiplicity one.
For the decomposition theorem and also for most of the statements made in the following see for example \cite{KwoOh00, Laz00, Laz99}.\footnote{In general there is a very vast and extensive landscape of literature on the constructions discussed in this section. We will try to do it justice by citing a wide variety of works.}
Away from the decomposition graph the covering thus has degree one.
The regular injective points of the simple piece outside the boundary image lift to a dense set of injective points of the original disk.
For generic $J$ the dimension of $\cm_j\big(\beta_v,J\big)$ is $1+j$.
Bubbling is excluded by the same area bounds, and with at most one mark no tree of constant components can be stable.
The angular frame determines an orientation and a spin structure on $L$.
This spin structure on $L$ orients the determinant lines of the linearised disk operators in families.
See for example \cite[Proposition 8.1.4]{FOOO09II} and \cite[Theorem 3.6]{FOOO17}.

Using the conventions of \cite{Cho04} the regular moduli spaces $\cm_j\big(\beta_v,J\big)$ are therefore naturally oriented.
In this convention each basic Clifford disk class has evaluation degree $+1$.
For generic $J$ the evaluation map
$$
\ev:\cm_1\big(\beta_v,J\big) \xrightarrow{\quad} L,
\qquad
[u,z] \xmapsto{\quad} u(z)
$$
is a map between closed oriented surfaces.
Its degree $n_v$ counts the disks through a generic point of $L$ with signs.
We fix the convention that $n_v=0$ if the lift or the disks do not exist.

These compactness arguments also apply along a paths of tame structures, since on the compact target the metric areas are then uniformly bounded.
A generic path therefore gives an oriented cobordism of the two evaluations.

A change of spin structure by $\epsilon \in H^1(L;\Z/2)$ multiplies $n_v$ by $(-1)^{\langle \epsilon,v\rangle}$, since the change of relative spin structure evaluates on $\beta_v$ as $\langle \delta \epsilon, \beta_v \rangle$, as explained in \cite[Propositions 3.8 and 3.10]{FOOO17} and \cite[Proposition 3.1.16]{FOOO09II}.

Writing $z^v=x^{v_1}y^{v_2}$ for $v=(v_1,v_2) \in N$ we bundle the counts in the \emph{disk potential} or \emph{superpotential}
$$
W_L = \sum_{\substack{\beta \in H_2(X,L;\Z) \\ \mu_L(\beta)=2}} n_{\partial\beta} z^{\partial\beta} = \sum_{v \in H_1(L;\Z)} n_v z^v,
$$
where the equality of the sums follows from \cref{lma:basic_Maslov_calc}.
See for example \cite{BirCor12,PasTon20,ChoOh06}.
Only finitely many boundary classes are represented, even before taking into account the signs.

\begin{lemma}[Divisibility]
\label{lma:divisibility}
    If $v=kv_0$ with $v_0$ primitive and $k\geq 1$, then $k \mid n_v$.
\end{lemma}

\begin{proof}
    Assume that $n_v \neq 0$.
    Then for a generic almost complex structure $J$ the unmarked moduli space $\cm_0\big(\beta_v,J\big)$ is a closed one-dimensional manifold.
    Consider the forgetful map
    $$
    \pi: \cm_1\big(\beta_v,J\big) \xrightarrow{\quad} \cm_0\big(\beta_v,J\big), \quad
    [u,z] \xmapsto{\quad} [u].
    $$
    Since the disks are simple and reparametrisations preserve the boundary orientation, this is an oriented circle bundle.

    Take a connected component $C$ of $\cm_0(\beta_v,J)$.
    Since $C$ is a circle, the restriction of the bundle to the component $C$ is trivial and therefore $E_C=\pi^{-1}(C)$ is a torus.
    Choose a basis of $H_1(E_C;\Z)$ given by an oriented fibre $E$ and a section $s$.
    
    Pushing the marked point once positively around the boundary of a fixed disk traces its oriented boundary in $L$.
    Hence,
    $$
    \ev_*[E]=\partial\beta_v=k v_0.
    $$
    Putting $w=\ev_*[s] \in N$, we obtain
    $$
    \deg\big(\ev|_{E_C}\big) = \pm\det(k v_0,w) = \pm k \det(v_0,w),
    $$
    since the degree of a map between tori is, up to orientation, the determinant of its induced map on first homology.
    Summing over the connected components then gives $k \mid n_v$.
\end{proof}

\begin{lemma}[Evaluation sign]
\label{lma:evaluation_sign}
    At any immersed Maslov-two disk $u$ the moduli space of disks with one marked point $\cm_1\big(\beta_v,J\big)$ is regular, and the evaluation map is a local diffeomorphism.
    Moreover, its sign is
    \begin{equation}
    \label{eq:sgn_evaluation}
        \sgn_{[u,z]}(\ev) = (-1)^{\rot(u|_{\partial \D})}.
    \end{equation}
\end{lemma}

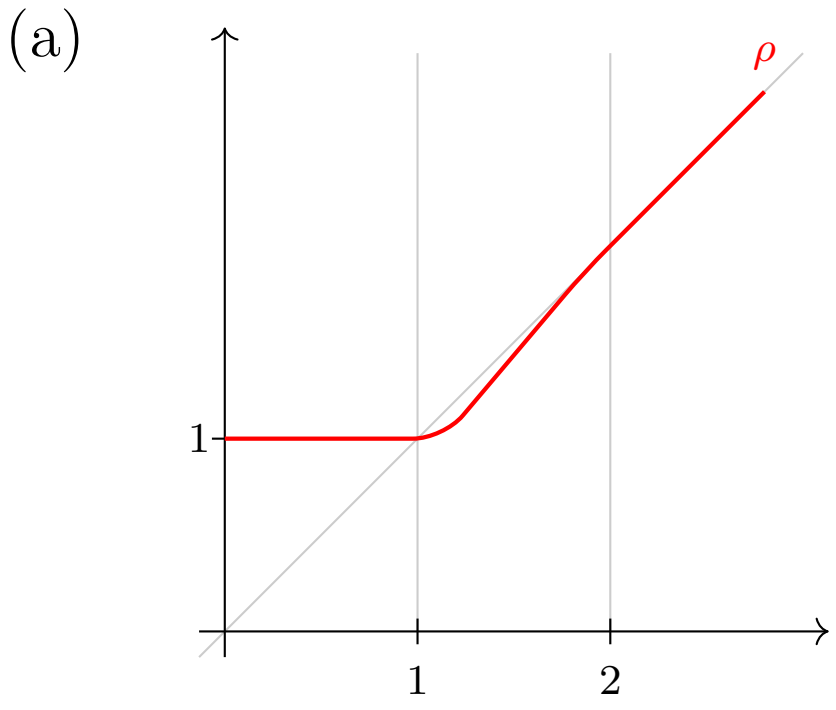
\begin{figure}[htb]
    \begin{center}   
        \begin{tikzpicture}[scale=0.85]
            \begin{scope}
                \node at (-1.4,4.6) {(a)};
                \draw[opacity=0.2]
                    (-0.2,-0.2) -- (4.5,4.5);
                \draw[opacity=0.2]
                    (1.5,0) -- (1.5,4.5);
                \draw[opacity=0.2]
                    (3,0) -- (3,4.5);

                \draw[->]
                    (-0.2,0) -- (4.7,0);
                \draw[->]
                    (0,-0.2) -- (0,4.7);
                \draw
                    (1.5,0.1) -- (1.5,-0.1) node[below]{\tiny $1$};
                \draw
                    (3,0.1) -- (3,-0.1) node[below]{\tiny $2$};
                \draw
                    (-0.1,1.5) -- (0.1,1.5) node[left, xshift=-1]{\tiny $1$};
                \draw[red, thick, rounded corners=2mm]
                    (0,1.5) -- (1.7,1.5) -- (2.8,2.8) -- (4.2,4.2) node[above]{\tiny $\rho$};
            \end{scope}
        \end{tikzpicture}
        \caption{(a) The function $\rho:\R_{\geq 0}\xrightarrow{\quad}\R_{\geq 0}$ used in the neck stretch in \cref{subsec:neck_stretching}.}
    \label{fig:function_neck_stretching}
    \end{center}
\end{figure}

\subsection{Stretching the neck}
\label{subsec:neck_stretching}

By now neck stretching is a well-established technique in symplectic topology.
See \cite{CieMoh05, EGH00, BEHWZ03} for the original references.
We will follow the exposition in \cite[Sections 2 and 4]{RizGoodIvr16}, because it is exactly our setting.
We will quickly recall the setup here.

For points in the cotangent bundle $(q,p) \in T\times M_\R$ we write $r = \lvert p \rvert$, $n=p/r$ for $p \neq 0$ and $Y=S^*T$.\footnote{In all of these considerations the standard flat metric in the fixed angular coordinates is the metric we are working with here.}
In these coordinates we have $\lambda_\can=r\alpha$, where the one-form $\alpha$ is the canonical contact form on the unit cotangent bundle, i.e.\ it is given by $\alpha=\lambda_\can|_Y=ndq$.
The induced Reeb flow is given by $(q,n) \xmapsto{\quad} (q+tn,n)$ and is Morse--Bott.
Use the flat almost complex structure on $T^*T$ given by 
$$
J_\std \partial_{q_i}=-\rho(r) \partial_{p_i}
\qquad\text{and}\qquad
J_\std \partial_{p_i}=-\rho(r)^{-1}\partial_{p_i},
$$
where $\rho$ is a function as shown in \cref{fig:function_neck_stretching} (a).
The function $\rho$ is a constant fibre dilation of the function introduced in \cite[Section 4]{RizGoodIvr16}. 
It is constant near zero and equal to $r$ in the cylindrical part of the chart.
This structure is compatible with $\omega_\can$.
Recall that the involution $\iota(q,p)=(q,-p)$ is antiholomorphic and fixes $L$.

Choose $0<a<b$ in the cylindrical region, with $\{r \leq b\}$ in the interior of the Weinstein chart.
Insert a neck $[-R,0]_s \times Y$ between $r=a$ and $r=b$.
In the identification with $X$ the radius increases from $a$ to $b$, agreeing with $ae^{s+R}$ and $ae^{s}$ at the outer seam, since $r(0)=b$.
Give the neck the translation-invariant structure with $J\partial_s=R_\alpha$ and $J|_{\ker(\alpha)}=J_\std|_{\ker(\alpha)}$.
Its inside completion is $T^*T$ with radius $ae^{s+R}$, and its exterior completion is $X_e=X\setminus L$ with radius $be^{s}$.
Fix a compatible $J_e$ on the latter, cylindrical on the end with the displayed flat structure on $\ker(\alpha)$, and generic elsewhere for simple planes with free asymptotic orbit.
Denote the glued structure by $J_R$.

\begin{remark}
    The limit of holomorphic disks with Lagrangian boundary condition under the neck stretching procedure, where the neck is disjoint from the Lagrangian, already appeared in \cite{SheTonVia24, RizEva14, Weiwei15}.
\end{remark}

\begin{proposition}[Disks in the flat neck]
\label{prop:disk_stretching}
    Let $u_j \in \cm_0\big(\beta_v,J_{R_j}\big)$ be a sequence of $J_{R_j}$-holomorphic disks, where $J_{R_j}$ is a neck-stretching sequence.
    An interior rescaling of a subsequence converges to a finite-energy $J_e$-holomorphic plane whose radial compactification represents $\beta_v$.
    If the boundaries of the disks in the sequence pass through a point $x\in L$, the limiting orbit projects to the geodesic of slope $v$ through $x$.
    
    Moreover, for all sufficiently large $j$, the disk interior misses $L$ and the positive boundary tangent satisfies
    $$
    v\cdot q'_j(\theta) > 0
    \qquad\text{and}\qquad
    q_j=u_j |_{\partial \D},
    $$
    in every positively oriented boundary parameter $\theta$.
\end{proposition}

\begin{proposition}[Coefficient positivity]
\label{prop:coeff_pos}
    For the fixed spin structure on $L$ we have that $n_v \geq 0$ for every $v \in N$.
    For all sufficiently large $R$ there is a neighbourhood of $J_R$ in which every Maslov-two disk has interior disjoint from $L$ and immersed boundary of turning number zero.
\end{proposition}

\subsection{The phase of an exterior plane}
\label{subsec:phase_exterior}
For a primitive $v\in N$ we denote the circle of translates by $\cc_v=T/((\R/\Z)v)$. 
A point of $\cc_v$ is thus a circle $C_v=q_0 + (\R/\Z)v$ in $T$ and we will refer to this point as the phase in the following.
See also \cref{fig:ref_config} (b) for a picture.

At a negative end of an exterior component take coordinates $(r,\phi) \in (-\infty,r_0] \times \R /\Z$ with $\phi$ increasing in the Reeb direction along the limiting orbit.
The boundary orientation of the truncation is $-\partial_\phi$.
For a primitive meridian $v$, the orbit therefore projects to $-v$, has period $T_v=\lvert v \rvert$, and has phase $C_v \in \cc_v$. 
In the standard flat identification of vectors and covectors we put
\begin{equation}
\label{eq:radial_cylinder}
    d_v = -\frac{v}{\lvert v \rvert^2},\quad
    q=q_0+\theta v,\quad
    p=sd_v\quad
    \text{and}\quad
    s=-p(v)=rT_v.
\end{equation}
This parametrises the radial sylinder in the cotangent bundle.
Since $d_v(v)=-1$, the primitive restricts to $-s=d\theta$, since $pdq =s d_v(v) d\theta$ and the area form to $d\theta \wedge ds$.
Thus the quantity $s$ measures the area swept out from $L$.

In \cite[Section 3.5]{Ton18} Tonkonog relates the disk potential to a count of exterior planes via the Borman--Sheridan class.
Here we keep the flat Morse--Bott family of orbits and prescribe a member of that family.

\begin{proposition}
\label{prop:orbit_evaluation_ends}
    If $v$ is primitive and $n_v \neq 0$, every phase in $\cc_v$ occurs as the simple negative end of a finite-energy $J_e$-holomorphic plane in the Maslov-two class $\beta_v$.
    Every such plane is simple and immersed, with relative first Chern number equal to one in the flat framing. 
    Moreover, the orbit evaluation on the free-end moduli space is a local diffeomorphism, and every non-zero tangent vector of this moduli space has nowhere vanishing normal component.
\end{proposition}
    
\section{Constructing the walls}
\label{sec:constructing_walls}

In this section we construct walls for a monotone Lagrangian torus $L \subseteq (X,\omega)$.
To do so we first determine the disk classes that we want to use.

\subsection{Periods and the area of the polar polygon}

The $k$th period of $W_L$ is the constant term of $W_L^k$, denoted by $\CT(W_L^k)$ in the following.
It counts ordered choices of $k$ Maslov-two classes, weighted by the product of their counts, whose oriented boundaries sum to zero.

\begin{example}
\label{ex:clifford_periods}
    Recall that the superpotential of the Clifford torus is $W_{\Cl}=x+y+(xy)^{-1}$, as shown for example by Cho \cite{Cho04}.
    By the multinomial theorem, we have
    $$
    W_{\Cl}^k = \sum_{\substack{a,b,c \geq 0 \\ a+b+c=k}} \frac{k!}{a!\,b!\,c!}\,x^{a-c}y^{b-c}.
    $$
    Hence, a term contributes to the constant coefficient if and only if $a=b=c$.
    In particular, the third period of $W_{\Cl}$ is six, since each monomial must occur exactly once and there are $3!=6$ ways of ordering them.
    More generally, the $k$th period of $W_{\Cl}$ is 
    $$  
    \CT\big(W_\Cl^k\big)=
    \begin{cases}
        (3j)!/(j!)^3 & k=3j\\
        \phantom{(3j)}0 & 3 \nmid k.
    \end{cases}
    $$
\end{example}

The following proposition is a special case of \cite[Theorem 1.1]{Ton18}.

\begin{proposition}[Periods of the disk potential]
\label{prop:periods_disk_potential}
    For $W_\Cl=x+y+(xy)^{-1}$ and $k \geq 0$, we have
    \begin{equation}
    \label{eq:periods_disk_potential}
        \CT\big(W^k_L\big)=\CT\big(W_\Cl^k\big)=
        \begin{cases}
            (3j)!/(j!)^3 & k=3j\\
            \phantom{(3j)}0 & 3 \nmid k.
        \end{cases}
    \end{equation}
\end{proposition}

The support of $W_L$ is the finite set of exponent vectors $v \in N$ whose monomial $z^v$ occurs with non-zero coefficient.
Its convex hull $P=\Newt(W_L)$ is the Newton polygon.
Recall that the dual polygon is given by
$$
P^\circ =\{ \xi \in M_\R \;|\; \langle v, \xi \rangle \leq 1 \text{ for all } v\in P\}.
$$
In the following we give $M_\R$ the measure in which a fundamental parallelogram of $M$ has area one.

\begin{theorem}
\label{thm:periods_Laurent_series_Galkin}
    Let $W$ be a Laurent polynomial on a rank-two lattice $N$ with periods as in \eqref{eq:periods_disk_potential}.
    Denote its support by $S=\supp W \subseteq N$ and its Newton polygon by $P=\Newt(W)$.
    Write
    $$
    W=\sum_{v \in S} c_v z^v
    $$
    and assume that $c_v>0$ for every $v \in S$.
    We write
    $$
    F(\xi) = \sum\nolimits_{v \in S} c_v e^{\langle v, \xi \rangle} 
    \qquad\text{and}\qquad
    A_W(s) = \area \{ F \leq s\}.
    $$
    Then the origin lies in the interior of $P$, $r=[N : \langle S \rangle_\Z] < + \infty,$ and $\min(F)=3$. 
    Moreover,
    \begin{equation}
    \label{eq:area_dual_polar}
        r A_W(s)=A_{W_\Cl}(s) \text{ for } s>3
    \quad\text{and}\quad
    2 r \area(P^\circ)= 9.
    \end{equation}
    If all coefficients are integers, every vertex coefficient is one.
\end{theorem}

\begin{proof}
    Write $W=\sum_{v \in S} c_v z^v$ and $P=\Newt(W)$.
    The idea is to recover from the periods the areas of the small sublevel sets of $F$, up to the factor $r$, and then use real analyticity.
    For a closely related comparison of two asymptotic expansions in one variable see Larsen \cite[Section 2]{Lar24}.

    Since the $3$rd period of $W$ satisfies $\CT(W^3)=6$, there exist $v_1,v_2,v_3 \in S$, not necessarily distinct, such that $v_1+v_2+v_3=0$.
    In particular,
    $$
    0=\frac{1}{3}(v_1+v_2+v_3) \in \Conv(S)=P.
    $$
    Denote by $P_0$ the smallest face of $P$ containing the origin, allowing for $P_0=P$.
    Whenever a sum of exponents vanishes, their average lies in $P_0$ and hence so does each of the exponents.
    We can therefore drop all monomials with exponent outside of $P_0$ without changing any of the periods.
    See also Duistermaat--van der Kallen \cite[Section 3]{DvK98}.

    Choose a basis of $\Lambda \vcentcolon= \langle S \cap P_0 \rangle_\Z$.
    Since $0$ lies in the relative interior of $P_0$, the rank $d$ of $\Lambda$ is $\dim P_0$.
    Moreover, $\CT(W)=0$, so $0$ cannot be a vertex of $P$ and hence $d$ is either one or two.
    In the dual coordinates put
    $$
    F_0(\xi)=\sum_{v \in S \cap P_0} c_v e^{\langle v,\xi \rangle}, \quad \xi \in \R^d.
    $$
    The polytope $P_0$ contains a ball of some radius $\varepsilon>0$ about the origin in $\R^d$.
    Thus, $\max_{v \in S \cap P_0} \langle v,\xi \rangle \geq \varepsilon \lvert \xi \rvert$, implying that $F_0$ is proper.
    Moreover, for $w \neq 0$ we have
    $$
    D^2F_0(\xi)[w,w]=\sum_{v \in S \cap P_0} c_v e^{\langle v,\xi \rangle} \langle v,w \rangle^2>0,
    $$
    since the exponents span $\R^d$.
    Hence, $F_0$ attains its minimum $m$ at a unique non-degenerate critical point $\xi_0$, the conifold point of Galkin \cite[Lemma]{Gal14}.
    
    Extend $F_0$ by the same formula to $\C^d$.
    For fixed $t>0$ the exponential series converges uniformly on the torus and integrating term by term gives
    \begin{equation}\label{eq:exponential_periods}
        I_W(t) \vcentcolon= \sum_{k \geq 0} \CT(W^k) \frac{t^k}{k!}
        =\frac{1}{(2\pi)^d} \int_{(\R/2\pi\Z)^d} e^{tF_0(\xi_0+i\theta)} d\theta.
    \end{equation}
    Indeed, only products with total exponent zero survive the integration and for these the shift by $\xi_0$ contributes a factor of one.
    Now,
    $$
    m-\operatorname{Re} F_0(\xi_0+i\theta)
    =\sum_{v \in S \cap P_0} c_v e^{\langle v,\xi_0 \rangle} \big(1-\cos\langle v,\theta \rangle\big).
    $$
    This is where our choice of lattice comes in.
    Since the exponents generate $\Lambda$ over $\Z$, the right-hand side vanishes only at $\theta=0$ on the torus.
    See also Galkin--Iritani \cite[Remark 6.2]{GalIri19}.

    By the real analytic Morse lemma we can choose an orientation-preserving real analytic chart $\psi$ with $\psi(0)=\xi_0$ and $F_0(\psi(u))=m+\lvert u \rvert^2$.
    Extending $\psi$ holomorphically we obtain
    $$
    F_0(\psi(z))=m+z_1^2+\ldots+z_d^2
    \qquad\text{and hence}\qquad
    F_0(\psi(iu))=m-\lvert u \rvert^2
    $$
    for real $u$ close to zero.
    Of course, $\psi(iu)$ need not lie on the torus in \eqref{eq:exponential_periods}.
    Write $B=D\psi(0)$ and $J(z)=\det D\psi(z)$.
    For $\rho>0$ sufficiently small the piece $\theta=Bu$, $\lvert u \rvert \leq \rho$, of the torus lifts to $\xi_0+iBu$.
    Consider the straight line homotopy
    $$
    \varphi_s(u)=(1-s)(\xi_0+iBu)+s\psi(iu), \quad 0 \leq s \leq 1.
    $$
    Since $\varphi_s(u)=\psi(iu)+O(\lvert u \rvert^2)$ and $dF_0(\xi_0)=0$, uniformly in $s$ we have
    $$
    \operatorname{Re} F_0(\varphi_s(u))=m-\lvert u \rvert^2+O(\lvert u \rvert^3).
    $$
    Thus on $\lvert u \rvert=\rho$ the real part is at most $m-\rho^2/2$ throughout the homotopy.
    On the compact complement of the open piece it is also strictly smaller than $m$.

    Applying Stokes' theorem to the pull-back of the closed form
    $$
    \frac{1}{(2\pi i)^d} e^{tF_0(z)} dz_1 \wedge \ldots \wedge dz_d
    $$
    under $\varphi$ therefore gives, for some $\delta>0$ and $t \to +\infty$,
    \begin{equation}\label{eq:periods_Morse_coordinates}
        I_W(t)=\frac{e^{mt}}{(2\pi)^d} \int_{\lvert u \rvert \leq \rho} e^{-t\lvert u \rvert^2} J(iu)du
        +O(e^{(m-\delta)t}).
    \end{equation}
    Indeed, the pull-backs of $dz_1 \wedge \ldots \wedge dz_d$ at the two ends are $i^d\det B\,du$ and $i^dJ(iu)du$, respectively.
    Substituting $u=w/\sqrt{t}$ and using dominated convergence we get
    $$
    \lim_{t \to +\infty} t^{d/2} e^{-mt} I_W(t)=\frac{\pi^{d/2}J(0)}{(2\pi)^d}>0.
    $$
    For $W_\Cl$ the three exponents generate $\Z^2$ and have the origin as their barycentre.
    Thus $d=2$ and by the arithmetic-geometric mean inequality $m=3$.
    Since $I_W=I_{W_\Cl}$, comparing first the exponential factors and then the powers of $t$ gives $m=3$ and $d=2$ also for $W$.

    In particular, $P_0=P$, the origin lies in the interior of $P$ and $\Lambda$ has finite index $r$ in $N$.
    Write the chosen basis of $\Lambda$ as the columns of a matrix $D$ in a basis of $N$.
    Then $F(\xi)=F_0(D^{\mathsf T}\xi)$ and $\lvert \det D \rvert=r$, so that
    $$
    \min(F)=3 \qquad\text{and}\qquad \area\{F_0 \leq s\}=r A_W(s).
    $$

    We now use the same Morse chart to compute the area of $\{F_0 \leq s\}$.
    Write $q_\theta=(\cos\theta,\sin\theta)$ and define $h_W$ near zero by
    $$
    h_W(z^2)=\frac{1}{2}\int_0^{2\pi} J(zq_\theta)d\theta.
    $$
    The right-hand side is holomorphic and even in $z$, as is seen by replacing $\theta$ by $\theta+\pi$.
    Thus, $h_W$ is well defined and holomorphic.
    By properness and uniqueness of the minimum the whole sublevel set $\{F_0 \leq 3+\varepsilon\}$ lies in the chart for $\varepsilon>0$ sufficiently small.
    Using polar coordinates and putting $y=\lvert u \rvert^2$ we obtain
    $$
    r A_W(3+\varepsilon)=\int_{\lvert u \rvert^2 \leq \varepsilon} J(u)du=\int_0^\varepsilon h_W(y)dy.
    $$
    Doing the very same computation in \eqref{eq:periods_Morse_coordinates} gives
    $$
    \int_{\lvert u \rvert \leq \rho} e^{-t\lvert u \rvert^2} J(iu)du
    =\int_0^{\rho^2} e^{-ty} h_W(-y)dy.
    $$

    Choose first $\rho>0$ and then $\delta>0$ sufficiently small so that \eqref{eq:periods_Morse_coordinates} holds for both polynomials.
    Since $I_W=I_{W_\Cl}$, subtracting gives
    $$
    \int_0^{\rho^2} e^{-ty}\big(h_W(-y)-h_{W_\Cl}(-y)\big)dy=O(e^{-\delta t}).
    $$
    Assume that the first non-zero term of the difference in brackets is $c y^k$.
    Multiply by $t^{k+1}$ and substitute $x=ty$.
    Then the right-hand side converges to zero, whereas by dominated convergence the left-hand side converges to
    $$
    c\int_0^{+\infty} e^{-x}x^k dx=c\,k! \neq 0.\footnotemark
    $$
    \footnotetext{Indeed, the difference divided by $y^k$ extends continuously across zero and is bounded on $[0,\rho^2]$.}
    Thus, $h_W=h_{W_\Cl}$ near zero and, since the index for $W_\Cl$ is one, $r A_W(s)=A_{W_\Cl}(s)$ for $s$ close to three from above.

    Both sides are real analytic for $s>3$.
    Indeed, in each direction $q_\theta$ there is a unique $R(s,\theta)>0$ with $F_0(\xi_0+R(s,\theta)q_\theta)=s$.
    By strict convexity the radial derivative there is positive, so $R$ is real analytic by the implicit function theorem.
    By compactness of the circle the radii extend holomorphically in $s$ to a common neighbourhood of each $s_0>3$, with a uniform bound.
    Hence $r A_W(s)=\frac{1}{2}\int_0^{2\pi} R(s,\theta)^2 d\theta$ is real analytic.
    The same argument applies to $W_\Cl$, so the first equality in \eqref{eq:area_dual_polar} holds on the whole of $(3,+\infty)$.

    To see the second equality, put $c=\min_{v \in S} c_v$ and $C=\sum_{v \in S} c_v$.
    Estimating the summands of $F$ separately gives, for $b>\log C$,
    $$
    (b-\log C)P^\circ \subseteq \{F \leq e^b\} \subseteq (b-\log c)P^\circ.
    $$
    Taking areas, dividing by $b^2$ and letting $b \to +\infty$ yields
    $$
    r \area(P^\circ)=\lim_{b \to +\infty}\frac{r A_W(e^b)}{b^2}
    =\lim_{b \to +\infty}\frac{A_{W_\Cl}(e^b)}{b^2}=\frac{9}{2},
    $$
    since the dual polygon for $W_\Cl$ is the triangle with vertices $(1,1),(-2,1)$ and $(1,-2)$.

    Lastly, assume that all $c_v$ are integers.
    Then $\{F \leq e^b\} \subseteq bP^\circ$ for $b>0$.
    We claim that the area missing from $bP^\circ$ stays bounded as $b \to +\infty$.
    By \eqref{eq:area_dual_polar} it suffices to see this for the Clifford torus, since for $b>\log 3$ we have
    \begin{equation}\label{eq:area_missing_from_polar}
        r\big(b^2\area(P^\circ)-A_W(e^b)\big)=\frac{9}{2}b^2-A_{W_\Cl}(e^b).
    \end{equation}
    Denote the three numbers $\xi_1,\xi_2,-\xi_1-\xi_2$ in decreasing order by $x,y,z$.
    On the missing part of the dilated Clifford triangle we have $x \leq b$ and
    $$
    e^b < e^x+e^y+e^z \leq e^x(1+2e^{y-x}).
    $$
    Thus, in the coordinates $u=b-x$ and $w=x-y$ we have
    $$
    0 \leq u < \log(1+2e^{-w}) \leq 2e^{-w} \qquad\text{and}\qquad w \geq 0.
    $$
    For each of the six orderings the change of coordinates has Jacobian of absolute value one.
    Hence the missing area is at most $6\int_0^{+\infty}2e^{-w}dw=12$.\footnote{In fact, the right-hand side of \eqref{eq:area_missing_from_polar} converges to $3\zeta(2)=\pi^2/2$ by Fang--Wang--Zhou \cite[Example 3.4 and Proposition 4.2]{FWZ23}.
    In their notation take $\lambda_1=\lambda_2=\lambda_3=1$, fix $\varepsilon>0$ sufficiently small, put $b=(1-\varepsilon)\lvert\log t\rvert$ and use $\xi=(\log t)x$.}

    Now assume that $c_v>1$ for some vertex $v$ of $P$.
    Denote by $D_v$ the triangle with apex at the origin and base the side of $P^\circ$ given by $\langle v,\xi \rangle=1$.
    Since $\langle v,\xi \rangle \leq b-\log c_v$ on $\{F \leq e^b\}$, for $b>\log c_v$ the whole of $bD_v \setminus (b-\log c_v)D_v$ is missing.
    Its area is $\big(b^2-(b-\log c_v)^2\big)\area(D_v)$, which tends to infinity as $b \to +\infty$.
    This contradicts the above bound.
\end{proof}

\begin{corollary}
\label{cor:vertex_primitive}
    Each vertex of $\Newt(W_L)$ is primitive and has coefficient one.
\end{corollary}

\begin{proof}
    The non-zero $n_v$ are positive integers by \cref{prop:coeff_pos}.
    \cref{thm:periods_Laurent_series_Galkin} gives that every vertex coefficient is equal to one. 
    If $v=k v_0$ with $v_0$ primitive, \cref{lma:divisibility} gives $k \mid 1$.
\end{proof}

\subsection{Adjunction and the Newton polygon}

Fix an exterior almost complex structure $J_e$ as in \cref{subsec:neck_stretching} in the following and denote $T_v=\lvert v \rvert$ as before.
The negative end of a plane in the Maslov-two class $\beta_v$ limits to an orbit projecting in direction $-v$ and truncation induces the opposite orientation on its boundary.
Its straight collar is therefore
\begin{equation}
\label{eq:collar_ext_plane}
    q \in C_v,\quad
    p=sd_v,\quad
    s=-p(v)=T_v\lvert p \rvert.
\end{equation}

\begin{lemma}[Straightening finitely many ends]
\label{lma:straightenting_ends}
    A finite collection of distinct immersed planes with simple ends, and different phases at each repeated slope, compactifies after straightening to immersed symplectic disks with collars as in \eqref{eq:collar_ext_plane}.
    Their interior intersections, including intersections between distinct branches of a single disk, are precisely the intersections of the original planes and have positive local multiplicity.
\end{lemma}

\subsection{Closing the planes by a surface of section}
We now compute the intersections between the straightened planes by a simple application of ordinary adjunction to a closed symplectic immersion.
The cap of the planes will be a surface of section for the geodesic flow. 
Its Euler characteristic is determined by the same polygon that occurs in the period calculation.

Let $Q \subseteq M_\R$ be a convex lattice polygon with the origin in its interior. 
Write $v_i$ for its primitive inward normals in cyclic order and $m_i$ for the lattice lengths of its sides.
In the end we will take $Q=-kP^\circ$ and realise each length $m_i$ by choosing that many \emph{distinct} planes at $v_i$.

\begin{lemma}
\label{lma:adj_capped_planes}
    For each $i$ take $m_i$ planes in $\beta_{v_i}$ as in \cref{lma:straightenting_ends}, with pairwise distinct phases at that slope and define $b=\sum_i m_i$.
    These planes can be truncated and joined to an embedded symplectic cap, which yields a closed symplectic immersion of class $dH$, where $3d=b$.
    If $\delta$ is the sum of the local intersection multiplicities over all unordered pairs of distinct branches then
    \begin{equation}
    \label{eq:adjunction_eq}
        d^2=2 \area(Q) + 2\delta.
    \end{equation}
\end{lemma}

\begin{proof}
    A plane truncated at its straight end has boundary class $v_i$ and therefore the cap must have the Reeb orientation of class $-v_i$.
    Because $Q$ is a polygon we know that ${\sum_i m_i v_i=0}$.
    This is because $Q$ is a closed polygon and the lattice isomorphism $I:N \to M$ defined by $v \xmapsto{\quad} \det(v,\cdot)$ takes $-m_iv_i$ to the corresponding positively oriented edge of $Q$.
    
    Denote by $\Gamma$ the link of the chosen Reeb orbits in $Y=S^*T$.
    It is null-homologous in $Y=T \times S^1$, since the base classes sum to zero and the direction is constant on each orbit.
    Its polygon in the sense of \cite[Definition 3-2]{Deho15} is $I^{-1}Q$ up to integral translation.
    In particular, it has an interior lattice point.

    By Dehornoy's theorem for the flat torus \cite[Théorème 1.1]{Deh12} and \cite[Theorem 3-12]{Deho15} the prescribed link $\Gamma$ bounds an embedded Birkhoff section $S \subseteq Y$, whose genus is the number of interior lattice points $j(Q)$.
    The number of boundary circles is $b=\sum_i m_i$, the number of boundary lattice points.
    Pick's formula therefore gives
    $$
    \chi(S)=2-2j(Q)-b=-2\area(Q).
    $$
    Orient $S$ with boundary in the Reeb direction.
    Then, transversality makes $d\alpha$ non-vanishing in its interior, and Stokes' theorem makes it positive since 
    $$
    \int_S d\alpha = \int_{\partial S} \alpha > 0.
    $$
    We want to apply the ordinary adjunction formula for symplectic surfaces to the thereby obtained surface.
    In order to do so we need to make the cap symplectic.

    Choose $r_+> 0$ sufficiently small so that the planes are straight in the sense of \eqref{eq:collar_ext_plane} on $\{0 < r \leq r_+\}$.
    Then truncate each plane at $r=r_+$, so that the union of their boundary circles is $\{r_+\} \times \Gamma$.
    Fix $0<r_-<r_+$ and consider the piecewise smooth surface
    $$
    \widehat{S}=\big(\{r_-\} \times S\big) \cup \big([r_-,r_+] \times \Gamma\big).
    $$
    Since $S$ is transverse to the Reeb flow in its interior the restriction of $\omega=d(r\alpha)$ to $\{r_-\} \times S^\circ$, where $S^\circ$ denotes the interior of $S$, is symplectic.
    It remains to smooth the corners along $\{r_-\} \times \Gamma$.
    Choose a collar parametrisation
    $$
    F:S^1 \times [0,\varepsilon) \xrightarrow{\quad} S
    $$
    of a boundary component of $S$, where $F(\tau,0)$ parametrises the corresponding Reeb orbit in the Reeb direction.
    Shrinking $\varepsilon >0$ if necessary, we have 
    $$
    \alpha(F_\tau) >0
    \qquad\text{and}\qquad
    d\alpha(F_\tau,F_h)>0 \quad\text{for }h>0.
    $$
    In the coordinates $(\tau,r,h)$ given by $(\tau,r,h) \xmapsto{\quad} \big(r,F(\tau,h)\big)$, the surface $\widehat{S}$ is locally the product of $S^1$ with the two coordinate segments
    $$
    \{h=0,\; r\geq r_-\} \cup \{r=r_-,\; h\geq 0\}.
    $$
    Round their common corner in the $(r,h)$-plane by a smooth embedded curve $t \xmapsto{\quad} \big(r(t),h(t)\big)$ agreeing with the original segments outside a small neighbourhood of $(r_-,0)$ and satisfying
    $$
    r'(t) \leq 0, \quad
    h'(t) \geq 0 \quad
    \text{and}\quad
    \big(r'(t),h'(t)\big) \neq (0,0).
    $$
    The resulting surface is symplectic since
    $$
    \omega(\partial_\tau,\partial_t)=-r'(t)\alpha(F_\tau) + r(t)h'(t)d\alpha(F_\tau,F_h) >0.
    $$
    Indeed, wherever $h=0$ we have $r'<0$.
    Performing this construction in disjoint collars of all boundary components gives an embedded symplectic cap which agrees with the straightened planes near $r=r_+$ and therefore the gluing introduces no additional intersections.
    
    Write $u: \Sigma \xrightarrow{\quad} X$ for the resulting symplectic immersion of the closed surface.
    Gluing $b$ disks to the respective boundary components of $S$ lets us calculate the genus of $\Sigma$:
    $$
    \chi(\Sigma)=b-2\area(Q).
    $$
    The cap has the same area as the removed collars by Stokes' theorem, since their oriented outer boundaries agree and $\lambda_\can|_L=0$.
    Thus,
    $$
    [u]=u_*[\Sigma]=dH 
    \qquad\text{and}\qquad
    3d = \int_\Sigma u^*\omega=b=\langle c_1(TX),[u]\rangle,
    $$
    where the second sequence of equalities follows from the fact that we started the construction with $b$ Maslov-two disks.
    The immersed adjunction formula, see for example \cite[Section 2.1]{Wendl20}, gives 
    $$
    d^2=\langle c_1(TX),[u]\rangle-\chi(\Sigma) + 2\delta = 2\area(Q) + 2\delta.
    $$
    At tangencies the local intersection degree is preserved by a localised push-off.
    All such tangencies lie on the unchanged holomorphic part by \cref{lma:straightenting_ends}, so each term contributes positively.
\end{proof}

\begin{remark}
    In the lemma above the part using Dehornoy's construction can also be replaced by a tropical construction, using a slight adaption of Mikhalkin's pair-of-pants construction \cite{Mik04}.
\end{remark}

\begin{corollary}[Equality and disjointness]
\label{cor:equal_disjointness_vertex_planes}
    The support of $W_L$ generates $N$ and $\area(P^\circ)=9/2$.
    Moreover, every vertex plane is embedded and planes at different vertices, or at different phases of a single vertex, are disjoint.
\end{corollary}

\begin{proof}
    Take finitely many vertex planes, with distinct phases at a vertex if there are multiple planes at a single vertex. 
    Choose $k>0$ sufficiently large so that $Q=-k\Newt(W_L)^\circ$ is integral and each side has lattice length $m_i$.

    Denote the area of $P^\circ$ by $C=\area(P^\circ)$.
    The side with normal $v_i$ has Euclidean length $m_i\lvert v_i \rvert$ and distance $k/\lvert v_i \rvert$ from the origin.
    Summing the areas of the triangles with apex at the origin gives 
    $$
    k^2C=\frac{k}{2} \sum\nolimits_i m_i \quad\text{and}\quad d=\frac{2kC}{3}.
    $$
    Hence, \eqref{eq:adjunction_eq} gives
    $$
    0 \leq 2\delta= d^2 - 2 k^2C=2k^2 C \left(\frac{2C}{9}-1\right),
    $$
    which implies $C \geq 9/2$.
    In \cref{thm:periods_Laurent_series_Galkin} we showed that $[N : \langle \supp W_L \rangle_\Z]\,C=9/2$, which implies that the index is equal to one and $\delta=0$.
    In particular, no two distinct branches of the prescribed planes meet.
    A proper injective immersion is an embedding, proving the claim.
\end{proof}

\subsection{The circle of planes and its compactification}
For the passage from a family of disjoint planes to a solid torus we follow the construction for split ruling classes in \cite[Propositions 5.11 and 5.16]{RizGoodIvr16}.

For each vertex $v$ let $\cm_v$ denote the unparametrised vertex planes in $\beta_v$ and $e_\infty:\cm_v \xrightarrow{\quad} \cc_v$ the limiting phase.
By \cref{prop:orbit_evaluation_ends} this map is onto and is a local diffeomorphism.

\begin{proposition}
    We have that $e_\infty:\cm_v \xrightarrow{\quad} \cc_v$ is a diffeomorphism.
\end{proposition}

\begin{proposition}
\label{prop:walls_from_vertices}
    Each vertex $v$ of the Newton polygon $P$ gives a smoothly embedded solid torus $V_v$ with boundary $L$ and embedded symplectic disk pages of class $\beta_v$ and area one.
    Assume that $v_1,\ldots,v_m$ are the meridians.
    Moreover, these solid tori have pairwise disjoint interiors and their page collars in a common cotangent neighbourhood are
    \begin{equation}
    \label{eq:collar_in_Weinstein}
        \Gamma_i(C_{v_i},I) =\{ (q,sc_i) \in T^*T \;|\; q \in C_{v_i}, s\in I\}
        \quad\text{and}\quad
        c_i=d_i=-\frac{v_i}{\lvert v_i \rvert^2},
    \end{equation}
    where $C_{v_i}=q_0 + (\R/\Z)v_i$ and $I=[0,s_0]$ for some $s_0 > 0$, meaning that $s$ measures the area from $L$.
    Then, each $v_i$ is primitive and together they positively span $N_\R$.
\end{proposition}

\section{From walls to Markov numbers}
\label{sec:walls_to_Markov_numbers}

\subsection{The number of walls and chambers}

Write $V_1,\ldots,V_m$ for the walls obtained in \cref{prop:walls_from_vertices}, i.e.\ embedded solid tori that are foliated by embedded symplectic Maslov-two disks and have pairwise disjoint interiors.
Their common boundary is the column $L$.
Denote by $v_i \in N$ the meridian of $V_i$, i.e.\ the boundary class of a symplectically oriented page of $V_i$.
The $v_i$ are precisely the vertices of $P$.
Order the $v_i$ counter-clockwise in the orientation of $N_\R$ fixed by our basis.
By the same proposition they are primitive, lie on distinct rays and positively span $N_\R$.
Complete each $v_i$ to a positively oriented integral basis $(v_i,n_i)$ and denote by $D_{i,\tau_0}$ the page whose oriented boundary circle is $C_{v_i}=\tau_0 n_i + (\R/\Z)v_i$, where $\tau_0 \in \R/\Z$.
On its collar we have, as in \cref{subsec:phase_exterior},
$$
q=\theta v_i + \tau_0 n_i,\quad
p=s d_i,\quad
d_i=-v_i/\lvert v_i \rvert^2, \quad
0 \leq s \leq s_0.
$$
The covector rays through $d_i$ occur in the same cyclic order as the meridians. Indeed, the flat identification preserves orientation and simultaneous negation is a half-turn.

\begin{figure}[htb]
  \begin{center}
    \begin{tikzpicture}[scale=0.8]

    \begin{scope}[shift={(-9,0)}]
        \filldraw[dashed, draw=black, fill=gray, fill opacity=0.6]
        (2,2) circle (0.7);
        \filldraw[dashed, draw=black, fill=gray, fill opacity=0.6]
        (-2,1.8) -- (-2,2.2) -- (1,2.2) to[out=0,in=210] (1.8,2.4) to[out=30,in=225] (2.8,3.2) -- (3.8,4.2) --
        (4.2,3.8) -- (2.65,2.25) to[out=225,in=180] (2.8,2.2)-- (6,2.2) --
        (6,1.8) -- (3,1.8) to[in=45,out=180] (2.4,1.6) to[in=90,out=225] (2.2,1) -- (2.2,-2) --
        (1.8,-2) -- (1.8,1) to[out=90,in=-45] (1.6,1.6) to[out=135,in=0] (1,1.8) -- (-2,1.8) -- cycle;
        \draw[thick, blue]
            (-2,2) -- (2,2)
            (2,-2) -- (2,2)
            (2,2) -- (4,4)
            (2,2) -- (6,2);
        \node at (1,1) {\tiny $U$};
        \draw[->]
            (6,2.1) -- (5,2.1) node[above]{\tiny $v_4$};
        \draw[->]
            (2.1,-2) -- (2.1,-1) node[right]{\tiny $v_3$};
        \draw[->]
            (4.1,3.9) -- (3.5,3.3) node[below right]{\tiny $v_1$};
        \draw[->]
            (-2,2.1) -- (-1,2.1) node[above]{\tiny $v_2$};
        \fill[black] (2,2) circle (2pt);
        \node at (1.75,2.3) {\tiny $L$};
    \end{scope}
    \end{tikzpicture}
    \caption{A cotangent fibre of a normal neighbourhood $U$ of a hypothetical collection of four walls. The blue rays point in the directions $d_i$ and the arrows indicate the meridians $v_i$ under the flat identification. We rule out this configuration in \cref{prop:three_walls}.}
    \label{fig:normal_neigh_walls}
  \end{center}
\end{figure}
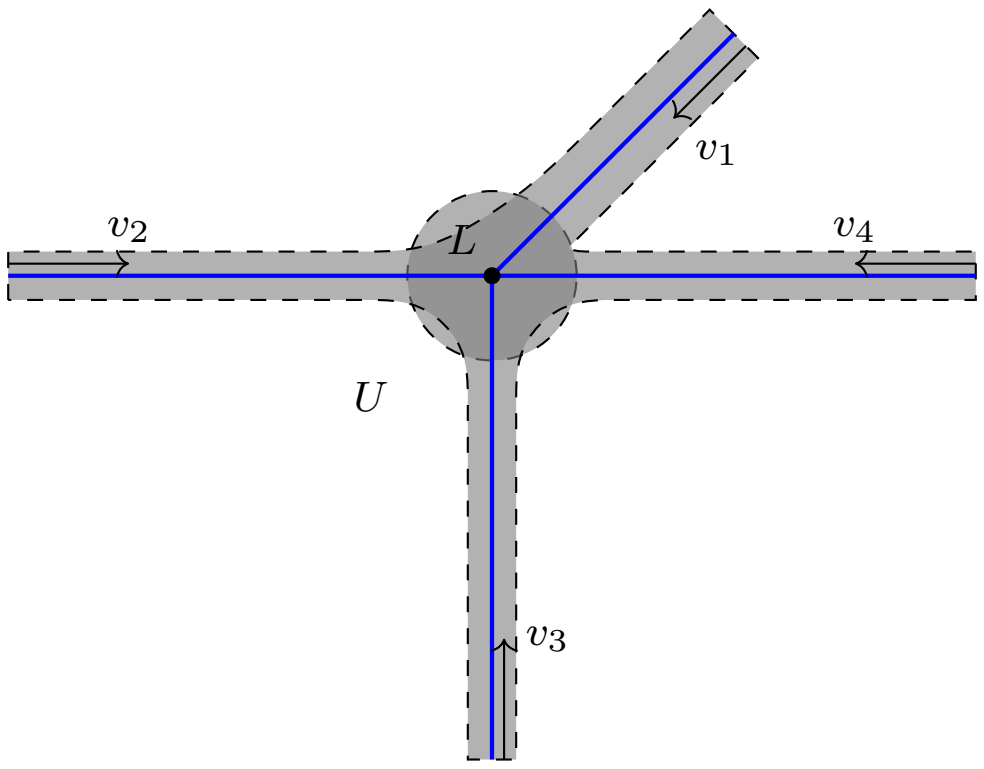

Take a normal neighbourhood $U$ of $\cs \vcentcolon= V_1 \cup \ldots \cup V_m$ as shown in \cref{fig:normal_neigh_walls}.
To this end, take a small cotangent disk bundle around $L$ in the Weinstein chart and thicken the part of each wall outside this disk bundle by a short normal interval.
The normal line bundle of each wall is trivial since both the wall and $X$ are orientable.
The truncated walls are compact and disjoint, so we can choose their thickenings to be pairwise disjoint and to agree with the product structure on the collars.
Rounding the corners gives $U$.

Let us first investigate this configuration from the viewpoint of integral homology.
Define $V:\Z^m \to N$ by sending $e_i$, the $i$th standard basis vector of $\Z^m$, to $v_i$.
By construction the neighbourhood $U$ deformation retracts onto $\cs$, fixing $L$.
Indeed, collapse the normal intervals of the thickenings and retract each cotangent disk onto the union of the radial segments, collapsing the attaching arcs to their midpoints.
The collars give a neighbourhood of $L$ in $\cs$ which deformation retracts onto $L$.
Collapsing the column $L$ to a point gives $\cs/L \cong \bigvee\nolimits_i (V_i/\partial V_i)$ and hence
$$
H_k(U,L;\Z) \cong \bigoplus\nolimits_i H_k(V_i,\partial V_i;\Z).
$$
The long exact sequence of the pair $(V_i,\partial V_i)$ gives
$$
H_3(V_i,\partial V_i;\Z)\cong\Z, \quad
H_2(V_i,\partial V_i;\Z)\cong\Z \quad\text{and}\quad
H_1(V_i,\partial V_i;\Z)=0.
$$
In degree three, the generator is the fundamental class $[V_i]$ of the solid torus, and we orient each $V_i$ so that $\partial[V_i]=[L]$.
In degree two, the generator is the class of one page $[D_{i,\tau_0}]$, since a page meets a core circle once.
Its boundary is the meridian $\partial[D_{i,\tau_0}]=v_i \in H_1(L;\Z)$.
In particular, we have
$$
H_3(U,L;\Z)\cong\Z^m, \quad
H_2(U,L;\Z)\cong\Z^m \quad\text{and}\quad
H_1(U,L;\Z)=0.
$$

Now consider the long exact sequence of $(U,L)$ with integral coefficients.
By the above the relevant part is
\begin{equation}\label{eq:les_algebraic_topology_lma}
    0 \longrightarrow H_3(U)
    \longrightarrow \hspace{0.5em}\underbrace{\Z^m}_{\mathclap{\langle [V_1],\ldots,[V_m]\rangle}}\hspace{0.5em}
    \xlongrightarrow{\partial} \Z[L]
    \longrightarrow H_2(U)
    \longrightarrow \hspace{0.5em}\underbrace{\Z^m}_{\mathclap{\langle [D_{1,\tau_0}], \ldots ,[D_{m,\tau_0}] \rangle}}\hspace{0.5em}
    \xlongrightarrow{V} N
    \longrightarrow H_1(U) \longrightarrow 0.
\end{equation}
By our choice of orientations we have
$$
\partial(k_1,\ldots,k_m)=(k_1 + \ldots + k_m)[L]
$$
and therefore $\partial$ is surjective and $H_2(L) \to H_2(U)$ is zero.
By exactness of \eqref{eq:les_algebraic_topology_lma}, this means that the next map $H_2(U) \to \Z^m$ is injective, and its image is the kernel of
$$
V:\Z^m \to N, \quad (k_1,\ldots,k_m) \mapsto \sum\nolimits_i k_i v_i.
$$
This yields
$$
H_2(U;\Z) \cong \ker V, \quad H_1(U;\Z) \cong \coker V \cong N/\langle v_1,\ldots,v_m\rangle.\footnotemark
$$
\footnotetext{Geometrically this just means that a relation $\sum_i k_i v_i=0$ determines a unique class in $H_2(U)$. Indeed, take the corresponding signed sum of pages. Its boundary is then null-homologous in $L$, so it can be capped by a two-chain in $L$. Two choices of cap differ by a two-cycle in $L$, whose class is a multiple of $[L]$. This multiple vanishes in $H_2(U)$ since $L$ bounds each $V_i$.}
The meridians span $N_\R$, meaning that $V$ has rank two.
Therefore,
$$
H_2(U;\Z) \cong \Z^{m-2} \quad\text{and}\quad b_2(U)=m-2.
$$

\begin{proposition}
\label{prop:three_walls}
    There are exactly three walls.
    In particular, the Newton polygon $P$ is a triangle.
\end{proposition}

\begin{proof}
    In the counter-clockwise direction consider two consecutive walls $V_i$ and $V_j$.
    Each thickened wall contributes two solid tori to $\partial U$, one on either side of the wall.
    The arc of the cotangent fibre circle between the thickenings of $V_i$ and $V_j$ gives a copy of $L \times [0,1]$ joining the two solid tori facing this sector.
    Each solid torus occurs exactly once, so there is one component $Y_{ij}$ of $\partial U$ for each pair of consecutive walls.
    Thus $Y_{ij}$ is topologically given by two solid tori glued along $L$.
    Since the angular coordinate $q$ stays fixed along the intervening arc, their meridians represent $v_i$ and $v_j$ on the same copy of $L$.

    Because the meridians positively span $N_\R$, the angle between any two consecutive rays is strictly smaller than $\pi$.
    Indeed, otherwise all meridians would lie in a closed half-plane.
    Hence $\det(v_i,v_j)>0$.
    The genus-one Heegaard splitting above therefore gives a lens space $Y_{ij}$, including the case of $S^3$ if $\det(v_i,v_j)=1$.
    In particular, we have
    $$
    H_1(Y_{ij};\Z) \cong N/\langle v_i,v_j \rangle \cong \Z/\det(v_i,v_j)\Z.
    $$
    The first isomorphism follows from Mayer--Vietoris, since the maps from $H_1(L;\Z)$ to the first homology groups of the two solid tori are the quotients by $\Z v_i$ and $\Z v_j$, respectively.
    For the second, first take the quotient by $\Z v_i$.
    Since $(v_i,n_i)$ is a positively oriented integral basis, the resulting group is $\Z$ with generator $[n_i]$, and $[v_j]=\det(v_i,v_j)[n_i]$.

    Now consider $E=X\setminus U^\circ$ and $Y=\partial U$.
    Each component $Y_{ij}$ of $Y$ is a rational homology sphere.
    Applying Mayer--Vietoris over $\Q$ to a thickening of $E$ and $U$ yields
    \begin{equation*}
        \ldots \longrightarrow
        \underbrace{H_2(Y;\Q)}_{0}
        \longrightarrow H_2(U;\Q) \oplus H_2(E;\Q)
        \longrightarrow H_2(X;\Q) \longrightarrow \underbrace{H_1(Y;\Q)}_{0}
        \longrightarrow \ldots.
    \end{equation*}
    Hence, the middle map is an isomorphism.
    Since $H_2(X;\Q)\cong \Q$ is generated by the class of a complex line, taking dimensions gives
    $$
    1=b_2(U)+b_2(E)=m-2+b_2(E).
    $$
    This immediately implies $m\leq 3$, because $b_2(E) \geq 0$.
    On the other hand, positively spanning a plane requires at least three walls.
    We therefore conclude that
    $$
    m=3, \quad b_2(U)=1, \quad b_2(E)=0.
    $$
    Since we constructed one wall for each vertex of $P$, the Newton polygon is a triangle.
\end{proof}

\begin{remark}
\label[remark]{rmk:three_chambers}
    It is not a priori obvious that this proof also yields that there are exactly three chambers, each a rational homology ball.
    To see this, continue with rational coefficients and consider the degree-zero part of the Mayer--Vietoris sequence for $(U,E)$.
    Since $H_1(X;\Q)=0$, we have
    \begin{equation}
        0 \longrightarrow
        H_0(Y;\Q) \longrightarrow
        H_0(U;\Q) \oplus H_0(E;\Q) \longrightarrow
        H_0(X;\Q) \longrightarrow 0.
    \end{equation}
    Both $U$ and $X$ are connected, and $Y$ has three connected components.
    Hence, $E$ also has three components.
    Each meets $Y$, since a component disjoint from $Y$ would be both open and closed in $X$.
    Thus each has exactly one of the lens spaces as its boundary.
    Moreover, $H_1(Y;\Q)=H_1(X;\Q)=0$ gives $H_1(E;\Q)=0$ by Mayer--Vietoris, and we already know $H_2(E;\Q)=0$.
    For each component $E_i$ of $E$ the universal coefficient theorem therefore gives $H^1(E_i;\Q)=0$.
    Since $E_i$ and $\partial E_i$ are connected, the restriction $H^0(E_i;\Q) \to H^0(\partial E_i;\Q)$ is an isomorphism.
    The long exact sequence of the pair gives $H^1(E_i,\partial E_i;\Q)=0$, so Poincaré--Lefschetz duality yields $H_3(E_i;\Q)=0$.
    Finally, $H_4(E_i;\Q)=0$ since $E_i$ has non-empty boundary.
    Hence each chamber is a rational homology ball.
\end{remark}

\subsection{The Markov triple and the marking}

By \cref{prop:three_walls} we know that there are exactly three walls and by \cref{rmk:three_chambers} there are exactly three chambers.
Denote by $B_i$ the closed chamber opposite to $V_i$, i.e.\ the component of $E=X\setminus U^\circ$ with boundary $Y_{jk}$ for $(i,j,k)$ a cyclic permutation of $(1,2,3)$.
Moreover, define
$$
(a,b,c) \vcentcolon= \big(\lvert H_1(B_1;\Z) \rvert, \lvert H_1(B_2;\Z) \rvert, \lvert H_1(B_3;\Z) \rvert \big).
$$

\begin{proposition}
\label{prop:Markov_numbers_from_walls}
    Each $B_i$ has vanishing integral second homology and its first integral homology is cyclic.
    The integers $a,b,c$ are pairwise coprime and satisfy
    $$
    \big( \det(v_2,v_3), \det(v_3,v_1), \det(v_1,v_2) \big) = \big( a^2, b^2, c^2 \big),
    \quad a^2 + b^2 + c^2 = 3abc.
    $$
    The ordered meridians give an isomorphism $\Z^3/\Z(a^2,b^2,c^2) \to N$, via $[e_i] \mapsto v_i$, where $e_i$ denotes the $i$th standard basis vector of $\Z^3$.
\end{proposition}

\begin{proof}
    The integral homology calculation follows closely the proof of \cite[Lemma 3.1]{Owe20}.
    We give it here for the sake of completeness, including the case of boundary $S^3$, which is excluded by the convention in \cite[Section 3]{Owe20}.

    We remove the interiors of the three chambers from $X$ one by one, keeping track of the index at each removal.
    Suppose that the exterior $Z$ after removing the interiors of some of the chambers satisfies $H_1(Z;\Z)=0$ and $H_2(Z;\Z)\cong \Z$.
    This holds for $Z=X$.
    For the next step write $Z=Z' \cup_{Y_{jk}} B_i$, where $Z'=Z\setminus B_i^\circ$.
    For the rest of this proof we work with $\Z$-coefficients and abbreviate $Y=Y_{jk}$ and $B=B_i$ at each step.
    Applying Mayer--Vietoris to $Z' \cup B$ gives the exact sequence
    \begin{equation}\label{eq:les_EBY}
        0 \longrightarrow
        H_2(Z') \oplus H_2(B) \longrightarrow
        H_2(Z) \longrightarrow
        H_1(Y) \longrightarrow
        H_1(Z') \oplus H_1(B) \longrightarrow
        0,
    \end{equation}
    because $H_2(Y)\cong 0$ and $H_1(Z)\cong 0$.
    This shows that $H_2(B)$ injects into $H_2(Z)$.
    Since $B$ is a rational homology ball, $H_2(B)$ has rank zero and thus $H_2(B)=0$, because every non-zero subgroup of $\Z$ has rank one.
    Set $n\vcentcolon=\lvert H_1(B) \rvert$ and recall that by Poincaré--Lefschetz duality we have
    $$
    H_2(B,Y) \cong H^2(B) \quad\text{and}\quad H_1(B,Y) \cong H^3(B).
    $$
    Moreover, for $H^2(B)$ the short exact sequence from the universal coefficient theorem is
    \begin{equation}\label{eq:les_ext_ration_homology_ball}
        0 \longrightarrow
        \Ext\big(H_1(B),\Z\big) \longrightarrow
        H^2(B) \longrightarrow
        \Hom \big(H_2(B),\Z\big)
        \longrightarrow 0.
    \end{equation}
    Since $H_2(B)=0$, we obtain
    $$
    H_2(B,Y) \cong H^2(B) \cong \Ext\big(H_1(B),\Z\big).
    $$
    Since $B$ is a rational homology ball, $H_3(B)$ has rank zero and hence $\Hom\big(H_3(B),\Z\big)=0$.
    Together with $H_2(B)=0$ this gives $H^3(B)=0$ by the integral universal coefficient theorem.
    Poincaré--Lefschetz duality therefore gives $H_1(B,Y)=0$.
    The relevant part of the long exact sequence for $(B,Y)$ is
    \begin{equation*}
        0
        \longrightarrow H_2(B,Y)
        \longrightarrow H_1(Y)
        \longrightarrow H_1(B)
        \longrightarrow 0,
    \end{equation*}
    which, using the isomorphisms above, becomes
    \begin{equation}\label{eq:les_order_lens_space}
        0 \longrightarrow
        \Ext\big(H_1(B),\Z\big) \longrightarrow
        H_1(Y) \longrightarrow
        H_1(B) \longrightarrow
        0.
    \end{equation}
    This establishes two things.
    First, $H_1(B)$ is cyclic because it is a quotient of the cyclic group $H_1(Y)$, which implies $H_1(B) \cong \Z/n$.
    Second, $\Ext\big(\Z/n,\Z\big)\cong \Z/n$, meaning that \eqref{eq:les_order_lens_space} gives $\lvert H_1(Y) \rvert = n^2$.
    Thus the boundary inclusion induces a surjection
    $$
    H_1(Y)\cong \Z/n^2 \longrightarrow H_1(B) \cong \Z/n.
    $$

    To complete the induction we still need to compute $H_1(Z')$ and $H_2(Z')$.
    By \eqref{eq:les_EBY}, there is a surjection $\Z/n^2 \to H_1(Z') \oplus \Z/n$.
    Consequently $H_1(Z') \oplus \Z/n$ is cyclic and its order divides $n^2$, which implies $H_1(Z')=0$.\footnote{Writing $\ell=\lvert H_1(Z') \rvert$, we know that $\ell n$ divides $n^2$, i.e.\ $\ell \mid n$. Since $H_1(Z') \oplus \Z/n$ is cyclic, $\gcd(\ell,n)=1$. Indeed, a prime $p$ dividing both orders would give a subgroup $(\Z/p)^2$ inside a cyclic group. Hence $\ell=1$.}
    Using this and $H_2(B)=0$, the sequence \eqref{eq:les_EBY} simplifies to
    $$
    0 \longrightarrow
    H_2(Z') \longrightarrow
    H_2(Z) \xlongrightarrow{\delta}
    \Z/n^2 \longrightarrow
    \Z/n \longrightarrow
    0.
    $$
    Exactness of this sequence now identifies
    $$
    H_2(Z)/\im\big(H_2(Z')\big) \cong \im(\delta) \cong \ker\big( \Z/n^2 \longrightarrow \Z/n\big) \cong \Z/n.
    $$
    Since $H_2(Z)\cong \Z$, the image of $H_2(Z')$ is its unique subgroup of index $n$.
    Thus $H_1(Z')=0$ and $H_2(Z')\cong \Z$, and a generator of $H_2(Z')$ maps to $n$ times a generator of $H_2(Z)$.

    Starting with $H_2(X)=\Z H$, where $H$ is the class of a complex line, remove the interiors of $B_1,B_2,B_3$ successively.
    The images in $H_2(X)$ of the successive exteriors are
    $$
    \Z H \supseteq a \Z H \supseteq ab \Z H \supseteq abc \Z H.
    $$
    The final exterior is $U$. Hence,
    $$
    H_1(U)=0,
    \quad H_2(U) \xhookrightarrow{\quad} H_2(X),
    \quad \im \big(H_2(U) \to H_2(X)\big)=abc \Z H.
    $$

    At this point we can return to the long exact sequence \eqref{eq:les_algebraic_topology_lma}.
    Using what we have deduced so far, the latter part of the sequence takes the form
    $$
    0 \longrightarrow
    H_2(U) \longrightarrow
    \Z^3 \xlongrightarrow{V}
    N \longrightarrow
    0.
    $$
    In particular, the meridians $v_1,v_2$ and $v_3$ generate $N$ over $\Z$.
    For any cyclic permutation $(i,j,k)$ of $(1,2,3)$, the lens space $Y_{jk}=\partial B_i$ has first homology of order $\det(v_j,v_k)$, as explained in the proof of \cref{prop:three_walls}.
    Therefore, the calculation following \eqref{eq:les_order_lens_space} gives
    $$
    \big( \det(v_2,v_3), \det(v_3,v_1), \det(v_1,v_2) \big) = \big( a^2, b^2, c^2 \big).
    $$
    Since $v_1,v_2,v_3$ generate $N$, the images of $v_j$ and $v_k$ generate $N/\Z v_i$.
    As $v_i$ is primitive, this quotient is isomorphic to $\Z$ and the coordinates $\det(v_i,v_j)$ and $\det(v_i,v_k)$ are therefore coprime.
    Applying this to each $i$ shows that $a,b,c$ are pairwise coprime.

    Now, expressing $v_3$ in the basis $(v_1,v_2)$ of $N_\R$ and taking determinants, we obtain
    $$
    \det(v_2,v_3)v_1+ \det(v_3,v_1)v_2 + \det(v_1,v_2)v_3 =
    a^2 v_1+ b^2 v_2 + c^2 v_3 =
    0.
    $$
    Since $a,b,c$ are pairwise coprime, the relation vector $(a^2,b^2,c^2)$ is primitive.
    It therefore generates $\ker V$, since the latter has rank one.
    This means that $V$ induces the lattice isomorphism claimed in the statement of the proposition.

    Denote a symplectically oriented page of the wall $V_i$ by $D_i$ and set $D\vcentcolon=a^2D_1+b^2D_2+c^2D_3$.
    By the relation above we have
    $$
    [\partial D]=a^2 v_1+b^2 v_2+c^2 v_3=0 \in H_1(L;\Z).
    $$
    We can therefore choose a two-chain $C$ in $L$ with $\partial C=\partial D$, defining a class $A=[D-C]\in H_2(U)$.
    Its image in $H_2(U,L)$ is the primitive relation vector above, so $A$ generates $H_2(U)$.
    Consequently its image in $H_2(X)$ is $\pm abc H$.
    To get the Markov equation we apply the Maslov homomorphism to the image of $A$ in $H_2(X,L)$, which yields
    $$
    2(a^2+b^2+c^2)=\pm 6abc,
    $$
    because $\langle c_1(TX),H\rangle=3$ and each individual page is a Maslov-two disk.\footnote{Recall that the relative Maslov class evaluates on an absolute class as $2c_1(TX)$.}
    The left-hand side is positive, so $a^2+b^2+c^2=3abc$, finishing the proof.
\end{proof}

\begin{remark}
    This section owes a lot to three sources.
    First, the computation of the first and second integral homology groups of the complement of disjoint rational homology balls with lens space boundaries in $X$ appears in \cite[Lemma 3.1]{Owe20}.
    Second, for the standard symplectic rational homology balls $B_{p,q}$, Evans--Smith identify the image of the map on second homology induced by the inclusion of the complement~\cite[Lemma 2.16(b)]{EvaSmi18}.
    The surrounding discussion was also relevant to a lot of the algebraic considerations in this section.
    Lastly, the computations in \cite[subsection 3.2]{ABEHS25} were very helpful background for this section.
\end{remark}

\subsubsection{The reference configuration and Vianna's construction}
\label{subsubsec:Vianna_reference}

We quickly recall Vianna's construction of the tori.
Given a Markov triple $(a,b,c)=(a_1,a_2,a_3)$, take the reduction of $\C^3$ by the circle action with weights $(a^2,b^2,c^2)$.
Write $u_i=\pi \lvert z_i \rvert^2$ for $(z_1,z_2,z_3) \in \C^3$.
The moment image of the residual torus $T_\res$ on $\C P(a^2,b^2,c^2)$ is
$$
\Delta = \left\{ u \in \R^3_{\geq 0} \;\middle|\; a^2 u_1 + b^2 u_2 + c^2 u_3 = 3abc\right\} \subseteq \R^3_{\geq 0}.\footnotemark
$$
\footnotetext{Here we used the level set at height $3abc$ in order to obtain the right scaling of the Fubini--Study form on $\C P^2$ after smoothing the orbifold points, i.e.\ such that after the smoothing $\omega_\FS(H)=3$.}
Write $F_i=\{u_i=0\} \cap \Delta$ for the $i$th facet and denote its opposite vertex by $x_i$.
Along the interior of $F_i$, it is precisely the circle rotating $z_i$ that collapses.
Its generator $[e_i] \in H_1(T_\res;\Z)\cong \Z^3/\Z(a^2,b^2,c^2)$ corresponds under the map defined in \cref{prop:Markov_numbers_from_walls},
$$
H_1(T_\res;\Z)=\Z^3/\Z(a^2,b^2,c^2) \ni [e_i] \xmapsto{\quad} v_i \in N,
$$
to the oriented meridian $v_i$.
Since $u_i$ is the Hamiltonian of this circle and increases into the triangle, $v_i$ is the primitive inward normal to $F_i$.
\begin{figure}[htb]
    \begin{center}   
        \begin{tikzpicture}[scale=0.85]
            \begin{scope}[shift={(-9,1.8)}]
                \node at (-6.5,1) {(a)};
                \fill[opacity=0.2] 
                    (-6,-2) -- (6,-2) -- (0,1);
                \draw[thick, rounded corners=0.1mm] 
                    (-6,-2) -- (6,-2) -- (0,1) -- (-6,-2);
                \fill[black] (0,0) node[below left]{\tiny $T_\Ch$} circle (1.5pt);
                \fill[black] (0,1) node[above]{\tiny $x_3$} circle (1pt);
                \fill[black] (6,-2) node[right]{\tiny $x_2$} circle (1pt);
                \fill[black] (-6,-2) node[left]{\tiny $x_1$} circle (1pt);

                \draw[thick, dashed, opacity=0.4]
                    (0,-2) -- (0,1)
                    (-6,-2) -- (6/5,2/5)
                    (6,-2) -- (-6/5,2/5);
                
                \draw[thick, blue]
                    (0,0) -- (0,-2)
                    (0,0) -- (6/5,2/5)
                    (0,0) -- (-6/5,2/5);
                \fill[black] (0,-2) node[below]{\tiny $y_3$} circle (1pt);
                \fill[black] (6/5,2/5) node[above right]{\tiny $y_1$} circle (1pt);
                \fill[black] (-6/5,2/5) node[above left]{\tiny $y_2$} circle (1pt);
                
            \draw[->] (-1.6,0.2) -- ++(0.25,-0.5) node[midway,right]{\tiny $v_2$};
            \draw[->] (1.6,0.2) -- ++(-0.25,-0.5) node[midway,left]{\tiny $v_1$};
            \draw[->] (0.4,-2) -- (0.4,-1.4) node[right]{\tiny $v_3$};
            \end{scope}

            \begin{scope}[shift={(-0.5,0)}]
                \node at (-0.8,2.8) {(b)};
                \foreach \t in {0,1,...,12} {
                          \draw[draw opacity=0.4] (0,\t*0.25) -- (3,\t*0.25);
                        }
                \fill[opacity=0.2]
                    (0,0) rectangle (3,3);
                \draw[thick, blue, arrow at=0.7]
                    (0,1) -- (2,1) node[above]{\tiny $\partial D_{i,\tau_0}$} -- (3,1) node[right, text=black]{\tiny $\tau_0$};
                \draw[thick, red, arrow at=0.7]
                    (1,0) -- (1,2) -- (1,3);
                \draw[thick]
                    (0,0) rectangle (3,3);
                \draw[->]
                    (0,-0.3) -- (1,-0.3) node[below]{\tiny $\theta$};
                \draw[->]
                    (-0.3,0) -- (-0.3,1) node[left]{\tiny $\tau$};
            \end{scope}
        \end{tikzpicture}
        \caption{(a) The moment image for the Markov triple $(1,1,2)$, i.e.\ the case of the Chekanov torus, before the smoothing.
        (b) The torus $T_{(a,b,c)}$ in the coordinates adapted to the face $F_i$. It is foliated by the boundaries of the pages $\partial D_{i,\tau}$ in direction $v_i$ and the pages are labelled by a circle in the complementary direction $n_i$ (in red).}
    \label{fig:ref_config}
    \end{center}
\end{figure}
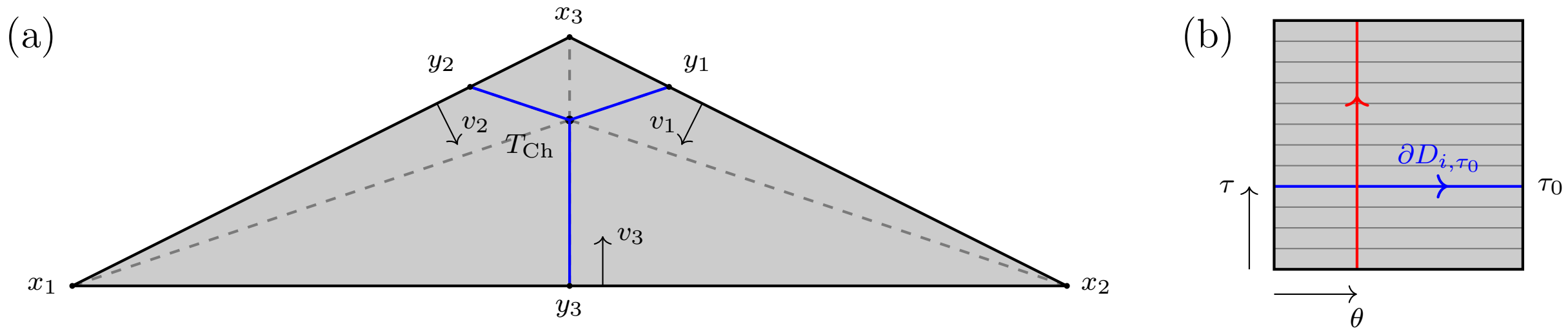

At each vertex $x_i$ that is not smooth, meaning $a_i \neq 1$, one removes a small neighbourhood of the orbifold point and glues in a rational homology ball along their common lens-space boundary.
In the base diagram this introduces an almost toric vertex near $x_i$.
The resulting almost toric fibration is on $(X,\omega)$, and its monotone fibre $T_{(a,b,c)}$ lies over the weighted barycentre
$$
(1,1,1)=\frac{a^2x_1 + b^2x_2 + c^2x_3}{a^2+b^2+c^2}.
$$
For a more detailed discussion see the original reference \cite[Section 2 and Subsection 4.2]{Via16}.

Translate the affine plane of the triangle $\Delta$ so that $T_{(a,b,c)}$ lies over the origin and write $p \in M_\R$ in the translated coordinates. 
Then $u_i=\delta_i(p)=1 + p(v_i)$, which implies that
$$
-P^\circ = \left\{ p \in M_\R \;\middle|\; p(v_i) \geq -1 \text{ for } 1\leq i \leq 3 \right\}
$$
and $P^\circ$ is the dual of $P$, where $P=\Conv\{v_1,v_2,v_3\}.$

Now choose the segment $[0,y_i]$, connecting the origin to the facet $F_i$ along the ray from $x_i$ through the origin.
The replacement of the orbifold points can be realized disjoint from the thereby defined segments. 
Their preimages $V^r_i=\pi^{-1}\big([0,y_i]\big)$, where $\pi$ denotes the moment map on the retained region, can therefore be written in the toric chart.
See \cref{fig:ref_config} (a) for the picture to have in mind here.

Complete $v_i$ to an integral basis $(v_i,n_i)$ of $N$ and use the angular coordinates from the $z_j$ to identify $T_{(a,b,c)}$ with $N_\R/N$.
Write $q=\theta v_i + \tau n_i$ with $\theta,\tau \in \R/\Z$.
For a fixed page, $\tau=\tau_0$ is constant and $\theta$ runs around its boundary. 
Below, $t\in [0,1]$ denotes the deformation time and $s$ measures the area from the page boundary.
Then for a fixed $\tau_0$ the circles $\{\theta v_i + \tau_0 n_i \;|\; \theta \in \R/\Z\}$ along the segment $p=sy_i$ for $s\in [0,1)$ sweep out the punctured page.
At $s=1$ the circle collapses to a point, closing it to a symplectic disk $D_{i,\tau_0}$, the page, whose boundary on $T_{(a,b,c)}$ is
$$
\partial D_{i,\tau_0} = \tau_0 n_i + (\R/\Z) v_i.
$$
As $\tau_0$ varies in $\R/\Z$, the disks fill the solid torus $V_i^r$.
See \cref{fig:ref_config} (b) for the picture in $T_{(a,b,c)}$.
The disk centres trace out the circle $\pi^{-1}(y_i)$.
Thus, the boundary of a page lies over the weighted barycentre of the triangle $\Delta$ and the centre of the page lies over the facet.

Let's quickly recall how to see that the pages are indeed smooth symplectic Maslov-two disks.
Recall that the action-angle coordinates extend across the open facet by replacing the collapsing angle and its action by a complex coordinate $z\in \C$.
This gives a chart in $\C \times T^*S^1$ in which the preimage of the facet is given by $\{z=0\}$ and the normal direction is the $\C$-direction.
All of the following is just bookkeeping, i.e.\ writing out the pages in these coordinates.
Write $\ell_i$ for the dual basis vector with $\ell_i(v_i)=0$ and $\ell_i(n_i)=1$.
In the corresponding facet coordinates we have
$$
x=\delta_i(p),\quad
y=p(n_i),\quad
\tau=\ell_i(q)\mod 1,\quad\text{and}\quad
z = \sqrt{\frac{\delta_i(p)}{\pi}} e^{2\pi i \theta},
$$
where $x$ is the affine height over $F_i$ and $y$ is the coordinate along the facet.
The formula for $z$ uses $\theta$ where $x>0$ and extends by $z=0$ on the facet.
Since $y_i$ lies on $F_i$, its height is $\delta_i(y_i)=0$.
Thus its first coordinate in the dual basis is $y_i(v_i)=-1$, so
$$
\pi \lvert z \rvert^2=\delta_i(sy_i)=1+sy_i(v_i)=1-s
$$
and the other coordinates $p(n_i)=s y_i(n_i)$ and $\tau=\tau_0$ are smooth functions of $z$ on the closed disk $\pi \lvert z \rvert^2\leq 1$.
The page in coordinates $(z,p(n_i),\tau)$ is just given as the graph
$$
\{ z \in \C \;|\; \pi \lvert z \rvert^2 \leq 1\}\ni z \xmapsto{\quad} \big(z,(1-\pi\lvert z\rvert^2)y_i(n_i),\tau_0\big).
$$
Away from the centre the action-angle coordinates give
$$
\omega|_{D_{i,\tau_0}} = d(p dq)|_{D_{i,\tau_0}} = d(sy_i(v_i) d\theta) = d\theta \wedge ds
$$
and thus each page has area one and its oriented boundary at $s=0$ represents $v_i$.
Along this boundary the tangent plane of $T_{(a,b,c)}$ is spanned by the tangent to the $z$-circle and the transverse $\partial_\tau$-direction.
In the facet chart the former turns once positively and the latter is constant, showing that the page has Maslov index two.\footnote{This also shows that the chosen scaling is correct: on the monotone fibre each page has area one and Maslov index two.
A line has Maslov index $2c_1(H)=6$, so its area is three.}

The three solid tori, the walls, meet only along their common boundary $T_{(a,b,c)}$, since the segments meet only at $0$.
See again \cref{fig:ref_config} (a).

Near $T_{(a,b,c)}$ each page has the straight collar
$$
(q,p) = (\theta v_i + \tau_0 n_i,s y_i),
$$
where $s$ measures the area swept out in the page from the boundary. 
At $x_i$ both other facet heights vanish and at the origin both are equal to one.
Continuing straight through the origin to $y_i$ therefore increases both heights, meaning in particular that $y_i(v_j) >0$ for $j\neq i$.
Moreover, since $0$ lies inside the triangle and the rays through the $y_i$ are opposite to the vertex rays, these rays span $M_\R$ positively and they meet the facets in the boundary order, which is the cyclic order of the inward normals in the dual orientation. 

\section{Constructing the symplectomorphism}
\label{sec:construction_symp}

Assume that $L \subseteq (X,\omega)$ is a monotone Lagrangian torus and that $L_r \subseteq (X,\omega)$ is the `reference' torus, i.e.\ $L_r=T_{(a,b,c)}$ for one of the Vianna tori and the Markov triple is the one obtained from \cref{prop:Markov_numbers_from_walls} for $L$.
Fix $T=\R^2/\Z^2$ and the standard flat metric on $T$. 

With the cotangent coordinate $p$ on $T^*T$ the canonical symplectic form is $\omega_\can=d(pdq)$.
The Weinstein chart of \cref{prop:walls_from_vertices} and the action-angle chart of $L_r$ give symplectic embeddings of a common neighbourhood of the zero section
$$
\psi_r:U \subseteq (T^*T,\omega_\can) \xhookrightarrow{\quad} (X,\omega)
\quad\text{and}\quad
\psi:U \subseteq (T^*T,\omega_\can) \xhookrightarrow{\quad} (X,\omega),
$$
such that $\psi_r(0_T)=L_r$ and $\psi(0_T)=L$.
See \cite[Chapter 3]{McDSa:Intro} for the Weinstein neighbourhood theorem.
Define the local symplectomorphism $\phi\vcentcolon=\psi \circ \psi_r^{-1}$ that takes $L_r$ to $L$.
The question we will address in this section is whether the local symplectomorphism $\phi$ restricted to a possibly smaller Weinstein neighbourhood extends to a global symplectomorphism.
We will prove that it indeed extends after restriction to a global symplectomorphism, i.e.\ to a symplectomorphism 
$$\Phi:\big((X,\omega),L_r\big) \xrightarrow{\quad} \big((X,\omega),L\big).$$

\subsubsection{Recollection of the hypotheses}

Each torus is the common boundary of three embedded solid tori, i.e.\ the walls, with pairwise disjoint interiors.
Each wall fibres smoothly over a circle by symplectic Maslov-two disks, called pages.
Corresponding walls have the same oriented meridian $v_i \in N$ for $1\leq i \leq 3$.
These meridians are primitive, occur in the same cyclic order and positively span $N_\R$.

\begin{figure}[htb]
    \begin{center}   
        \begin{tikzpicture}
            \node at (-10.1,2.3) {(a)};
            \begin{scope}[shift={(-7,0)}, thick, rotate=5, line cap=round]
                \coordinate (A) at (0,2);
                \coordinate (B) at (2,1);
                \coordinate (C) at (2,-1); 
                \coordinate (D) at (0,-2);
                \coordinate (E) at (-2,-1);
                \coordinate (F) at (-2,1);
                
                \fill[black, fill opacity=0.1, bend right]
                    (A) to (B) to[bend left] (C) to (D) to[bend left] (E) to (F) to[bend left] (A) -- cycle;
                \filldraw[black, fill opacity=0.1, bend right]
                    (A) to (B) to (C) to (D) to (E) to (F) to (A) -- cycle;
                    
                \draw[bend left=90, looseness=2] (B) to (C);
                \draw[bend left=90, looseness=2] (D) to (E);
                \draw[bend left=90, looseness=2] (F) to (A);
                
                \draw[dashed, bend left] (B) to (C);
                \draw[dashed, bend left] (D) to (E);
                \draw[dashed, bend left] (F) to (A);
                
                \begin{scope}[x=1mm, y=1mm]
                    \draw[fill=white] (0,0) ellipse (10 and 5);
                    \draw[fill=black!20, bend left] (-2,0) to (2,0) to (-2,0);
                    \draw (-4,1) -- (-2,0)  (2,0) -- (4,1);
                \end{scope}
                
                \node at (2.6,0) {$B_1$};
                \node at (-1.4,2.1) {$B_2$};
                \node at (-1.4,-2.2) {$B_3$};
                \node at (1,0.5) {$L$};
                \node at (0,-1) {$M$};
            \end{scope}
                
            \begin{scope}[shift={(0,0)}]
                \node at (-1,2.3) {(b)};
                \filldraw[dashed, draw=black, fill opacity=0.1] (2,0) circle (2.5);
                \filldraw[dashed, draw=black, fill opacity=0.1] (2,0) circle (1);
                \coordinate (End1) at ({2-sqrt(5)},{sqrt(5)/2});
                \coordinate (End2) at ({2+sqrt(5)/2+0.01},{-sqrt(5)+0.01});
                \coordinate (End2left) at ({2-sqrt(5)/2},{-sqrt(5)});
                \coordinate (End2leftint) at ({2-sqrt(4.2)/2},{-sqrt(4.2)});
                \coordinate (Endint1) at ({1-0.02},{1/2-0.02});
                \coordinate (Endint2) at ({2+1/2-0.01},{-1.01});
                \draw[thick, black] 
                    (2,0) ++({270-26.565}:1) arc[start angle={270-26.565}, end angle={270+26.565}, radius=1]
                    node[midway, above, yshift=-2] {\tiny $I_3$};
                    \draw[thick, black] 
                    (2,0) ++({180}:1) arc[start angle={180}, end angle={180-26.565}, radius=1]
                    node[midway, right, yshift=-2, xshift=-3] {\tiny $I_2$};
                \draw (End2) -- (End2left);
                \draw[->, thick]
                    (2,0) -- (5.2,0);
                \draw[thick]
                    (4.5,0.1) -- (4.5,-0.1)  node[above, xshift=0.55em]{\tiny $\rho_+$};
                \draw[thick]
                    (3,0.1) -- (3,-0.1)  node[above, xshift=0.55em]{\tiny $\rho_-$};
                
                \draw[thick, blue] (2,0) -- (End1);
                \draw[thick, blue] (2.01,0.01) -- (End2);
                \draw[thick, blue] (2,0) -- ({2+2.5/sqrt(2)},{2.5/sqrt(2)});
                
                \draw[thick, red] (2-0.02,0.02) -- ({2+2.5/sqrt(2)-0.02},{2.5/sqrt(2)+0.02});
                \draw[thick, red] (2,0) -- (End2left);
                \draw[thick, red] (2,0) -- (-0.5,0);

                \draw (End1) -- ({2-sqrt(5)},0);
                \draw[thick, magenta] (2.02,-0.02) -- ({2+2.5/sqrt(2)+0.02},{2.5/sqrt(2)-0.02});
                \draw[thick, magenta] (1.99,-0.01) -- (Endint2) to[out=270+26.565, in=90-26.565] (End2leftint) -- (End2left);
                \draw[thick, magenta] (1.98,-0.02) -- (Endint1) to[out=180-26.565, in=0] (-0.2,0) -- (-0.5,0);
                
                \fill[black] (2,0) node[above left, xshift=6, yshift=2]{\tiny $T_\Cl$} circle (1.5pt);
                \fill[black] (End2) node[below, yshift=1, xshift=2]{\tiny $y_3$} circle (1pt);
                \fill[black] (End2left) node[below, yshift=2, xshift=-2]{\tiny $d_3$} circle (1pt);
                
                \fill[black] (End1) node[left, yshift=1, xshift=2]{\tiny $y_2$} circle (1pt);
                \fill[black] ({2-sqrt(5)},0) node[below, yshift=1]{\tiny $d_2$} circle (1pt);

                \fill[black] (End1) node[left, yshift=1, xshift=2]{\tiny $y_2$} circle (1pt);

                \fill[black] ({2+2.5/sqrt(2)},{2.5/sqrt(2)}) node[above, yshift=-2, xshift=15]{\tiny $y_1=d_1$} circle (1pt);

                \fill[black] ({2+1/sqrt(2)},{1/sqrt(2)}) node[above, yshift=1, xshift=-1]{\tiny $I_1$} circle (1pt);
            \end{scope}

            \end{tikzpicture}
        \caption{(a) A schematic picture of the configuration in \cref{thm:extension_Weinstein_germ}.
        (b) A deformation of the pages used in \cref{lma:straightening_pages}.
        In blue the reference configuration, in red the configuration that is being deformed and in magenta the deformed configuration.
        The example is in the Clifford case.
        See also \cref{fig:configurations_intro}.}
    \label{fig:ref_config_straigthening_pages}
    \end{center}
\end{figure}
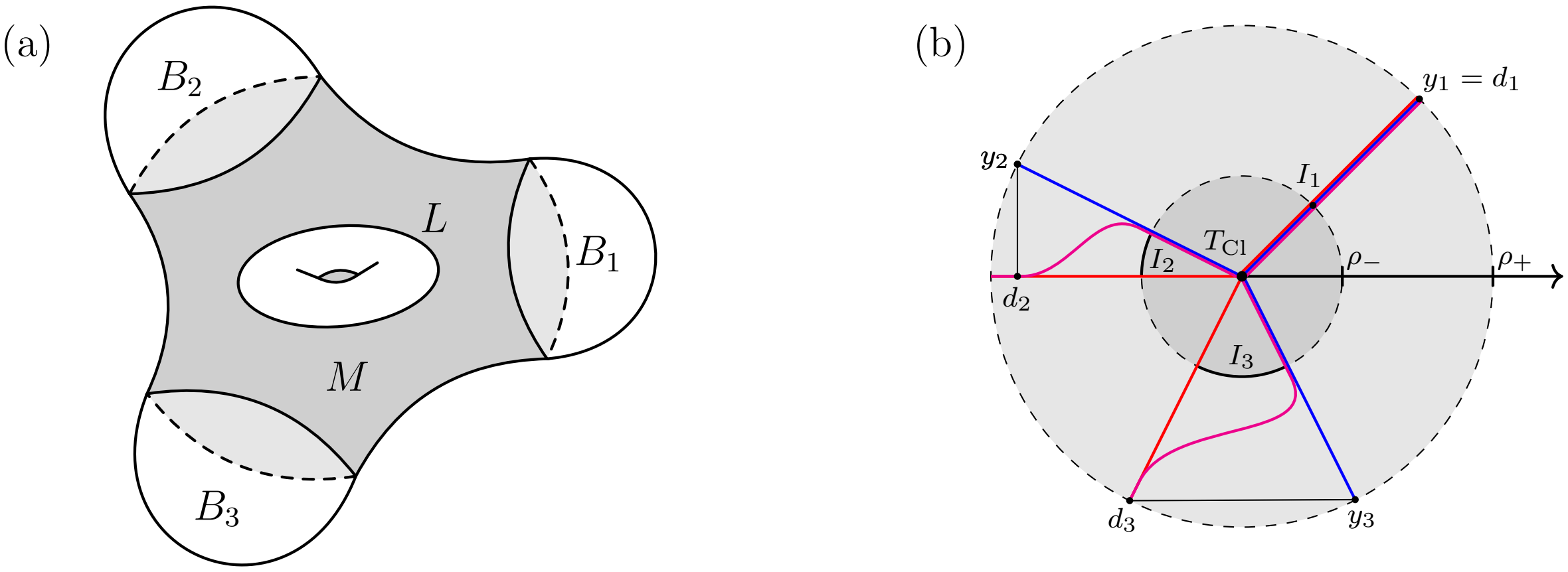

In each of the two charts $\psi$ and $\psi_r$ the pages have straight collars. 
For the $i$th wall the pages are given by
\begin{equation}
\label{eq:page_collars_L_before_straightening}
    q=q_0 + \theta v_i
    \qquad\text{and}\qquad
    p=s d_i,
\end{equation}
where $\theta \in \R/\Z$, $0 \leq s \leq s_0$ and $d_i(v_i)=-1$.
The parameter $q_0$ modulo the meridian circle labels the page.
The three covector rays have the cyclic order of the meridians.
On the given torus $L$ write $d_i \in M_\R$ for the collar covectors.
On $L_r$ and in the corresponding chart $\psi_r$ the formula \eqref{eq:page_collars_L_before_straightening} holds with $d_i=y_i$, since the reference wall lies over $[0,y_i]$, as defined in \cref{subsubsec:Vianna_reference}.
In the following we will often work in the action plane and assume that the collars are as in \eqref{eq:page_collars_L_before_straightening} inside a ball of radius $0<\rho$. 
We will denote the open ball of radius $\rho$ in the action plane by $B_\rho$ and the closed one by $D_\rho$.
This just means that $D^*_{\leq\rho}T=T \times D_\rho$, where the codisk bundle is taken with respect to the standard flat metric.
See \cref{fig:ref_config_straigthening_pages}~(b) for the picture to have in mind here.

Under these hypotheses we will prove the following theorem.
The notation in the theorem is schematically shown in \cref{fig:ref_config_straigthening_pages} (a).

\begin{theorem}[Extension of the local symplectomorphism]
\label{thm:extension_Weinstein_germ}
    Under these hypotheses, $X\setminus L$ and $X\setminus L_r$ each contain three disjoint compact rational homology balls with strongly convex lens-space boundaries.
    Call the complements of the interiors of these balls $M$ and $M_r$.
    
    Moreover, $M$ and $M_r$ can be chosen in such a way that a possible restriction of $\phi$ extends to a symplectomorphism of open neighbourhoods of $M$ and $M_r$ such that $\Phi(M_r)=M$, where $\Phi$ denotes the extension.
\end{theorem}

\begin{remark}
    Recall that strong convexity means that there exists a Liouville vector field along the boundary that points out of the rational homology balls.
    In particular, an open neighbourhood of either compact exterior contains a two-sided collar of its boundary.
\end{remark}

\subsection{The reference walls and their page collars.}

We use the reference walls over the segments $[0,y_i]$ introduced in \cref{subsubsec:Vianna_reference}.
For a page with boundary circle ${C_{v_i}=q_0 +(\R/\Z)v_i}$ and an interval $I$ of area-normalised parameters in the straight part of that page, write
$$
\Gamma_i\big(C_{v_i};I)=\{ (q,s y_i) \in T^*T \;|\; q \in C_{v_i} \text{ and } s \in I\}.
$$
This is the standard collar, parametrised by the area $s$ swept out from the boundary.
In the given collar $p=s d_i$ and in the reference collar $p=s y_i$.
The model rays positively span the action plane and the initial rays have the same cyclical order.
Recall also that $d_i(v_i)=y_i(v_i)=-1$ and $y_j(v_i) > 0$ for $j\neq i$.
The reference collars already have the required form, so we keep them fixed.

\begin{lemma}[Straightening the page collars]
\label{lma:straightening_pages}
    In each chart the three collars can be deformed to the model collars near the zero section, fixing their boundaries and the whole page outside a fixed neighbourhood of the torus.
    The walls remain embedded with disjoint interiors, and every page remains symplectic with unchanged area.
\end{lemma}

\begin{proof}
    This is best seen in a picture.
    See \cref{fig:ref_config_straigthening_pages} (b) for the interpolation and all the notation used in the following.

    Join $d_i$ and $y_i$ by the compact segment they bound on the affine line $d(v_i)=-1$, and denote its set of directions by $I_i$.
    If $y_i=d_i$, then $I_i$ is a point.
    Otherwise, it is an arc in an open semicircle.
    
    First we argue that the arcs are disjoint.
    This is because the meridians $v_i$ span $N$ positively and also for this reason consecutive model rays bound a convex sector. 
    In this sector with endpoints $y_i$ and $y_j$, evaluation on the third, complementary, meridian $v_k$ is positive, so $I_k$ lies outside this sector.
    Now, there are two cases: either not both of $d_i$ and $d_j$ lie in the sector, in which case there is nothing to prove, or $d_i$ and $d_j$ both lie in this sector, in which case the cyclic order with $d_k$ orders them as $y_i,d_i,d_j,y_j$, allowing for equality at the endpoints. 
    Their arcs $I_i$ and $I_j$ therefore don't intersect. 
    Hence, the three $I_i$ are disjoint.
    
    Choose $0 < \rho_- < \rho_+$ so that the collars are straight in the ball $B_{\rho_+}$ and choose a smooth cut-off function $\chi:B_{\rho_+} \to [0,1]$, equal to one on $B_{\rho_-}$ and with compact support.
    For $0 \leq t \leq 1$, keep $q$ fixed and take
    $$
    p_i^t(s) = s \big((1-t\chi(s d_i))d_i + t\chi(s d_i)y_i\big).
    $$
    Throughout the deformation $p_i^t(s)(v_i)=-s$.
    Thus each page is embedded and the symplectic form restricted to the page is $d\theta \wedge ds$. 
    Moreover, the boundary of the pages stays fixed and so is does their area.
    The arcs $I_i$ separate the three deformed walls for $s>0$ and by taking the support small we keep the moving pieces away from the compact parts of the walls, outside the straight collars.
    At $t=1$ the desired model is attained in a small ball about the origin.
\end{proof}

\subsubsection{Extending the Weinstein map across the walls}
\label{subsubsec:Extenging_Weinstein_supsension}

Now fix two real numbers $0<R_-<R_+$ small enough such that the walls of $L$ are straight and equal to the model collar in $B_{R_+}$, after a possible straightening.
This can be assumed by \cref{lma:straightening_pages}.

The goal is now to extend the local symplectomorphism $\phi$ over the walls.
In the reference model a point in a thickening of the walls has coordinates $(v,u_r)$, where $v \in V^r_i$ is a point on the wall and $u_r$ is a signed coordinate, transverse to the wall.

\begin{figure}[htb]
  \begin{center}   
    \begin{tikzpicture}[scale=0.8]
    
    \begin{scope}[shift={(-10,0)}]
        \node at (-1,4.2) {(a)};
        \filldraw[dashed, draw=black, fill opacity=0.2]
          (2,2) circle (2.5);
        \fill[fill=white] 
            (2,2) circle (2);
        \filldraw[thick, draw=blue, fill opacity=0.2, fill=blue]
          (2,2) circle (2);
        \fill[thick, fill=white, draw=blue] 
            (2,2) circle (1);
        \fill[black] (2,2) circle (1.5pt);
        \node at (2.2,2.25) {\tiny $0$};
        \draw[<-, thick]
            (2,2) -- (5.3,2) node[below]{\tiny $\lvert p \rvert$};
        \draw[thick]
            (4,2.1) -- (4,1.9)  node[above, xshift=0.55em]{\tiny $R_{-}$};
        \draw[thick]
            (3,2.1) -- (3,1.9)  node[above, xshift=0.55em]{\tiny $R_+$};
    \end{scope}

    \begin{scope}[shift={(-2,0)}]
        \node at (-1,4) {(b)};
        \draw[opacity=0.6, dashed]
            (-0.2,2) -- (8,2) node[right]{\tiny $\{u=0\}$};
        \draw[opacity=0.6,->]
            (0,0.5) -- (0,3.5) node[left]{\tiny $u$};
        \draw
            (1,2.1) -- (1,1.9) node[below]{\tiny $R_-$};
        \draw
            (3,2.1) -- (3,1.9) node[below]{\tiny $R_+$};
        \draw[gray, thick]
            (0,2) -- (1,2);
        \draw[blue, thick]
            (1,2) -- (3,2) to[out=0,in=180] (5,3.2) node[above]{\tiny $\{u=-\lambda H\}$} to[out=0,in=180] (6.5,1.4) to[out=0,in=180]  (7.8,1.8);
    \end{scope}
    \end{tikzpicture}
    \caption{(a) A page $D_\tau$ of a wall $V$. The fixed collar is shown in blue and $V\setminus W$ in gray.
    (b) The transverse displacement $u=-\lambda H$ along a path in a reference page. 
    It vanishes on the fixed collar $R_- <\lvert p \rvert < R_+$.}
    \label{fig:pages_in_walls}
  \end{center}
\end{figure}
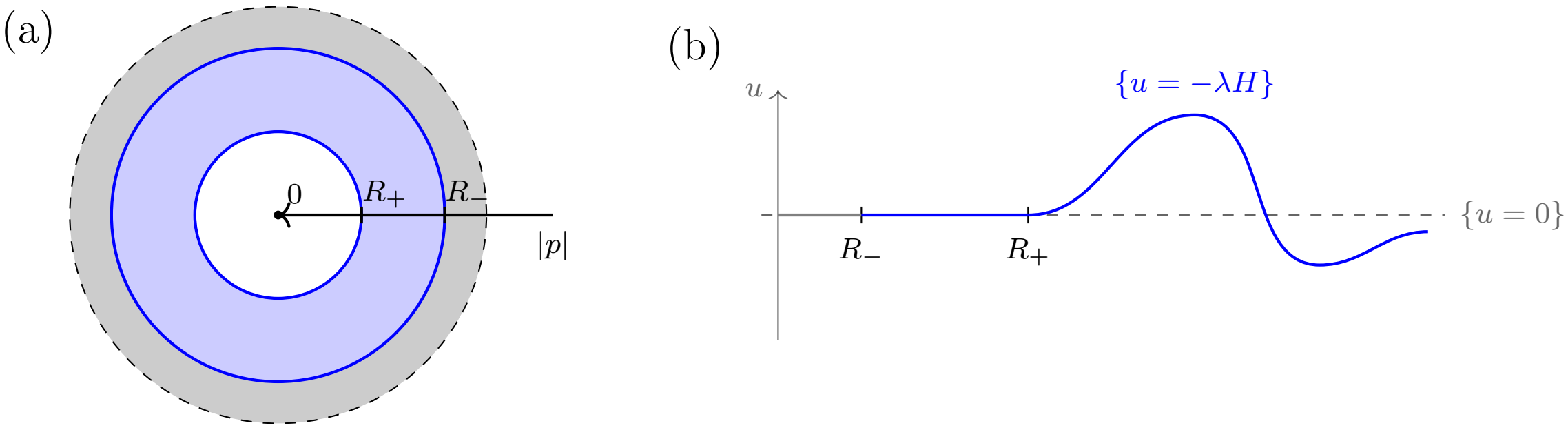

From each of the walls $V_i$ and $V_i^r$ remove the part of the product collar with $\lvert p \rvert < R_-$ and denote by $W_i \subseteq V_i$ and $W_i^r \subseteq V_i^r$ the retained solid tori.
The annuli defined by $R_- \leq \lvert p \rvert \leq R_+$ are the fixed collars, whose unions $C^r_i$ and $C_i$ the Weinstein map $\phi$ identifies. 
See \cref{fig:pages_in_walls} (a) for the picture to have in mind here.

On these collars $p=sy_i$, so $\lvert p \rvert=\rho$ corresponds to the page area $s_i(\rho)=\rho/\lvert y_i \rvert$. 
Each retained page in either configuration has area $1-s_i(R_-)$.
In the reference facet coordinate $z$, as introduced in \cref{subsubsec:Vianna_reference}, the identity $\pi \lvert z \rvert^2=1-s$ explains why the circle $\lvert p \rvert=R_+$ is the inner boundary of the blue annulus of \cref{fig:pages_in_walls}.

Fix $i$ and drop it from the notation for the moment: we only discuss a single wall now.
Write
$$
\eta_r =\omega|_{W^r}
\qquad\text{and}\qquad
\eta =\omega|_{W}
$$
for the restriction of the symplectic form $\omega$ to the walls.
The page label $\tau \in S^1$ is constant on each disk, and $d\tau$ denotes the pullback of the angular one-form.
On the fixed collar $\tau=\ell(q) \mod 1$, where $\ell$ is determined by $\ell(v)=0$ and $\ell(n)=1$ in the marked basis $(v,n)$.

We will now construct the coisotropic neighbourhood of $W$, unique by Gotay's neighbourhood theorem \cite{Got82}, explicitly.
This neighbourhood, called a \emph{tube} in the following, will agree with the cotangent chart on the fixed collar.
We already have a canonical embedding $\iota:C \times (-\varepsilon,\varepsilon) \to X$ such that $\iota(w,0)=w$. 
It satisfies
$$
\iota^*\omega=\eta + du \wedge d\tau
\qquad\text{and}\qquad
\iota\big((q,p),u\big)=(q,p+u\ell) \text{ on } C.
$$
To prescribe the latter formula on a whole neighbourhood of $W$ consider a tubular retraction near $W$ onto a slight extension of $W$ in $V$ whose fibres on the collar are the lines $(q,p+u\ell)$, defining a circle-valued function $\widetilde{\tau}$ near the wall.
Define a vector field $Y$ by $\iota_Y \omega=d\widetilde{\tau}$.
The line $\ker \eta$ is transverse to each disk, since the disk is symplectic, so $d\tau$ is non-zero on that line.
If $Y$ were tangent to the wall, then $\omega(Y,\cdot)$ would vanish on this line.
Thus $Y$ is transverse to the wall.
Its flow preserves $\omega$ and $\widetilde{\tau}$, since $d\big(\omega(Y,\cdot)\big)=0$ and $d\widetilde{\tau}(Y)=0$.

On the collar $C_i$ the equation for $Y$ is precisely translation in the $p$ direction $\ell$ and consequently the time-$u$ flow gives a tube of $W$, carrying the symplectic form $\eta + du \wedge d\tau$.
On the fixed collar this flow realises the prescribed translation and in the reference model, translation by $u_r\ell$ extends across the page centres as the translation $y \xmapsto{\quad} y + u_r$ in the facet chart of \cref{subsubsec:Vianna_reference}.
By compactness of the walls we can choose $0<\varepsilon$ small enough such that the thereby constructed tubes are disjoint.
Note that this yields a region in which the two collar embeddings use the same cotangent coordinates.

\begin{lemma}\label{lma:graphical_displacement}
    There exist a page-preserving diffeomorphism $\varphi:W^r \to W$ and a smooth function $H:W^r \to \R$ such that $$
    \varphi^*\eta=\eta_r + dH \wedge d\tau.
    $$
    On the fixed collar we have $\varphi=\phi$ and $H=0$. 
    Let $u_r$ and $u$ denote the transverse coordinates in the thickenings of $W^r$ and $W$, respectively.
    For $\lambda >0$, the map
    $$
    F_\lambda(v,u_r)=\big(\varphi(v),u_r-\lambda H(v)\big)
    $$
    pulls $\lambda \eta + du\wedge d\tau$ back to $\lambda \eta_r + du_r \wedge d\tau$ wherever the translation is defined.
\end{lemma}

\begin{proof}
    First fix some smooth identification $g:W^r \to W$ over the circle that is labelling the pages, extending the already defined map $\phi$ on a slightly larger collar.
    To see this, trivialise each disk bundle over the interval $[0,1]$ via parallel transport that is the product on the collar.
    In particular, the return map is the identity there. 
    By a classical theorem of Smale \cite[Theorem B]{Sma59} we know $\Diff(D,\partial D)$, the group of diffeomorphisms of the disk that are the identity in a neighbourhood of the boundary, is contractible.\footnote{See also Cieliebak--Schwingenheuer \cite[Appendix A]{CieSch19} for a discussion in a setting close to ours.}
    In particular, we get an isotopy to the identity relative to the fixed collar (using the slightly larger collar above), which means that we can trivialise each bundle over the circle, while preserving the marking.
    An orientation-preserving identification of the two initial disks extending that marking now gives $g$.

    Consider the closed form $\sigma=g^*\eta - \eta_r$ that vanishes on the fixed collar, which we call $C^r$ in the following, and integrates to zero on a disk, because the pages have equal area.
    We have
    $$
    H_2(W^r,C^r;\R) \cong \R[D_\tau^r],
    $$
    where $D_\tau^r$ denotes the page of label $\tau$ in $W^r$, and therefore $[\sigma]=0$ in $H^2_{\dR}(W^r,C^r;\R)$.
    Hence, there exists a one-form $\xi$ with
    $$
    d\xi=\sigma \quad\text{and}\quad \xi|_{C^r}=0.
    $$
    Now apply Moser to the positive area forms $(\eta_r + t\sigma)|_{D}$ for each page $D$ and for $0\leq t \leq 1$ solving
    $$
    \iota_{Y_t}(\eta_r + t\sigma)|_{D} = -\xi|_{D}.
    $$
    These vector fields depend smoothly on the page label $\tau$ and on every page $D$ the time-one flow $\psi_1$ of this vector field gives $(\varphi^*\eta)|_D=\eta_r|_{D}$, where $\varphi=g \circ \psi_1$.
    Note that since $\xi$ vanishes on the collar $C^r$, so does $Y_t$ and therefore, $\psi_1$ fixes the collar pointwise.

    In a product trivialisation the difference $\beta = \varphi^*\eta-\eta_r$ is now $\beta=\alpha_\tau \wedge d\tau$, where the one-form is given by $\alpha_\tau=\beta(\cdot,\partial_\tau)$.
    In particular, $\alpha_\tau$ is closed on the disk because $0=d\beta=(d_D\alpha_\tau)\wedge d\tau$, where $d_D$ denotes differentiation along the disk.
    Now, define for all $\tau$ the function
    $$
    H_\tau(x)=\int_{x_0}^x \alpha_\tau,
    $$
    where $x_0$ is a fixed boundary point in the product trivialisation.
    Then $H(\cdot,\tau)=H_\tau(\cdot)$ is well-defined, is zero on the collar, because $\alpha_\tau=0$ there, and depends smoothly on $\tau$.
    Consequently:
    $$
    \beta=\varphi^*\eta - \eta_r=d_D H \wedge d\tau = dH \wedge d\tau
    $$
    and thus $\varphi^*\eta=\eta_r + dH \wedge d\tau$.
    Now, define for $\lambda>0$ the map
    $$
    F_\lambda(v,u_r)=\big(\varphi(v),u_r-\lambda H(v)\big).
    $$
    Since $\varphi$ preserves the page label, we have $(F_\lambda)^*d\tau=d\tau$ and for $u$, the coordinate transverse to $W$, we have $(F_\lambda)^*du=du_r-\lambda dH$.
    Hence, whenever $F_\lambda$ takes values in the target tube, we have
    $$
    (F_\lambda)^*(\lambda \eta + du \wedge d\tau)=\lambda \varphi^* \eta + (du_r-\lambda dH) \wedge d\tau = \lambda \eta_r + du_r \wedge d\tau,
    $$
    which proves the lemma.
\end{proof}

\begin{remark}
    Geometrically, the above lemma just means that the map $F_\lambda$ sends the reference wall $\{u_r=0\}$ to the graph
    $$
    u(w) = - \lambda H(\varphi^{-1}(w)),
    $$
    for $w\in W$.
    Thus its image lies within transverse distance $\lambda \lVert H \rVert_\infty$, where the maximum is taken over all $v \in W^r$, of the target wall $\{u=0\}$.
    On the fixed collar $F_\lambda$ is just the reference map $\phi$, i.e.\ $F_\lambda(v,u_r)=(\phi(v),u_r)$.
    
    Moreover, at $\lambda=1$ the tube forms in the lemma are those induced by $\omega$.
    For a target tube of width $2\varepsilon$, the condition $\lvert u_r \rvert + \lambda \lVert H \rVert_\infty < \varepsilon$ suffices for $F_\lambda$ to be defined.
\end{remark}

Now, we reinstate the indices back into the notation and write $\varphi_i$, $H_i$ and $F_{i,\lambda}$ for the identification, displacement Hamiltonian function and the tube map of the above lemma for the wall $W_i$.

Choose any $R \in (R_-,R_+)$ and restrict the central chart to $T \times B_R$.
Since $R_- < R$, the truncation faces (meaning the part of the boundary of the tube transverse to the wall containing $\partial W$) lie inside the chart and the condition $R < R_+$ ensures that the walls beyond their fixed collars miss the closed central disk.
Shrink the tubes so that their truncation faces still lie inside the chart and all chart-tube overlaps lie over the fixed collars.
There $H_i=0$ and $\varphi_i=\phi$, so the tube maps agree with $\phi$ throughout the overlap.

\subsubsection{Inflating the tubes}
\label{subsubsec:Inflation_tubes}

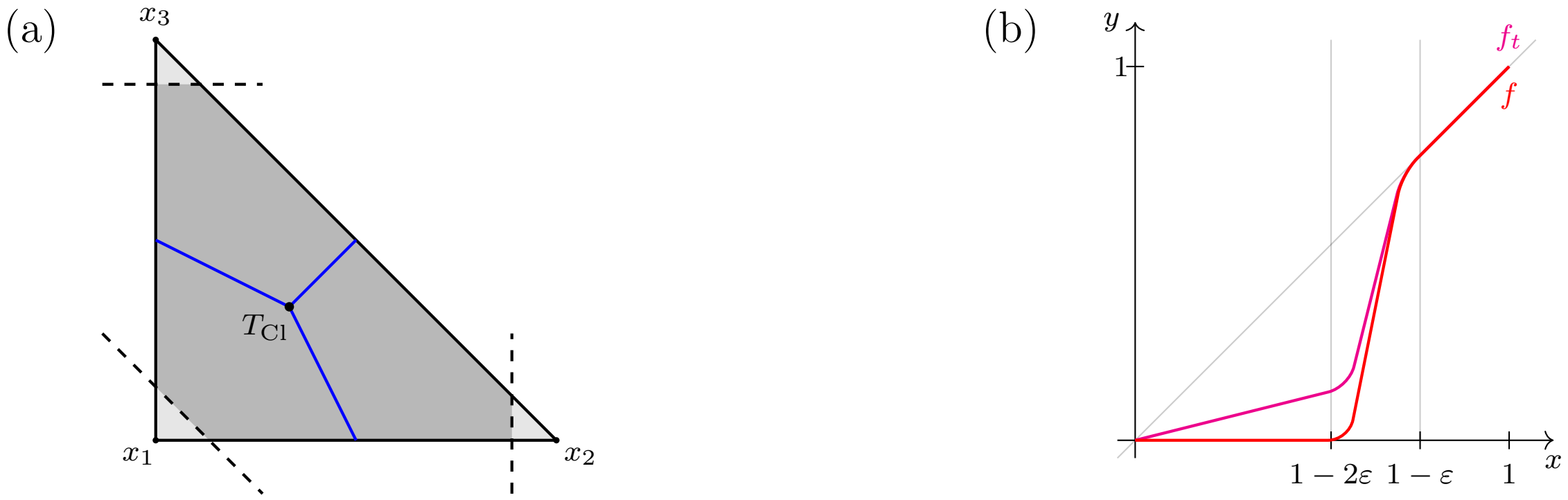
\begin{figure}[htb]
    \begin{center}   
        \begin{tikzpicture}[scale=0.85]
            \begin{scope}[shift={(-9,0)}]
                \node at (-1.4,4.6) {(a)};
                \fill[opacity=0.1] 
                    (0,4.5) -- (0,0) -- (4.5,0);
                \fill[opacity=0.2] 
                    (0,4) -- (0,0.6) -- (0.6,0) -- (4,0) -- (4,0.5) -- (0.5,4);
                \draw[thick, rounded corners=0.1mm] 
                    (0,4.5) -- (0,0) -- (4.5,0) -- (0,4.5);
                
                \fill[black] (0,4.5) node[above]{\tiny $x_3$} circle (1pt);
                \fill[black] (0,0) node[below left, xshift=4, yshift=2]{\tiny $x_1$} circle (1pt);
                \fill[black] (4.5,0) node[below right, xshift=-2, yshift=2]{\tiny $x_2$} circle (1pt);

                \draw[thick, dashed]
                    (-0.6,4) -- (1.2,4)
                    (4,-0.6) -- (4,1.2)
                    (-0.6,1.2) -- (1.2,-0.6);
                
                \draw[thick, blue]
                    (1.5,1.5) -- (0,9/4)
                    (1.5,1.5) -- (9/4,0)
                    (1.5,1.5) -- (9/4,9/4);
                    
                \fill[black] (1.5,1.5) node[below left, xshift=4, yshift=2]{\tiny $T_\Cl$} circle (1.5pt);
            \end{scope}

            \begin{scope}[shift={(2,0)}]
                \node at (-1.4,4.6) {(b)};
                \draw[opacity=0.2]
                    (-0.2,-0.2) -- (4.5,4.5);
                \draw[opacity=0.2]
                    (3.2,0) -- (3.2,4.5);
                \draw[opacity=0.2]
                    (2.2,0) -- (2.2,4.5);

                \draw[->]
                    (-0.2,0) -- (4.7,0) node[below]{\tiny $x$};
                \draw[->]
                    (0,-0.2) -- (0,4.7) node[left]{\tiny $y$};
                \draw
                    (2.2,0.1) -- (2.2,-0.1) node[below]{\tiny $1-2\varepsilon$};
                \draw
                    (3.2,0.1) -- (3.2,-0.1) node[below]{\tiny $1-\varepsilon$};
                \draw
                    (4.2,0.1) -- (4.2,-0.1) node[below]{\tiny $1$};
                \draw
                    (-0.1,4.2) -- (0.1,4.2) node[left]{\tiny $1$};
                \draw[magenta, thick, rounded corners=2mm]
                    (0,0) -- (2.4,0.6) -- (3,3) -- (4.2,4.2) node[above]{\tiny $f_t$};
                \draw[red, thick, rounded corners=2mm]
                    (0,0) -- (2.4,0) -- (3,3) -- (4.2,4.2) node[below]{\tiny $f$};
            \end{scope}
        \end{tikzpicture}
        \caption{(a) The moment image of the Clifford triangle and the vertex cuts.\protect\footnotemark{}
        (b) The functions used in the proof of \cref{lma:sliding_cuts}.}
    \label{fig:cuts_and_function}
    \end{center}
\end{figure}

Recall that we fixed the reference Vianna torus $L_r=T_{(a,b,c)}$.
We denote the corresponding Vianna triangle by $\Delta$ and denote the moment map on the corresponding weighted projective space by $\mu_\Delta:\C P(a^2,b^2,c^2) \to \Delta$.
Cut off a small closed cap at each vertex such that the cuts don't interfere with the walls, which project to the segments $[0,y_i]$.
Write $K$ for the closed polygon left by the cuts and denote the exterior by $E=\mu_\Delta^{-1}(K)$.
A neighbourhood of $E$ is identified with the toric part of the reference configuration in $(X,\omega)$.
Take each straight cut close to the vertex, outside the replacement region of Vianna's construction outlined in \cref{subsubsec:Vianna_reference}.
The radial Liouville vector field on the ellipsoids covering the orbifold corners descends and points out of the caps.
A smooth cap is a ball.
A replacement cap is the inserted rational homology ball with a collar.
See \cref{fig:cuts_and_function} (a) for the cuts in the Clifford example.

We work with the central ball $B_R$ and the retained walls $W_i^r$ and $W_i$ of the preceding construction in \cref{subsubsec:Extenging_Weinstein_supsension}.
Write $(-\varepsilon_i,\varepsilon_i)$ for the transverse interval in the two tubes of the $i$th wall and assume that this width is chosen small enough such that the reference tubes don't intersect the regions in which the corner replacement takes place.

\footnotetext{Of course, in this situation there is no need to do any corner replacement. This is for illustrating the cuts only.}

\begin{lemma}[Sliding the cuts]
\label{lma:sliding_cuts}
    For every sufficiently small $t_0>0$, there exists a smooth face-preserving map $\nu:\Delta \to \Delta$ such that 
    $$
    \chi_t=t \Id_\Delta + (1-t)\nu,
    $$
    for $t_0 \leq t \leq 1$, is a face-preserving diffeomorphism. 
    Moreover, $\nu$ can be chosen in such a way that $\chi_t$ fixes a ball about the origin, takes each wall segment increasingly onto itself (increasing towards the faces of $\Delta$) and such that the trivial lift to the smooth locus of the weighted projective space satisfies the following.
    On the tube of $W_i^r$, write $(z,\tau,u_r)$ in the corresponding facet coordinates, with $z=0$ at the disk centre and $u_r=0$ on the wall.
    The trivial lift $\widetilde{\chi}_t$ of $\chi_t$ is
    $$
    \widetilde{\chi}_t(z,\tau,u_r)=\big( \sqrt{t} z,\tau ,U_{i,t}(u_r)\big),\qquad
    \text{where}\quad
    U_{i,t}(u) = tu + (1-t)h_i(u).
    $$
    Here $y_i+h_i(u)\ell_i$ traverses $F_i$ from one vertex to the other as $u$ increases.
    The function $h_i$ equals $u$ near zero and is constant near each endpoint of $(-\varepsilon_i,\varepsilon_i)$.
    At points of $\partial B_R$ outside the tubes, $\nu$ is locally constant.
   
    There are compact intervals $J_i \subset I_i^\circ \subset I_i \subseteq (-\varepsilon_i,\varepsilon_i)$ with $h'_i > 0$ on $I_i$ and an open neighbourhood $U_E$ of $E$ such that
    $$
    \widetilde{\chi}_{t_0}^{-1}\big(U_E\big) \subseteq \mu_\Delta^{-1}\big(B_R\big) \cup \bigcup\nolimits_i (W^r_i \times J_i^\circ).
    $$
    For $u_r \in J_i$ and $w\in W_i^r$, we also have $U_{i,t_0}(u_r)-t_0H_i(w) \in U_{i,t_0}(I^\circ_i)$.
\end{lemma}

\begin{proof}
    We will define the map $\nu$ for one model chamber and then glue it into each of the three chambers, matching along the seams, which are constituted by the walls.
    During the construction write $\chi_t=t \Id_\Delta +(1-t)\nu$ for $t\in (0,1]$.
    We will use a square as our reference chamber, which can be thought of as one of the chambers of the Clifford torus.\footnote{Note that the reference model we defined in \cref{subsubsec:Vianna_reference} is chosen such that the lower left chamber of the Clifford torus is not a square.
    See \cref{fig:cuts_and_function}~(a) for the reference Clifford situation.}
    See \cref{fig:chambers_maps} (a) for the model.

    We first take the model chamber, including its boundary, to be $[0,1]^2$, which should be thought of as a square in the action plane.
    Choose $\varepsilon >0$ small and a smooth non-decreasing function $f:[0,1] \to [0,1]$, which vanishes on $[0,1-2\varepsilon]$, has positive derivative on $(1-2\varepsilon,1]$, and equals the identity on $[1-\varepsilon,1]$.
    See \cref{fig:cuts_and_function} (b) for such a function $f$.
    Define $\nu(x,y)=\big(f(x),f(y)\big)$ for $(x,y) \in [0,1]^2$ and set
    $$
    \chi_t(x,y)=\big(f_t(x),f_t(y)\big), \quad\text{where for } x\in [0,1]\text{ we define } f_t(x)=t x + (1-t)f(x).
    $$
    \begin{figure}[htb]
      \begin{center}   
        \begin{tikzpicture}[scale=0.8]
        
        \begin{scope}[shift={(-9,0)}]
            \node at (-1.3,4.4) {(a)};
            \draw[opacity=0.6, ->]
                (-0.2,0) -- (4.5,0) node[below]{\tiny $x$};
            \draw[opacity=0.6, ->]
                (0,-0.2) -- (0,4.5) node[left]{\tiny $y$};
            \filldraw[dashed, opacity=0.15]
                (0,0) -- (4,0) -- (4,4) -- (0,4);
            \draw[opacity=0.6]
                (0.1,3) -- (-0.1,3) node[left]{\tiny $1-\varepsilon$};
            \draw[opacity=0.6]
                (0.1,2) -- (-0.1,2) node[left]{\tiny $1-2\varepsilon$};
            \draw[opacity=0.6]
                (3,0.1) -- (3,-0.1) node[below, xshift=2, yshift=2]{\tiny $1-\varepsilon$};
            \draw[opacity=0.6]
                (2,0.1) -- (2,-0.1) node[below, xshift=-2, yshift=2]{\tiny $1-2\varepsilon$};
    
            \filldraw[dashed, opacity=0.15]
                (0,0) -- (2,0) -- (2,2) -- (0,2);
            \draw[dashed]
                (2,0) -- (2,2) -- (0,2) -- (0,2);
            \begin{scope}
                \clip (0,0) -- (2,0) -- (2,2) -- (0,2) -- cycle;
                \foreach \t in {85,75,65,...,-85} {
                    \foreach \r in {0.5,1,...,3} {
                        \draw[gray,->,arrow at=0.2] (\t:\r) -- (0:0);
                    }
                }
            \end{scope}
    
            \filldraw[dashed, opacity=0.15]
                (4,2) -- (3,2) -- (3,0) -- (4,0);
            \draw[dashed]
                (4,2) -- (3,2) -- (3,0) -- (4,0);
            \begin{scope}
                \clip (3,0) rectangle (4,2);
                \foreach \y in {0,0.5,...,3} {
                    \foreach \x in {3,3.3,...,4} {
                        \draw[gray,->,arrow at=0.2] (\x,\y) -- (\x,0);
                    }
                }
            \end{scope}
    
            \filldraw[dashed, opacity=0.15]
                (0,3) -- (2,3) -- (2,4) -- (0,4);
            \draw[dashed]
                (0,3) -- (2,3) -- (2,4) -- (0,4);
            \begin{scope}
                \clip (0,3) rectangle (2,4);
                \foreach \x in {0,0.5,...,3} {
                    \foreach \y in {3,3.3,...,4} {
                        \draw[gray,->,arrow at=0.2] (\x,\y) -- (0,\y);
                    }
                }
            \end{scope}
    
            \filldraw[dashed, opacity=0.15]
                (4,3) -- (3,3) -- (3,4) -- (4,4);
            \draw[dashed]
                (4,3) -- (3,3) -- (3,4) -- (4,4);
            
            \draw[thick] 
                (0,4) -- (0,0) -- (4,0);
            \draw[thick]
                (0,4) -- (4,4)
                (4,4) -- (4,0);
            \fill[black] (4,4) circle (1.5pt);
            \node at (4.3,4.3) {\tiny $(1,1)$};
        \end{scope}
    
        \begin{scope}[shift={(0,0)}]
            \node at (-3,4.4) {(b)};
            \draw[opacity=0.6, ->]
                (-0.2,0) -- (2.5,0) node[below]{\tiny $x$};
            \draw[opacity=0.6, ->]
                (0,-0.2) -- (0,4.5) node[left]{\tiny $y$};
            \filldraw[dashed, draw=black, fill opacity=0.15]
              (2,4) -- (0.5,4) arc[start angle=-180, end angle=-90, radius=1.5] -- cycle;
            \fill[opacity=0.15] 
                (0,4) -- (0,0) -- (2,0) -- (2,4);
            \fill[opacity=0.15] 
                (1,3) -- (1,0) -- (2,0) -- (2,3) -- (1,3);
            \draw[dashed]
                (1,3) -- (1,0) -- (2,0) -- (2,3) -- (1,3);
            \draw
                (2,3) -- (1,3);
            \draw[thick] 
                (0,4) -- (2,4) -- (2,0) -- (0,0);
            \fill[black] (2,4) circle (1.5pt);
            \node at (2.3,4.3) {\tiny $(1,1)$};
            \fill[black] (2,3) node[right]{\tiny $s_i=s_i(R_-)$} circle (1.5pt);
            \draw[decorate,decoration={brace,amplitude=5pt}] (2.1,3.9) -- (2.1,3.1) node[midway,xshift=1.9em] {\tiny $V^r_i\setminus W^r_i$};
            \draw[decorate,decoration={brace,amplitude=5pt}] (2.1,2.9) -- (2.1,0.1) node[midway,xshift=1.2em] {\tiny $W^r_i$};
            \draw[->] (-0.5,3.5) node[left]{\tiny $B_R$} to[out=30,in=140] (1.5,3.5);
            \draw[->] (-0.5,2.8) node[left]{\tiny $\text{truncation face}$} to[out=40,in=160] (0.95,3);
            \draw[->] (-0.5,2) node[left]{\tiny $\text{retained tube}$} to[out=-30,in=190] (1.5,1.5);
        \end{scope}
    
        \begin{scope}[shift={(6,0)}]
            \node at (-1,4.4) {(c)};
            \draw[opacity=0.6, ->]
                (-0.2,0) -- (2.5,0) node[below]{\tiny $x$};
            \draw[opacity=0.6, ->]
                (0,-0.2) -- (0,4.5) node[left]{\tiny $y$};
            \filldraw[dashed, draw=black, fill opacity=0.15]
              (2,4) -- (0.5,4) arc[start angle=-180, end angle=-90, radius=1.5] -- cycle;
            \fill[opacity=0.15] 
                (0,4) -- (0,0) -- (2,0) -- (2,4);
            \fill[opacity=0.15] 
                (1.1,3) -- (1.1,0) -- (2,0) -- (2,3) -- (1.1,3);
            \draw[dashed]
                (1.1,3) -- (1.1,0) -- (2,0) -- (2,3) -- (1.1,3);
            \draw
                (2,3) -- (1.1,3);
            \draw
                (1,4) -- (1,3.1);
            \draw[dashed]
                (0,3.1) -- (1,3.1);
            \fill[opacity=0.15] 
                (0,3.1) -- (1,3.1) -- (1,4) -- (0,4);
                
            \fill[white]
                (1.33,3.66) -- (1.33,3.33) -- (1.66,3.33) -- (1.66,3.66);
            \fill[blue, opacity=0.5]
                (1.33,3.66) -- (1.33,3.33) -- (1.66,3.33) -- (1.66,3.66);
            \draw[thick] 
                (0,4) -- (2,4) -- (2,0) -- (0,0);
            \fill[black] (2,4) circle (1.5pt);
            \draw[opacity=0.6]
                (1.33,4.5) -- (1.33,-0.1) node[below, yshift=2]{\tiny $1-2\varepsilon$};
            \draw[opacity=0.6]
                (-0.1,3.66) -- (2.5,3.66);
            \draw[opacity=0.6]
                (-0.1,3.33) -- (2.5,3.33);
            \draw[opacity=0.6]
                (1.66,4.5) -- (1.66,-0.1);
        \end{scope}
        
        \end{tikzpicture}
        \caption{(a) The behaviour of $\nu$ on the square.
        The square at the origin gets completely contracted to the origin; the square on the top right stays pointwise fixed and the other two rectangles get projected to their respective coordinate axes.
        (b) Illustration of the configuration of the pieces before the choice of $\varepsilon >0$ made at the end of the proof of \cref{lma:sliding_cuts} and (c) the choice of $\varepsilon >0$.}
        \label{fig:chambers_maps}
      \end{center}
    \end{figure}
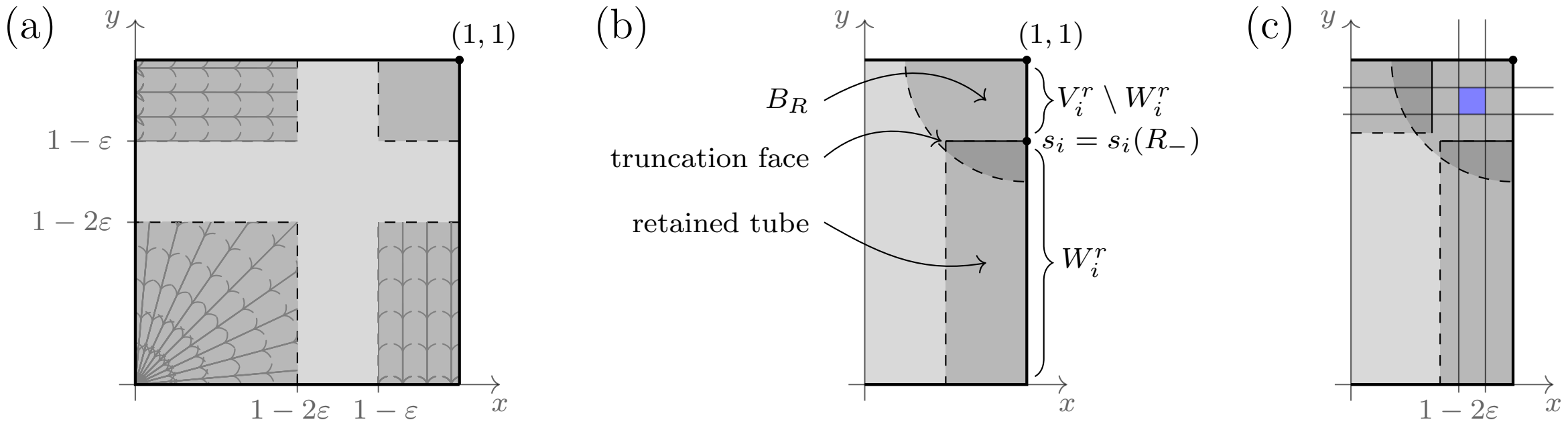

    Since $f_t ' \geq t$, this map $\chi_t$ is a diffeomorphism of the square that fixes the square $[1-\varepsilon,1]^2$ pointwise.
    For $(x,y) \in [0,1-2\varepsilon]^2$ we have
    $$
    \chi_t(x,y)=(t x, t y) \in \{x+y \leq 2t\}.\footnotemark
    $$
    \footnotetext{See also \cref{fig:chambers_maps} for the behaviour of the map $\nu$, which makes the statement immediately clear.}
    For a fixed $c>0$ and $2t<c$, this means that the inverse image of the exterior $\{x+y\geq c\}$ under $\chi_t$ lies in the two strips
    $$
    \big(\{x > 1-2\varepsilon\} \cup \{y > 1-2\varepsilon\}\big) \cap [0,1]^2.
    $$
    Now consider the vertical wall $\{x=1\}$.
    Its facet is $\{y=0\}$ and the transverse coordinate on the chamber side is $u_r=x-1$ and along the pages of the wall we have $y=\pi \lvert z \rvert^2=1-s$.
    The retained disk stops at $s_i=s_i(R_-)$ and therefore we choose $2\varepsilon <s_i$.
    On its tube the formula of $\chi_t$ on the square becomes 
    \begin{equation}
    \label{eq:formula_chamber_side}
        (x,y) \xmapsto{\quad} \big(f_t(x),ty\big),\qquad
        f_t(1+u_r)-1=t u_r + (1-t)\underbrace{\big(f(1+u_r)-1\big)}_{h_i(u_r)}.
    \end{equation}
    This defines half of $h_i$, on the chamber side of the wall.
    The adjacent chamber yields the other half in the same signed facet coordinate and the two halves both equal $u_r$ near zero as is evident from \eqref{eq:formula_chamber_side}.
    Since the lift we are taking is the trivial lift, i.e.\ the lift that keeps the angles fixed, it sends $(z,\tau)$ to $(\sqrt{t}z,\tau)$, including at the disk centre, and leaves $\tau$ fixed.
    This is exactly the formula claimed in the statement of the lemma on this chamber.
        
    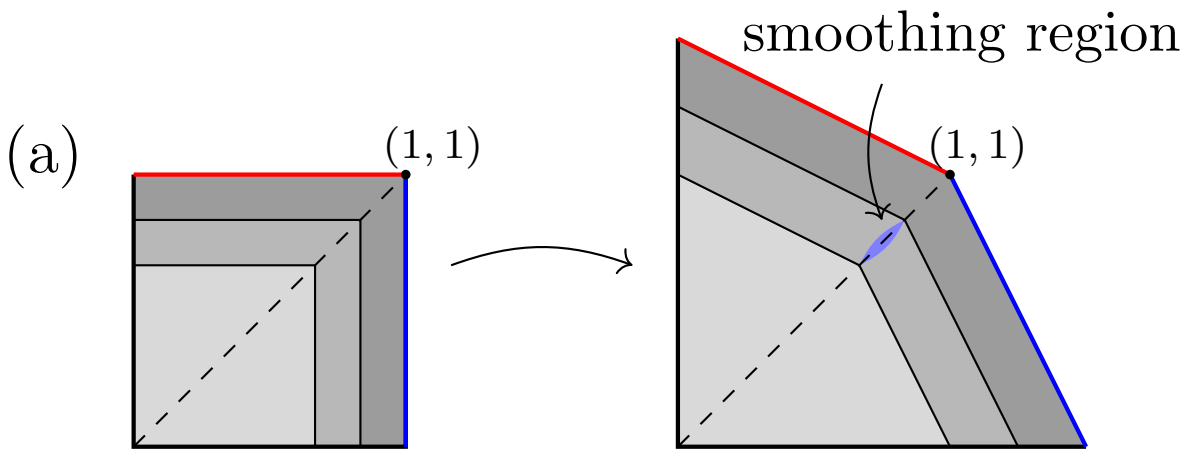
\begin{figure}[htb]
      \begin{center}   
        \begin{tikzpicture}[scale=0.6]
        
        \begin{scope}[shift={(-9,0)}]
            \node at (-1,3.2) {(a)};
            \fill[opacity=0.15] 
                (0,3) -- (0,0) -- (3,0) -- (3,3);
            \fill[opacity=0.15] 
                (0,3) -- (0,2) -- (2,2) -- (2,0) -- (3,0) -- (3,3);
            \fill[opacity=0.15] 
                (0,3) -- (0,2.5) -- (2.5,2.5) -- (2.5,0) -- (3,0) -- (3,3);
            \draw (0,2) -- (2,2) -- (2,0);
            \draw (0,2.5) -- (2.5,2.5) -- (2.5,0);
            \draw[dashed]
                (0,0) -- (3,3);
            \draw[thick] 
                (0,3) -- (0,0) -- (3,0) -- (3,3);
            \draw[thick, red]
                (0,3) -- (3,3);
            \draw[thick, blue]
                (3,0) -- (3,3);
            \fill[black] (3,3) circle (1.5pt);
            \node at (3.3,3.3) {\tiny $(1,1)$};
            \draw[->] (3.5,2) to[out=20,in=160] (5.5,2);
        \end{scope}
    
        \begin{scope}[shift={(-3,0)}]
            \fill[opacity=0.15] 
                (0,4.5) -- (0,0) -- (4.5,0) -- (3,3) -- (0,4.5);
            \draw[thick] 
                (0,4.5) -- (0,0) -- (4.5,0);
            \fill[opacity=0.15]
                (0,4.5) -- (0,3) -- (2,2) -- (3,0) -- (4.5,0) -- (3,3);
            \fill[opacity=0.15]
                (0,4.5) -- (0,3.75) -- (2.5,2.5) -- (3.75,0) -- (4.5,0) -- (3,3);
            \draw (0,3) -- (2,2) -- (3,0);
            \draw (0,3.75) -- (2.5,2.5) -- (3.75,0);
            \fill[white] (2,2) to[bend left=20] (2.5,2.5) to[bend left=20] (2,2);
            \fill[blue, opacity=0.5] (2,2) to[bend left=20] (2.5,2.5) to[bend left=20] (2,2);
            \draw[dashed]
                (0,0) -- (3,3);
            \draw[thick, red]
                (0,4.5) -- (3,3);
            \draw[thick, blue]
                (4.5,0) -- (3,3);
            \fill[black] (3,3) circle (1.5pt);
            \node at (3.3,3.3) {\tiny $(1,1)$};
            \draw[->] (2.25,4) node[above, xshift=15]{\small $\text{smoothing region}$} to[out=-110,in=110] (2.25,2.5);
        \end{scope}
        \end{tikzpicture}
        \caption{(a) The process of carrying the model chamber to a general chamber.
        Here the example shown is the first Clifford chamber.
        Also, the region where a smoothing is necessary is shown.}
        \label{fig:model_chamber_to_Clifford_chamber}
      \end{center}
    \end{figure}
    
    For a general chamber, split the quadrilateral along the diagonal from the origin to its vertex $x_k$ and carry the square construction explained above to the two halves by affine maps.
    On the half that is adjacent to $F_i$, this affine map is given by
    $$
    p=(1-y)y_i + c(x-1)\ell_i,
    $$
    where $c\ell_i=y_i-x_k$.
    In the general chamber $u_r=c(x-1)$.
    Thus on this side
    $$
    h_i(u_r)=c\big(f(1+u_r/c)-1\big).
    $$
    Use this rescaling on each side.
    First shrink the tube so that $\varepsilon_i <\lvert c\rvert s_i$, where $s_i=s_i(R_-)$, on both sides.
    Choose $\varepsilon>0$ so that $2\varepsilon \lvert c \rvert < \varepsilon_i$ on both sides.
    The retained half-tube lies in $x\geq y$ and $h_i$ is constant near its lateral edge, meaning the edge `parallel' to the wall. 
    See \cref{fig:chambers_maps} (c).
    Thus on both sides of the wall the formula for $\nu$ near $u_r=0$ is 
    $$
    (s,u_r) \xmapsto{\quad} \big(1-f(1-s),u_r\big),
    $$
    in the same signed coordinates along the seam.
    Along the diagonal they agree to first order, with a scalar derivative, because the definition of $\nu$ is symmetric.
    Since $f_t$ is strictly increasing, $(f_t(x),f_t(y))$ preserves each half-square, and on $x=y=r$ the two derivatives of $\chi_t$ both equal $f'_t(r)$ and the map is smooth away from the three diagonal segments where $1-2\varepsilon\leq x=y \leq 1-\varepsilon$.
    See \cref{fig:chambers_maps} (c) and \cref{fig:model_chamber_to_Clifford_chamber} (a), where the part of the diagonal that needs smoothing is indicated in blue. 

    Now pick $\varepsilon>0$ possibly even smaller such that the two transition strips in each chamber outside of $B_R$ lie inside the retained wall tubes. 
    This is possible because decreasing $\varepsilon>0$ shrinks the strips to the walls and because the truncation face lies completely inside $B_R$.
    The three diagonal segments then lie inside $B_R$, away from the origin, the walls and the retained tubes.
    Along a facet the normal action of $\chi_t$ is multiplied by $t$, and near each vertex the action map is a dilation with factor $t$. 
    Its trivial lift is therefore smooth in the collapsing coordinates.
    See \cref{fig:chambers_maps} (b) and (c) for the figure that illustrates these choices.
    
    On each facet we choose a closed interval that contains $K\cap F_i^\circ$ in its interior and a slightly larger closed interval that is still contained in $F_i^\circ$.
    The inverse images of these intervals under the map $u \xmapsto{\quad} y_i + h_i(u) \ell_i$ are the intervals $J_i$ and $I_i$ in the statement of the lemma, satisfying $J_i \subset I_i^\circ$. 
    Both lie in the region of positive derivative of $h_i$.
    Outside the central ball and the open $J_i$ strips, $\nu$ takes values at the vertices or in the closed parts of the facets outside the interiors of the chosen smaller facet intervals.
    These compact sets have positive distance from $K$.
    Since $\lvert \chi_t - \nu \rvert\leq t \diam(\Delta)$, these points still miss a fixed neighbourhood of $K$ for all sufficiently small $t$.
    Taking its toric preimage gives $U_E$.

    \begin{figure}[htb]
      \begin{center}   
        \begin{tikzpicture}[scale=0.8]
        
        \begin{scope}[shift={(-9,0)}]
            \node at (-2.8,3.8) {(a)};
            \draw[->, opacity=0.8]
                (-2,0) node[left]{\tiny $\{y=0\}$} -- (2,0) node[above]{\tiny $u_r$};
            \draw[->, opacity=0.8]
                (0,0)  -- (0,3.5) node[above]{\tiny $y=\pi \lvert z \rvert^2$};
            \fill[opacity=0.15] 
                (-1.5,0) -- (1.5,0) -- (1.5,3) -- (-1.5,3);
            \draw[dashed, opacity=0.4]
                (-1.5,0) -- (-1.5,3);
            \draw[dashed, opacity=0.4]
                (1.5,0) -- (1.5,3);
            \fill[opacity=0.15] 
                (-0.75,0) -- (0.75,0) -- (0.75,3) -- (-0.75,3);
            \draw[dashed, opacity=0.4]
                (-0.75,0) -- (-0.75,3);
            \draw[dashed, opacity=0.4]
                (0.75,0) -- (0.75,3);
            \draw
                (-1.5,-0.35) -- (-1.5,-0.45)
                (1.5,-0.35) -- (1.5,-0.45)
                (-1.5,-0.4) -- (1.5,-0.4) node[right]{\tiny $I_i$};
            \draw
                (-0.75,-0.75) -- (-0.75,-0.85)
                (0.75,-0.75) -- (0.75,-0.85)
                (-0.75,-0.8) -- (0.75,-0.8) node[right]{\tiny $J_i$};
        \end{scope}
    
        \begin{scope}[shift={(0,1.5)}]
            \node at (-4.3,1.6) {(b)};
            \draw[thick] (-4,0) -- (4,0);
            \fill[black] (-4,0) circle (1pt);
            \fill[black] (4,0) circle (1pt);
            \draw[very thick] (-3,0) -- (3,0);
            \draw[decorate,decoration={brace,amplitude=5pt}] (-2.95,0.1) -- (2.95,0.1) node[midway,yshift=1em] {\tiny $K \cap F_i$};
            \draw
                (-3.33,-0.95) -- (-3.33,-1.05)
                (3.33,-0.95) -- (3.33,-1.05)
                (-3.33,-1) -- (3.33,-1) node[right]{\tiny $h_i(J_i)$};
            \draw
                (-3.66,-0.45) -- (-3.66,-0.55)
                (3.66,-0.45) -- (3.66,-0.55)
                (-3.66,-0.5) -- (3.66,-0.5) node[right]{\tiny $h_i(I_i)$};
        \end{scope}
        \end{tikzpicture}
        \caption{(a) The choice of the intervals $I_i$ and $J_i$ in the proof of \cref{lma:sliding_cuts}.
        (b) The intervals after applying $h_i$. On the left and the right of the edge are vertices. For the choice of $K$ see \cref{fig:cuts_and_function} (a).}
        \label{fig:coordinates_sliding_cuts}
      \end{center}
    \end{figure}
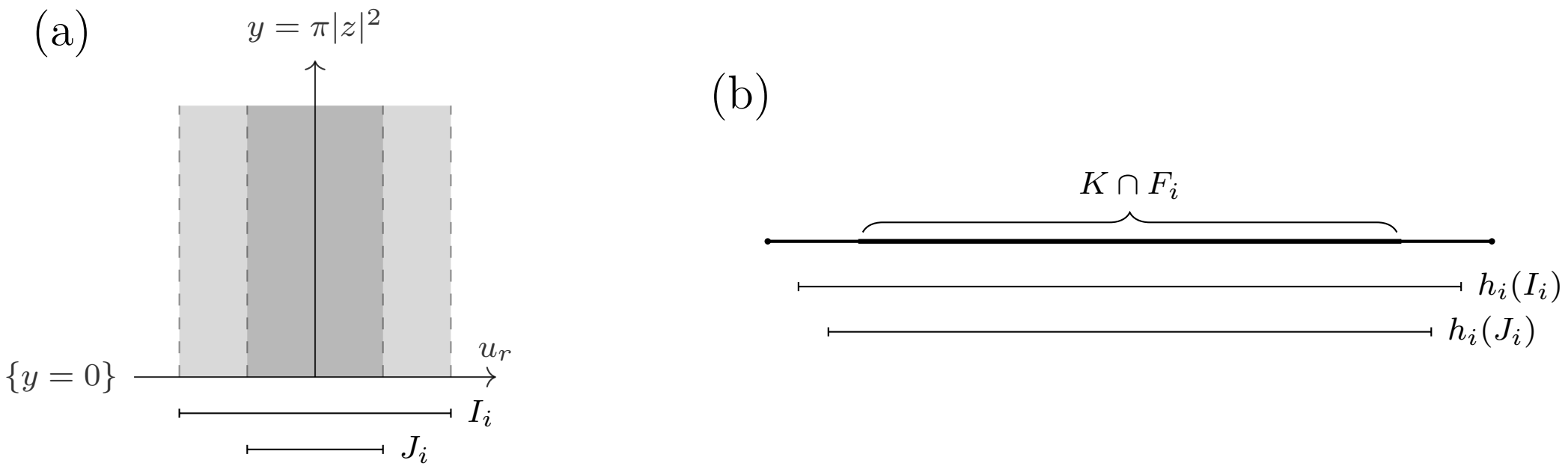

    For $t\leq 1/2$ we have 
    $$
    U_{i,t}'=t+(1-t)h_i' \geq \frac{1}{2} \min_{I_i} h_i'
    $$
    on $I_i$ and for sufficiently small $t_0>0$, the containment holds and, on all three walls,
    \begin{equation}
    \label{eq:defining_eq_t0}
        t_0 \lVert H_i \rVert_\infty < \frac{1}{2} \min_{I_i}h_i' \dist\big(J_i,\partial I_i\big).
    \end{equation}
    This leaves room for the translation by $-t_0H_i$.

    Fix such a $t_0$.
    Now, smooth $\nu$ inside the three blue regions such that the $\chi_t$ remain a diffeomorphisms.
    Both estimates persist since the blue regions lie inside $B_R$ and miss the tubes.
\end{proof}

\begin{remark}
    The inverse lift $\widetilde{\chi}_{t_0}^{-1}$ takes the whole exterior $E=\mu_\Delta^{-1}(K)$ into the region where we already have comparison maps.
    Moreover, it leaves room for the correction on each tube.
    Indeed, the correction translates the coordinate $U_{i,t_0}$ by $-t_0H_i$, whereas the gap from $U_{i,t_0}(J_i)$ to the ends of $U_{i,t_0}(I_i)$ is larger than $t_0 \lVert H_i \rVert_\infty$ by \eqref{eq:defining_eq_t0}.
\end{remark}

There is also a closed two-form that is coming from the construction in \cref{lma:sliding_cuts}.
In the central chart we use $\sigma=d(\nu(p) dq)$, in the tube of $W_i$ we use $\sigma= h_i'(u) du \wedge d\tau$ and elsewhere we set $\sigma=0$.
On the overlap between the tubes and the central chart one has $\nu(sy_i + u\ell_i)=y_i+h_i(u) \ell_i$ and $\ell_i dq=d\tau$, so the formulas agree. 
Moreover, on the edges of the chart away from the tubes we have that $\nu$ is locally constant, so $d(\nu(p)dq)=0$ there, and $h_i'$ vanishes near both lateral edges of the tubes.
Their truncation faces are inside the central chart.
See again \cref{fig:chambers_maps} (b) and (c) to see that all the choices work out.
Therefore, $\sigma$ is a smooth closed two-form and we define for $t\in [0,1]$
$$
\omega_t=t\omega + (1-t)\sigma.
$$

\begin{lemma}\label{lma:redistribution_page_area}
    For all $t \in [t_0,1]$ the form $\omega_t$ is symplectic and every page remains symplectic for $\omega_t$, having area one.
    The part of each page in $W_i$ has $t$ times its original area.
    Moreover, there is a smooth family of diffeomorphisms $\{\psi_t\}_t$ of $X$ such that $(\psi_t)^*\omega_t=\omega$ and in a neighbourhood of $L$ all $\psi_t$ are the identity.
\end{lemma}

\begin{proof}
    In the central chart $\omega_t=d(\chi_t(p)dq)$ is the pull-back of the cotangent form by $\widetilde{\chi}_t$.
    In the tube it is $t\eta + dU_{i,t} \wedge d\tau$, which is symplectic because $\eta$ is positive on the pages and we have arranged that $U_{i,t}' >0$. 
    Elsewhere it is by definition $t\omega$.

    Define $s_i=s_i(R_-)$ for the truncation level on the wall $V_i$.
    The retained disk has area $t(1-s_i)$.
    On the adjoining annulus write $\chi_t(s y_i)=a_t(s) y_i$ and its area form is $a'_t(s) d\theta \wedge ds$, since $y_i(v_i)=-1$.
    The map is increasing along the wall.
    We have $a_t(0)=0$ and $a_t(s_i)=ts_i +1-t$. 
    Thus, the annulus has area $ts_i +1-t$ and the whole page has area one.

    It follows that $\beta=\sigma-\omega$ has integral zero over every page and restricts to zero on $L$.
    We claim that $\beta$ has a primitive vanishing on a neighbourhood of $L$. 
    Recall from \cref{sec:walls_to_Markov_numbers} that the three page classes span $H_2(X,L;\R)$.
    Since $\beta$ integrates to zero over the pages, relative de Rham theory gives a one-form $\alpha$ on $X$ with $d\alpha=\beta$ and $\alpha|_L=0$.
    Moreover, we know that $\beta$ vanishes on a Weinstein neighbourhood, meaning that we can arrange $\alpha=0$ on a neighbourhood of $L$.

    Now define the vector field $Y_t$ by $\iota_{Y_t}\omega_t=\alpha$ and let $\psi_t$ be its flow starting at one with the identity. 
    Then, the usual formula in Moser's argument yields
    $$
    \frac{d}{dt} \psi_t^*\omega_t =
    \psi^*_t\big( \partial_t \omega_t + d\iota_{Y_t} \omega_t + \iota_{Y_t} d\omega_t\big) =
    \psi^*_t( -\beta + d\alpha) = 0.
    $$
    Thus, $\psi_t^* \omega_t = \omega$ and since $\alpha$ vanishes in a Weinstein neighbourhood of $L$, the map $\psi_t$ is the identity there. 
\end{proof}

\begin{proof}[Proof of \cref{thm:extension_Weinstein_germ}]
    Fix $t=t_0$, as discussed around \eqref{eq:defining_eq_t0}.
    On the central chart we have $\phi^*\omega_t=(\widetilde{\chi}_t)^*\omega_\Delta$, where $\omega_\Delta$ is the form induced on $\C P(a^2,b^2,c^2)$ from the symplectic reduction.
    We will now extend this identification across the retained tubes. 
    On the $i$th reference tube, the formula for the base map is
    $$
    \chi_t(p)=tp + (1-t)\big( y_i + h_i(u_r)\ell_i\big).
    $$
    Since $y_i$ is constant and $\ell_i dq=d\tau$, we obtain
    $$
    (\widetilde{\chi}_t)^*\omega_\Delta = d\big(\chi_t(p) dq \big)= t\omega_\Delta + (1-t) h_i'(u_r) du_r \wedge d\tau.    
    $$
    Substituting the tube formula $\omega_\Delta=\eta_r + du_r \wedge d\tau$ and recalling that $U_{i,t}(u)=tu + (1-t)h_i(u)$, we get
    $$
    (\widetilde{\chi}_t)^*\omega_\Delta = t\eta_r + d\big(U_{i,t}(u_r)\big) \wedge d\tau.
    $$
    On the given tube we already have $\omega_t=t\eta + d\big(U_{i,t}(u)\big) \wedge d\tau$. 
    Thus, using $U=U_{i,t}(u_r)$ on the reference side and $U=U_{i,t}(u)$ on the given side, the two forms become
    $$
    t\eta_r + d U \wedge d\tau
    \quad\text{and}\quad
    t\eta + d U \wedge d\tau
    $$
    and hence \cref{lma:graphical_displacement} applies and identifies the tube forms via
    $$
    (w,U) \xmapsto{\quad} \big( \varphi_i(w), U-tH_i(w)\big).
    $$
    The choice of $t$ was in such a way that the image of the $J_i$ strip goes inside the $I_i$ tube.
    Indeed, the lower bound on $U'_{i,t}$ and \eqref{eq:defining_eq_t0} imply that $U_{i,t}(u_r)-tH_i(w)$ lies in $U_{i,t}(I_i^\circ)$ for $u_r \in J_i$.
    Its inverse image under $U_{i,t}$ is the target coordinate $u$.
    On the fixed collar $H_i=0$, so $u=u_r$ and the tube formula agrees with $\phi$ also off the wall.
    Hence, these maps define an embedding $\iota$ of $\widetilde{\chi}_t^{-1}(U_E)$ into $(X,\omega_t)$, because the target tubes are disjoint, and any tube point in the central chart lies over the fixed collar.
    Written in the original forms we obtain an embedding
    $$
    e=\psi_t^{-1} \circ \iota \circ \widetilde{\chi}_t^{-1}: U_E \xhookrightarrow{\quad}  (X,\omega).
    $$
    Choose $U_E$ small enough to lie in the unchanged toric region containing $E$.
    The reference identification gives another symplectic embedding $e_r:U_E \xhookrightarrow{\quad}  (X,\omega)$.
    Define $M_r=e_r(E)$ and $M=e(E)$.
    Then, $\Phi=e \circ e_r^{-1}$ sends $M_r$ onto $M$, is a symplectomorphism from $M_r$ to $M$ and agrees with $\phi$ near $L_r$.
    Moreover, its domain contains both sides of each cut and hence strong convexity is transported from the reference side to the target side.

    What remains to show is the homology computation on the target side.
    Write $B$ for the closure of $X\setminus M$ and define $Y=\partial M$.
    All homology groups in the following are taken with rational coefficients.
    On the reference side we have $H_2(M_r)\cong \Q$ by Mayer--Vietoris, which implies $H_2(M) \cong \Q$. 
    Now applying Mayer--Vietoris on the target side, meaning on $X=M\cup B$, yields
    $$
    H_2(M) \oplus H_2(B) \cong H_2(X) \cong \Q, \qquad H_1(M)\oplus H_1(B) \xhookrightarrow{\quad} H_1(X)\cong 0.
    $$
    Thus $H_2(B)\cong H_1(B)\cong 0$.
    That $B$ has exactly three components follows from the same considerations in degree zero. 
    Denote by $B_j$ one of the connected components of $B$.
    By connectedness of its boundary and because $H^1(B_j)\cong 0$, by the universal coefficient theorem, we get $H^1(B_j,\partial B_j)\cong 0$.
    By Poincaré--Lefschetz duality this means $H_3(B_j)\cong 0$ and therefore each $B_j$ is a rational homology ball.
\end{proof}

\subsection{Extending symplectomorphisms over rational homology balls}
\label{subsec:extending_symplecto}

In this subsection we show that symplectomorphisms that are only defined on a collar of certain rational homology balls can be extended over their interiors.

\begin{theorem}
\label{thm:extension_symp_collar}
    Suppose that $(X_0,\omega_0)$ and $(X_1,\omega_1)$ are two compact symplectic rational homology balls of dimension four with strongly convex lens space boundaries $Y_0$ and $Y_1$.\footnote{We consider $S^3$ to be a lens space here.}
    Suppose that there is a symplectomorphism $\psi:(U_0,Y_0) \to (U_1,Y_1)$ between boundary collars $U_i \subseteq X_i$.
    Then there exists a symplectomorphism $\Psi:(X_0,\omega_0) \to (X_1,\omega_1)$ that extends $\psi|_{V_0}$, where $V_0 \subseteq U_0$ is a possibly smaller collar.
\end{theorem}

The rational homology ball part of the hypothesis restricts the contact boundary to the standard $S^3$ or a standard lens space $L(p^2,pq-1)$.
In each case every coorientation-preserving contactomorphism of these contact manifolds is contact isotopic to the identity. 
The following lemma uses this isotopy to prescribe the boundary map.
The proof of the lemma follows the ideas of \cite{Riz25} and Dimitroglou Rizell's argument in \cite[Appendix]{PolSch24}.

\begin{lemma}
\label{lma:Liouville_isotopy_symplectomophic_ends}
    Suppose that $(X,\lambda_t)$ for $t\in [0,1]$ is a smooth family of compact Liouville domains with connected boundary $Y$.
    Denote the induced contact form on $Y$ by $\alpha_t=\lambda_t|_{TY}$.
    Assume that $\psi:Y \to Y$ is a diffeomorphism that satisfies $\psi^*\alpha_1=\alpha_0$ and that every coorientation-preserving contactomorphism of $(Y,\ker(\alpha_1))$ is contact isotopic to the identity.\footnote{By Gray's stability theorem all $(Y,\ker(\alpha_t))$ are contactomorphic.}
    Then there is an exact symplectomorphism $\phi:(X,d\lambda_0) \to (X,d\lambda_1)$ that is equal to $(r,y) \mapsto (r,\psi(y))$ on sufficiently small Liouville collars.
\end{lemma}

\begin{proof}
    At the two endpoints of $\{\lambda_t\}_{t \in [0,1]}$ take the completions by attaching the cylindrical ends $\big([0,+\infty) \times Y, e^r \alpha_i\big)$.
    Denote these two completions, by a slight abuse of notation, by $(\widehat X_i,\lambda_i)$.
    By \cite[Lemma 2.8]{Riz25} there exists an exact symplectomorphism $\vartheta:\widehat X_0 \to \widehat X_1$, which is cylindrical at infinity. 
    This means that for $r$ sufficiently large we have that $\vartheta$ takes the form
    $$
    \vartheta(r,y)=\big(r-f(y),\varphi(y)\big) \quad\text{with } \varphi^*\alpha_1=e^f\alpha_0,
    $$
    where $f:Y\to \R$ is a smooth function.
    By assumption there exists a contact isotopy $c_t$ of $\big(Y,\ker (\alpha_1)\big)$ from the identity to $\psi \circ \varphi^{-1}$.
    Define $v_t:Y\to\R$ by $(c_t)^*\alpha_1=e^{v_t}\alpha_1$.
    The lift of $c_t$ to the symplectisation is $(r,y) \mapsto (r-v_t(y),c_t(y))$.
    In particular, this lift preserves $e^r\alpha_1$ and hence it is Hamiltonian with Hamiltonian given by 
    $$
    e^r\alpha_1\big(\dot{c}_t \circ (c_t)^{-1}\big): \R \times Y \to \R.
    $$
    Now, multiply this Hamiltonian by some smooth cut-off function that is zero near $Y$ and equal to one for large $r$.
    Extend this Hamiltonian by zero to $X$ and denote the resulting Hamiltonian by $H$.
    Since $Y$ is compact, we know that $v_t$ is uniformly bounded and so every trajectory of the Hamiltonian that starts sufficiently far out stays in the part where the cut-off is equal to one.
    Denote by $\phi^H$ the time-one map generated by $H$.
    Then $\chi=\phi^H \circ \vartheta$ is an exact symplectomorphism, which agrees with $(r,y) \mapsto (r,\psi(y))$ sufficiently far out along the completion.
    Indeed, 
    $$
    \alpha_0=\psi^*\alpha_1=\varphi^*(e^{v_1}\alpha_1)=e^{v_1 \circ \varphi + f} \alpha_0,
    $$
    implying that $v_1 \circ \varphi = -f$, and thus for $r$ sufficiently large we have
    \begin{equation}\label{eq:formula_suff_far_out}
        \chi(r,y)=\phi^H\big(r-f(y),\varphi(y)\big)=\big(r-f(y)-v_1(\varphi(y)),\psi(y)\big)=(r,\psi(y)). 
    \end{equation}
    Denote the Liouville flows on the completions by $\phi_0^s$ and $\phi_1^s$ and choose $R$ large enough such that \eqref{eq:formula_suff_far_out} holds in a neighbourhood of the hypersurface $\{R\} \times Y$ and for all $r \in [R,+\infty)$. 
    Then $\chi$ carries $\{R\} \times Y$ and its interior onto their counterparts in the other completion.
    In particular, it carries the compact region $\phi_0^R(X)$ onto $\phi_1^R(X)$.
    Since $\chi$ is exact, we can choose a smooth function $g$ on $(\widehat X_0,\lambda_0)$ such that
    $$
    \chi^*\lambda_1-\lambda_0=dg.
    $$
    Hence, 
    $$
    \phi = \phi^{-R}_1 \circ \chi \circ \phi^R_0: (X,d\lambda_0) \to (X,d\lambda_1)
    $$
    is an exact symplectomorphism, because
    $$
    \phi^*\lambda_1 - \lambda_0=e^{-R}d(g \circ \phi_0^R)=e^{-R}(\phi^R_0)^*(\chi^*\lambda_1-\lambda_0)
    $$
    and $\phi(r,y)=(r,\psi(y))$ on a sufficiently small Liouville collar.
\end{proof}

We recall two facts about rational homology ball fillings that enter the extension theorem in a crucial way.
We bundle these two facts into a proposition that is well known to the experts and only bundle the relevant literature.

\begin{proposition}
\label{rmk:fillings_contact_structures_etc}
    Let $(Y,\xi)$ be a cooriented contact lens space admitting a strong symplectic filling by a rational homology ball, allowing $Y=S^3$.
    Then, any two strong rational homology ball fillings of $(Y,\xi)$ are symplectically deformation equivalent and every coorientation-preserving contactomorphism of $(Y,\xi)$ is contact isotopic to the identity.
\end{proposition}

\begin{remark}
    Recall that two strong symplectic fillings are symplectically deformation equivalent if there exists a diffeomorphism between them under which the symplectic forms are joined by a smooth path of symplectic forms for which the boundary is strongly convex throughout.
\end{remark}

\begin{proof}[Proof of \cref{rmk:fillings_contact_structures_etc} in the case $Y=S^3$]
    In this case, fillability implies that $\xi$ is contactomorphic to $\xi_\std$ by Eliashberg \cite[Corollary 5.3]{Elia90}.
    More generally, every positive tight contact structure on $S^3$ is isotopic to $\xi_\std$ by \cite[Theorem 2.1.1]{Elia92}.
    The filling theorems of Gromov \cite{Gro85} and McDuff \cite{McD90} then identify the filling with the standard four-ball up to symplectic deformation, because a rational homology filling is in particular minimal.
    See also the very helpful \cite[Lecture 5]{Wen20} in Wendl's book.
    
    Finally, the coorientation-preserving contactomorphism group of the standard sphere is homotopy equivalent to $U(2)$ by \cite[Theorem 4]{CasSpa16}, so it is path-connected.
    The parametric uniqueness result used in the proof of this theorem was stated by Eliashberg \cite[Theorem~2.4.2]{Elia92} and proved by Eliashberg--Mishachev \cite[Theorem~1.1]{EliaMish21}.
\end{proof}

\begin{proof}[Proof of \cref{rmk:fillings_contact_structures_etc} in the case of nontrivial lens spaces]
    In this case Golla--Starkston \cite[Appendix A]{GolStar22} identify $(Y,\xi)$ with $(L(p^2,pq-1),\pm \xi_\std)$, for coprime integers $0<q<p$, and prove deformation equivalence.
    The part about deformation equivalence was originally proven by Bhupal and Ono~\cite{BhuOno12}.
    See also~\cite{EtnOzbTos25} for a brief guide to the literature and \cite{Lis08} for the original reference on the classification of fillings of lens spaces.
    
    The second part of the assertion is due to Min \cite[Theorem 1.1]{Min24}, building on Ding--Geiges~\cite{DingGeig10}.
    See also \cite[Subsection 2.8]{EtnMinPicRoy25} for a discussion of this.
\end{proof}

\begin{proof}[Proof of \cref{thm:extension_symp_collar}]
    Choose a primitive $\mu_1$ of $\omega_1$ near $Y_1$ whose Liouville field points outwards and set $\mu_0=\psi^*\mu_1$. 
    Because $H^2(X_i;\R)\cong 0$, we can choose a global primitive $\beta_i$ for $\omega_i$.
    Moreover, for open collar neighbourhoods $U_i \simeq (-\varepsilon,0] \times Y_i$ we have $H^1(U_i;\R)\cong 0$, so on $U_i$ we can write 
    $$
    \mu_i-\beta_i =df_i \quad\text{and define}\quad \lambda_i=\beta_i+d(\rho_i f_i),
    $$
    where $f_i:U_i\to \R$ are smooth functions on the collars and $\rho_i$ is a cut-off function that satisfies $\rho_i=1$ near $Y_i$ and $\rho_i=0$ near the inner edge of $U_i$.  
    This defines Liouville primitives such that $\psi^*\lambda_1=\lambda_0$ on a collar near $Y_0$.
    On the level of contact forms we have that $\psi|_{Y_0}$ is a strict contactomorphism between
    $$
    \big(Y_0,\alpha_0=\lambda_0|_{Y_0}\big) \quad\text{and}\quad \big(Y_1,\alpha_1=\lambda_1|_{Y_1}\big).
    $$
    By \cref{rmk:fillings_contact_structures_etc} there exist a diffeomorphism $\phi:X_0 \to X_1$ and a smooth family of symplectic forms $\sigma_t$ for $t \in [0,1]$ on $X_0$ with convex boundary such that $\sigma_0=\omega_0$ and $\sigma_1=\phi^*\omega_1$.
    Choose a smooth family of outward-pointing Liouville primitives for this path with endpoints $\lambda_0$ and $\phi^*\lambda_1$.\footnote{This can be done as follows.
    Start by choosing any smooth family of primitives $\gamma_t$ of $\sigma_t$, which can be done because $H^2(X_0;\R)\cong 0$.
    We fix the choices $\eta_0=\lambda_0$ and $\eta_1=\phi^*\lambda_1$.
    At a fixed $t_0 \in [0,1]$ strong convexity gives an outward-pointing primitive on a collar, which we can extend to a global primitive $\eta_{t_0}$ of $\sigma_{t_0}$ as above.
    Then, $\eta_{t_0} +\gamma_t -\gamma_{t_0}$ is an outward primitive of $\sigma_t$ for $t$ near $t_0$.
    Since the inequality $(\lambda \wedge \sigma_t)|_{TY_0} >0$ is linear in $\lambda$, we can patch these local choices by a partition of unity in $t$, chosen so that only the endpoint choices contribute near $t=0$ and $t=1$.}
    Now, apply \cref{lma:Liouville_isotopy_symplectomophic_ends} to the family with $(\phi|_{Y_0})^{-1} \circ \psi|_{Y_0}$ and compose the resulting map with $\phi$.
    Since $(\phi^{-1} \circ \psi)^*(\phi^*\lambda_1)=\lambda_0$ near $Y_0$, the map $\phi^{-1} \circ \psi$ intertwines the endpoint Liouville flows. 
    In their collar coordinates it therefore agrees with the map supplied by the lemma.
    This yields a symplectomorphism $\Psi:(X_0,\omega_0) \to (X_1,\omega_1)$ that agrees with $\psi$ on a collar of $Y_0$ in $X_0$.
\end{proof}

\section{Proving the classification}
\label{sec:proof}

\begin{proof}[Proof of the classification theorem]
    Let $L \subseteq (X,\omega)$ be a monotone Lagrangian torus.
    As in \cref{sec:disk_count_neck_stretching} fix an oriented integral basis of $N=H_1(L;\Z)$, identify $L$ with $T=N_\R/N$ and use the spin structure on $L$ induced by the angular frame.

    By \cref{prop:coeff_pos} the non-zero coefficients of the disk potential $W_L$ are positive integers and by \cref{prop:periods_disk_potential} the periods of $W_L$ agree with those of $W_\Cl$.
    Thus, we can apply \cref{thm:periods_Laurent_series_Galkin} to $W_L$.
    In particular, the origin lies in the interior of $P=\Newt(W_L)$ and, writing $C=\area(P^\circ)$, we have
    \begin{equation}
    \label{eq:lattice_index_proof}
        \left[N : \langle \supp W_L \rangle_\Z\right]\, C=\frac{9}{2}.
    \end{equation}
    Moreover, by \cref{cor:vertex_primitive} each vertex $v$ of $P$ is primitive and $n_v=1$, where $n_v=1$ denotes the coefficient of the monomial $z^v$ in $W_L$.
    
    Fix an exterior almost complex structure $J_e$ as in
    \cref{subsec:neck_stretching}.
    By \cref{prop:orbit_evaluation_ends}, for every vertex $v$ of $P$
    and every phase $C_v \in \cc_v$ there is a $J_e$-holomorphic
    plane in the class $\beta_v$ with this phase.
    
    Let us quickly recall where the area of the dual polygon enters
    the picture.
    Take any finite collection of these planes with distinct phases
    at each vertex.
    For $k$ sufficiently large and divisible we can complete this
    collection so that the number of planes at each vertex $v$ is
    precisely the lattice length of the corresponding side of
    $Q=-kP^\circ$.
    By \cref{lma:adj_capped_planes} we can cap off these planes
    to obtain a symplectic immersion of a closed surface of degree $d=2kC/3$.
    Denoting by $\delta$ the number of self-intersections and
    mutual intersections of the planes, counted with multiplicities,
    we obtained in the proof of \cref{cor:equal_disjointness_vertex_planes}
    $$
    0 \leq 2\delta=d^2-2k^2C
    =2k^2C\left(\frac{2C}{9}-1\right).
    $$
    Thus, $C \geq 9/2$, whereas the period computation,
    i.e.\ \eqref{eq:lattice_index_proof}, gives $C \leq 9/2$.
    Hence, $\delta=0$, i.e.\ all these planes are embedded and
    planes at different vertices or at different phases of the
    same vertex are disjoint.
    
    Moreover, there is precisely
    one plane for each phase.
    Thus, for each vertex $v$ we obtain a circle of pairwise
    disjoint embedded planes.
    Straightening their ends and adding the corresponding circles
    $C_v$ on $L$, we obtain a solid torus $V_v$ with boundary $L$
    and meridian $v$, see \cref{prop:walls_from_vertices}.
    These are our walls.
    They have pairwise disjoint interiors and are foliated by
    symplectic Maslov-two disks of area one.
    
    Applying \cref{prop:walls_from_vertices} we obtain for each vertex $v$ of $P$ a wall $V_v$ with meridian $v$.
    These walls have common boundary $L$, pairwise disjoint interiors and are foliated by symplectic Maslov-two disks of area one.

    By \cref{prop:three_walls} there are precisely three walls, which in particular implies that the Newton polygon $P$ is a triangle.
    Order its vertices $v_1,v_2,v_3$ counter-clockwise and denote the corresponding walls by $V_1,V_2,V_3$.
    By \cref{rmk:three_chambers} the complement of the interior of a small normal neighbourhood of $V_1 \cup V_2 \cup V_3$ consists of three rational homology balls $B_1,B_2,B_3$, where $B_i$ is the chamber opposite to $V_i$.
    Define
    $$
    (a,b,c) \vcentcolon= \big(\lvert H_1(B_1;\Z) \rvert,\lvert H_1(B_2;\Z) \rvert,\lvert H_1(B_3;\Z) \rvert\big).
    $$
    By \cref{prop:Markov_numbers_from_walls} we have that $(a,b,c)$ is a Markov triple, i.e.\ that
    $$
    a^2+b^2+c^2=3abc.
    $$
    Thus, we know which Vianna torus we want to compare $L$ with.
    
    Take the reference torus to be $L_r=T_{(a,b,c)}$.
    Recall from \cref{subsubsec:Vianna_reference} that the meridian of the $i$th reference wall $V_i^r$ is precisely $[e_i] \in \Z^3/\Z(a^2,b^2,c^2)$.
    Now, the second piece of information that we obtained in \cref{prop:Markov_numbers_from_walls} is that we have an isomorphism
    $$
    H_1(L_r;\Z)=\Z^3/\Z(a^2,b^2,c^2) \xrightarrow{\quad} H_1(L;\Z), \quad
    [e_i] \xmapsto{\quad} v_i.
    $$
    Use this isomorphism to identify the angular torus of the reference configuration with $T$.
    The action-angle chart $\psi_r$ of $L_r$ and the Weinstein chart $\psi$ of $L$ then give us the locally defined symplectomorphism
    $$
    \phi=\psi \circ \psi_r^{-1}
    $$
    taking $L_r$ to $L$ that we started out with in \cref{sec:construction_symp}.

    A priori $\phi$ need not even take a collar of $V_i^r$ to a collar of $V_i$.
    Indeed, for a fixed $\tau_0 \in \R/\Z$ the corresponding pages have collars
    $$
    q=\theta v_i+\tau_0 n_i, \quad p=s y_i
    \qquad\text{and}\qquad
    q=\theta v_i+\tau_0 n_i, \quad p=s d_i,
    $$
    respectively, by \cref{subsubsec:Vianna_reference} and \eqref{eq:collar_in_Weinstein}.
    However, $y_i(v_i)=d_i(v_i)=-1$, the rays through the $y_i$ and the rays through the $d_i$ occur in the same cyclic order and all pages on either side have area one.
    These are precisely the hypotheses needed in \cref{sec:construction_symp}, where we first straighten the page collars in \cref{lma:straightening_pages}.

    By \cref{thm:extension_Weinstein_germ} we can now choose three disjoint compact rational homology balls in $X \setminus L_r$ and three in $X \setminus L$, all with strongly convex lens space boundaries, in the following way.\footnote{Of course, the balls in $X \setminus L$ need not be the chambers $B_i$ that we used to determine the Markov triple.}
    Denote the complements of their interiors by $M_r$ and $M$, respectively.
    Then, after a possible restriction, $\phi$ extends to a symplectomorphism $\Phi$ between open neighbourhoods of $M_r$ and $M$ with $\Phi(M_r)=M$.
    
    We are left with extending $\Phi$ over the three rational homology balls.
    To this end, take a connected component $B^r$ of $X \setminus M_r^\circ$ and denote by $B$ the connected component of $X \setminus M^\circ$ with $\partial B=\Phi(\partial B^r)$.
    The point of having constructed $\Phi$ on an open neighbourhood of $M_r$ is that it is also defined on a collar of $\partial B^r$ inside $B^r$.
    Since $\Phi(M_r)=M$, it takes a sufficiently small such collar symplectomorphically to a collar of $\partial B$ inside $B$.
    Thus, \cref{thm:extension_symp_collar} gives a symplectomorphism from $B^r$ to $B$ that agrees with $\Phi$ on a possibly smaller collar.
    Doing this for all three rational homology balls we can glue the three symplectomorphisms to $\Phi|_{M_r}$ and obtain a symplectomorphism
    $$
    \widehat{\Phi}:\big((X,\omega),L_r\big) \xrightarrow{\quad} \big((X,\omega),L\big).
    $$

    By Gromov's theorem \cite[Remark in 0.3.C]{Gro85} the group $\symp(X,\omega)$ is connected.
    Since $H^1(X;\R)=0$, every symplectic isotopy of $X$ is Hamiltonian.
    In particular, $\widehat{\Phi}^{-1}$ is a Hamiltonian diffeomorphism taking $L$ to $T_{(a,b,c)}$.
    The uniqueness of the unordered Markov triple follows from Vianna's result \cite[Theorem 1.1]{Via16}.
\end{proof}

\begin{proof}[Proof of the corollary concerning the Galkin--Mikhalkin tori]
    Let $L$ be the Galkin--Mikhalkin torus corresponding to the Markov triple $(a,b,c)$.
    Recall that Galkin--Mikhalkin count disks modulo two, i.e.\ in the notation of \cite[Equation (13)]{GalMik22} we have $\#_{\mathrm{disks}}(v)=n_v \mod 2$.
    Since by \cref{cor:vertex_primitive} every vertex of $\Newt(W_L)$ has coefficient one, reducing the coefficients of $W_L$ modulo two does not change its Newton polygon.

    By \cite[Theorem 4.1 and Example 4.4]{GalMik22} the vertices of this polygon are, up to a lattice isomorphism, the primitive normals to the facets of the moment triangle of $\C P(a^2,b^2,c^2)$.\footnote{Galkin--Mikhalkin use outward normals, which amounts to applying $-\Id$ to all three vectors.}
    In the notation of \cref{subsubsec:Vianna_reference} these are $[e_1],[e_2],[e_3] \in \Z^3/\Z(a^2,b^2,c^2)$.
    Since the kernel of the quotient map is generated by $(a^2,b^2,c^2)$, the unique primitive positive relation between the vertices is
    $$
    a^2[e_1]+b^2[e_2]+c^2[e_3]=0.
    $$
    By \cref{prop:Markov_numbers_from_walls} the Markov triple that we recover from $L$ in the proof of the theorem is therefore precisely $(a,b,c)$, up to permutation.
    Hence, $L$ is Hamiltonian isotopic to $T_{(a,b,c)}$.
\end{proof}

\emergencystretch=2.5em
\printbibliography

\end{document}